\documentclass[12pt]{article}
\usepackage{makeidx}
\usepackage{amssymb,amsthm,amsmath,amsfonts,enumerate}
\usepackage{setspace,graphicx,caption,subcaption,float,relsize}
\usepackage{url}
\usepackage{hyperref}
\usepackage{rotating}
\usepackage[authoryear,longnamesfirst]{natbib}
\usepackage{array}

\hypersetup{
  colorlinks = true, urlcolor = cyan, linkcolor = blue, citecolor = red }
\renewenvironment{abstract}
 {\small
  \begin{center}
  \bfseries \abstractname\vspace{-.0em}\vspace{0pt}
  \end{center}
  \list{}{    \setlength{\leftmargin}{0mm}
    \setlength{\rightmargin}{\leftmargin}  }  \item\relax}
 {\endlist}

\allowdisplaybreaks
\newtheorem {theorem}{Theorem}[section]
\newtheorem {assumption}{Assumption}

\newtheorem{corollary}[theorem]{Corollary}

\newtheorem{example}{EXAMPLE}

\newtheorem{lemma}[theorem]{Lemma}

\newtheorem{remark}{Remark}[section]

\allowdisplaybreaks

\begin{document}

\title{Heterogeneous Fr\'{e}chet Approximations and Wild Bootstrap for Sums
of High-Dimensional Physical Dependent Heavy Tailed Random Variables }
\author{Jonathan B. Hill\thanks{%
Department of Economics, University of North Carolina, Chapel Hill, North
Carolina, E-mail: \texttt{jbhill@email.unc.edu}. Web: \texttt{%
https://tarheels.live/jbhill/}. }\medskip \\
Dept. of Economics, University of North Carolina, Chapel Hill, NC}
\date{{\large This draft:} \today
}
\maketitle

\begin{abstract}
We derive Fr\'{e}chet (max-Stable)-type extreme value distribution
approximations for sums of high dimensional, weakly dependent, heavy tailed
random variables $x_{t}$ $=$ $[x_{i,t}]_{i=1}^{p}$. Assuming a standard
marginal regular variation property, and tail and non-tail versions of Wu's (%
\citeyear{Wu2005}) seminal physical dependence measure, we show the
probability measure governing $\max_{1\leq i\leq p}\left\vert
\sum_{t=1}^{n}x_{i,t}\right\vert $ can be asymptotically uniformly
approximated by a sequence of compound Fr\'{e}chet-type laws. The rate of
convergence in Kolmogorov distance and the implied bound on $p$ are
sensitive to cross-coordinate and serial dependence, and heterogeneity.
Generally $p$ $=$ $o(n^{c})$ for some $c$ $>$ $1$ is possible only if we
scale $\max_{1\leq i\leq p}\left\vert \sum_{t=1}^{n}x_{i,t}\right\vert $ by $%
nb_{n,i}$ $\rightarrow $ $\infty $ sufficiently fast, while our main result
applies to a wild bootstrap theory for $\max_{1\leq i\leq p}\left\vert
\sum_{t=1}^{n}x_{i,t}\right\vert /n$. The tools used here are significantly
different than the Gaussian approximation literature where Slepian smart
path interpolation and Stein's leave-one-out method are common, cf. \cite%
{Chernozhukov_etal2013} and \cite{ZhangWu2017}. We derive a high dimensional
Rademacher-multiplier bootstrap for heavy tailed sample means, and apply the
main results to a high dimensional test for detecting significant heavy
tailed predictors.\medskip \newline
 \smallskip 
\newline
\end{abstract}

\setstretch{1.25}

\section{Introduction}

Let $\{x_{t}\}_{t=1}^{n}$ be a sample of random vectors $x_{t}$ $=$ $%
[x_{i,t}]_{i=1}^{p}$ $\in $ $\mathbb{R}^{p},$ where $x_{i,t}$ have pointwise
regularly varying tails:%
\begin{equation}
\mathbb{P}\left( \left\vert x_{i,t}\right\vert >x\right) =x^{-\alpha _{i}}%
\mathcal{L}_{i}(x)\text{, }\alpha _{i}\in (0,2)\text{ and slowly varying }%
\mathcal{L}_{i}:\mathbb{R}_{+}\rightarrow \mathbb{R}_{+}.  \label{RV}
\end{equation}%
Write $x_{i,t}$ $\in $ $\mathcal{RV}_{\alpha _{i}}$ to express (\ref{RV}).
Recall $\alpha _{i}$ $=$ $\arg \sup \{q$ $>$ $0$ $:$ $\mathbb{E}%
|x_{i,t}|^{q} $ $<$ $\infty \}$ thus $\alpha _{i}$ $\in $ $(0,2)$ implies a
second moment does not exist. We ignore the hairline infinite variance case $%
\alpha _{i}$ $=$ $2$ for notational convenience, while the more restrictive
multivariate regular variation property is not required %
\citep[cf.][]{Resnick1987}. Assume throughout $\mathbb{E}x_{i,t}$ $=$ $0$ if
a first moment exists ($\alpha _{i}$ $>$ $1$). When $p$ $>>n$ we have a high
dimensional setting, a commonality due to the enormous amount of available
data, survey techniques, and technology for data collection. Examples span
social, communication, bio-genetic, electrical, and engineering sciences to
name a few \citep[cf.][]{BuehlmannVanDeGreer2011,FanLvQi2011}.

Following seminal papers %
\citet{Chernozhukov_etal2013,Chernozhukov_etal2015,Chernozhukov_etal2017}
and \cite{Chern4_etal2022}, with key extensions for dependent data in \cite%
{ZhangWu2017} and \cite{ChangChenWu2024}, we seek a distribution
approximation theory for $\max_{1\leq i\leq p}|\sum_{t=1}^{n}x_{i,t}|$ after
appropriate normalization, allowing for $p/n$ $\rightarrow $ $\infty $,
physical dependence and the non-existence of a second moment. In the
multivariate normal domain of attraction case where $\max_{1\leq i\leq p}%
\mathbb{E}|x_{i,t}|^{2}$ $=$ $O(1)$ we know under mild conditions%
\begin{equation}
\sup_{z>0}\left\vert \mathbb{P}\left( \max_{1\leq i\leq p}\left\vert
\sum_{t=1}^{n}x_{i,t}\right\vert \leq \sqrt{n}z\right) -\mathbb{P}\left(
\max_{1\leq i\leq p}\left\vert \mathcal{Z}_{n,i}\right\vert \leq z\right)
\right\vert \leq \mathcal{K}n^{-\varphi }  \label{CCK}
\end{equation}%
where $\mathcal{K},\varphi $ $>$ $0$ are independent of $n$, and $\mathcal{Z}%
_{n,i}$ $\sim $ $N(0,\sigma _{n,i}^{2})$ with $\sigma _{n,i}^{2}$ $:=$ $%
\mathbb{E(}\sum_{t=1}^{n}x_{i,t}/\sqrt{n})^{2}$. This holds as long as $\ln
p=o(n^{c})$ for some $c$ $>$ $0$ that depends on dependence decay parameters
and global heterogeneity.

When variances are finite, $(i)$ aggregation $\sum_{t=1}^{n}x_{i,t}$ is
comprised of many small terms with high probability; $(ii)$ sample means
have the same $\sqrt{n}$ normalization and are uniformly approximable by
Gaussian laws $\max_{1\leq i\leq p}|\sum_{t=1}^{n}x_{i,t}/\sqrt{n}|$ $%
\approx $ $\max_{1\leq i\leq p}|\mathcal{Z}_{n,i}|$, cf. (\ref{CCK}), thus
dependence is fully captured by the covariance structure; $(iii)$ Gaussian
maxima concentrate around the extreme-value scale $\max_{1\leq i\leq p}|%
\mathcal{Z}_{n,i}|$ $\approx $ $\sqrt{2\ln (p)}$; and $(iv)$ Gaussian tails
decay exponentially fast enabling anti-concentration and therefore control
of maxima. The seminal toolset laid out in \cite{Chernozhukov_etal2013}
includes a smooth max approximation (i.e. log-exp bound) widely used in the
statistics, optimization and machine learning sciences; Slepian's smart path
interpolation for high dimensional expectations comparisons; and Stein's
leave-one-out method for controlling the approximation error when replacing
a non-Gaussian sum with a Gaussian vector.

In order to better understand the light tail case for the sake of
comparison, consider iid $\mathcal{Z}_{i}$ $\sim $ $N(0,1)$. Thus $\mathbb{P(%
}|\mathcal{Z}_{i}|$ $>$ $c)\leq 2\exp \{-c^{2}/2\}$, and by the union bound $%
\mathbb{P(}\max_{1\leq i\leq p}|\mathcal{Z}_{i}|$ $>$ $c)$ $\leq $ $2p\exp
\{-c^{2}/2\}$ $\leq $ $\eta $ $<$ $1$ when $\ln p$ $\leq $ $\ln (\eta /2)$ $%
+ $ $c^{2}/2$. Thus $\mathbb{P(}\max_{1\leq i\leq p}|\mathcal{Z}_{i}|$ $>$ $%
c)$ is bounded when $p$ scales \textit{exponentially} with $c$. Ultimately
when establishing high-dimensional Berry-Esseen or Gaussian coupling errors
via Slepian's smart path or Stein's method, the accumulated dimensional
errors scale as polynomial powers of $\ln (p)$ like $\ln (p)$ $=$ $o(n^{a})$
for some $a$ $>$ $0$ depending on the dependence setting. See, e.g., \cite%
{Chernozhukov_etal2013}, \cite{ZhangCheng2018}, \cite{JinWangWang2015}, \cite%
{ZhangWu2017}, \cite{ChangJiangShao2023}, and \cite{ChangChenWu2024}, cf. 
\cite{Hill2025test} and \cite{HillLi2025}.

Heavy tails $\alpha _{i}$ $<$ $2$, however, present a \textit{one big jump}
setting and far slower distribution tail decay. Consider iid Pareto $%
\mathcal{Z}_{i}$ with tail index $\alpha _{i}$ $\in $ $(0,2)$, $\mathbb{P(}|%
\mathcal{Z}_{i}|$ $>$ $c)$ $\sim $ $c^{-\alpha _{i}}$, $c$ $\geq $ $1$. Thus 
$\mathbb{P(}\max_{1\leq i\leq p}|\mathcal{Z}_{i}|$ $>$ $c)$ $\leq $ $%
2pc^{-\min_{1\leq i\leq p}\alpha _{i}}$ $\leq $ $\eta $ $<$ $1$ when $p$ $%
\leq $ $(\eta /2)c^{\min_{1\leq i\leq p}\alpha _{i}}$ revealing a polynomial
relationship.

Write $\bar{F}_{i}(y)$ $:=$ $\mathbb{P}(|x_{i,t}|$ $>$ $y)$. By Lemma \ref%
{lm:PnF_pd_het} below, a key uniform distribution approximation, for an
appropriate normalizing array $\{b_{n,i}$ $:$ $1$ $\leq $ $i$ $\leq $ $%
p\}_{n\geq 1}$, $\lim \inf_{n\rightarrow \infty }b_{n,i}$ $\geq $ $1$, we
prove under new forms of physical dependence and in the strictly heavy
tailed case $\max_{1\leq i\leq p}|\mathbb{P}(|\sum_{t=1}^{n}x_{i,t}|$ $>$ $%
nb_{n,i}y)$ $-$ $n\bar{F}_{i}(nb_{n,i}y)|$ $=$ $O(\max_{1\leq i\leq p}\{%
\mathcal{W}_{n,i}(n\bar{F}_{i}(nb_{n,i})^{\varpi _{i}}\})$ for some $\varpi
_{i}$ $\in $ $(0,1)$ depending on $\alpha _{i}$, and $\mathcal{W}_{n,i}$
depending on memory decay and heterogeneity, cf. \cite{Nagaev1979} and \cite%
{DenisovDiekerShneer2008}. We exploit one-big-jump and coupling arguments
that effectively replace the classic Stein-Chen bound for Poisson
approximations and a two-moment Poisson approximation %
\citep[cf.][]{Chen1975,ArratiaGoldsteinGordon1989,ArratiaGoldsteinGordon1990}%
. Then the Theorem \ref{thm:Main_frech} approximation for $\mathbb{P}%
(\max_{1\leq i\leq p}|\sum_{t=1}^{n}x_{i,t}|$ $>$ $nb_{n,i}y)$ is achieved
using a first and second order Bonferroni argument. We extend the physical
dependence property to tail and non-tail arrays, similar to ideas uniquely
developed in \citet{Hill2010,Hill2011}, alleviating the need for higher
moments.

Now define a heterogeneous Fr\'{e}chet law (a compound max-Stable-type):%
\begin{equation}
\mathcal{F}_{n}(y):=\exp \left\{ -\frac{1}{p}\sum_{i=1}^{p}y^{-\alpha
_{i}}\epsilon _{n,i}\right\} \text{ where }\epsilon _{n,i}:=pn\bar{F}%
_{i}(b_{n,i}n).  \label{En(y)}
\end{equation}%
We use the approximation $\mathbb{P}(|\sum_{t=1}^{n}x_{i,t}|$ $>$ $%
nb_{n,i}y) $ $\approx $ $n\bar{F}_{i}(nb_{n,i}y)$ under regularity
conditions to prove the main result: for any $c_{0}$ $>$ $0$%
\begin{equation}
\rho _{n}:=\sup_{y\in \lbrack c_{0},\infty )}\left\vert \mathbb{P}\left(
\max_{1\leq i\leq p}\frac{1}{nb_{n,i}}\left\vert
\sum_{t=1}^{n}x_{i,t}\right\vert \leq y\right) -\mathcal{F}%
_{n}(y)\right\vert \leq \mathcal{K}p\left( \mathcal{P}_{n}+\sqrt{\mathcal{U}%
_{n}}\right)  \label{rhon}
\end{equation}%
where $\mathcal{P}_{n}$ $\rightarrow $ $0$ contains serial dependence and
heterogeneity information, and $\mathcal{U}_{n}$ $\rightarrow $ $0$ contains
cross-coordinate tail probability information. We require $c_{0}$ $>$ $0$ to
ensure nondegenerate outcomes near the origin under (\ref{RV}).

If all coordinates have a unit tail index $\alpha _{i}$ $=$ $1$ then $%
\mathcal{F}_{n}(y)$ $=$ $\exp \{-\lambda _{n}y^{-1}\}$, a standard Fr\'{e}%
chet with unit shape\ and scale $\lambda _{n}$ $:=$ $1/p\sum_{i=1}^{p}%
\epsilon _{n,i}$. The compound form controls for heterogeneity across
coordinates, an important feature in many high dimensional data sets like
financial portfolios and genomic SNP arrays. Most of our approximating
errors are of order $O(pn\max_{1\leq i\leq p}\bar{F}_{i}(b_{n,i}n))$ or
similar, thus requiring $p$ $=$ $o(1/[n\max_{i\in \mathbb{N}}\bar{F}%
_{i}(b_{n,i}n)])$. This implies degeneracy $\mathcal{F}_{n}(y)$ $\rightarrow 
$ $1$ as $n$ $\rightarrow $ $\infty $ $\forall y$ $>$ $0$.

We use (\ref{rhon}) to provide an asymptotically valid Rademacher-multiplier
(wild) bootstrap for asymptotic inference for the max-mean $\max_{1\leq
i\leq p}|1/n\sum_{t=1}^{n}x_{i,t}|/n$, including a bootstapped confidence
band with correct asymptotic coverage. A numerical study verifies its
merits. These results are then applied to the problem of detecting
significant predictors in a high dimensional regression setting as in \cite%
{McKeagueQian2015}, \cite{McKeagueZhang2022} and \cite{Hill2026_sigpred},
except with heavy tailed covariates. In that setting we deliver a
Rademacher-multiplier bootstrapped p-value test with correct asymptotic size
and monotonic power against deviations from the null. Our application will
be of independent interest and appears to be unique in the literature.

The remainder of the paper is laid out as follows. Section \ref{sec:dep}
presents the main results, Section \ref{sec:boot} delivers the bootstrap
approximation, and in Section \ref{sec:appl} we apply the main results to
testing for significant predictors. Section \ref{sec:conclude} contains
concluding remarks, and technical proofs follow in Appendix \ref{app:proofs}%
. Omitted proofs, additional results, and a simulation study that analyzes
bootstrap confidence band coverage are relegated to the supplemental
material \cite{supp_mat_PD}.

We assume all random variables exist on the same complete measure space $%
(\Omega ,\mathcal{F},\mathbb{P})$ in order to side-step any measurability
issues concerning suprema \citep[e.g.][Appendix C]{Pollard1984}. $K$ $>$ $0$
is finite and may be different in different places. $\iota $ $>$ $0$ is tiny
and may be different in different places. $\mathbb{E}$ denotes the
expectations operator, and $\mathbb{E}_{\mathcal{A}}$ conditions on $%
\mathcal{A}$ $\mathcal{\subseteq }$ $\mathcal{F}$. $||x||_{q}$ $:=$ $(%
\mathbb{E}\left\vert x\right\vert ^{q})^{1/q}$ for scalar $x$. $\bar{F}%
_{i}(x)$ $:=$ $\mathbb{P}(|x_{i,t}|$ $>$ $x)$ and $F^{-1}(y)$ $:=$ $\inf \{x$
$:$ $F(x)$ $\geq $ $y\}$. $wpa1$ = \textquotedblleft \textit{with
probability approaching one}\textquotedblright .

\section{Fr\'{e}chet Approximations under Physical Dependence\label{sec:dep}}

We require Potter-type bounds for slowly and regularly varying functions,
expanded uniformly to high dimension 
\citep[cf.][Chapter
1.5]{Bingham_etal1987}. Let $0$ $<$ $\underline{a}$ $\leq $ $\bar{a}$ $<$ $%
\infty $ be fixed constants. By the Karamata representation theorem, slowly
varying $\mathcal{L}_{i}$ satisfies 
\begin{equation}
\mathcal{L}_{i}(x)=a_{i}(x)\exp \left\{ \int_{1}^{x}\frac{\varepsilon _{i}(u)%
}{u}du\right\}  \label{Karam}
\end{equation}%
for some\ $a_{i}$ $:$ $\mathbb{R}_{+}$ $\rightarrow $ $\mathbb{R}_{+}$ and $%
\varepsilon _{i}$ $:$ $\mathbb{R}_{+}$ $\rightarrow $ $\mathbb{R}$, $%
a_{i}(x) $ $\in $ $[\underline{a},\bar{a}]$, $a_{i}(x)$ $\rightarrow $ $%
a_{i} $ $\in $ $(0,\infty )$ and $\varepsilon _{i}(x)$ $\rightarrow $ $0$ as 
$x$ $\rightarrow $ $\infty $ \citep[e.g.][Theorem
1.3.1]{Bingham_etal1987}. We need a \textit{uniform} version of (\ref{Karam}%
) in order to yield a uniform Potter bound and related tail properties, cf.
Lemma \ref{lm:uni_pot} in Appendix \ref{app:lem}.

\begin{assumption}[\textbf{Uniform Tail Shape}]
\label{assum:tails}$\lim_{x\rightarrow \infty }\max_{1\leq i\leq p}|a_{i}(x)$
$-$ $a_{i}|$ $\rightarrow $ $0$, $a_{i}(x)$ $\in $ $[\underline{a},\bar{a}]$
uniformly on $x$ $\in $ $\mathbb{R}_{+}$ and $i$ $\in $ $\mathbb{N}$, and $%
\max_{i\in \mathbb{N}}\sup_{u\geq x_{0}}|\varepsilon _{i}(u)|$ $\rightarrow $
$0$ as $x_{0}$ $\rightarrow $ $\infty $.
\end{assumption}

Examples in which Assumption \ref{assum:tails} holds are easily constructed,
including higher order Paretian tails with uniformly bounded parameters.

\begin{example}[\textbf{{Higher Order Paretian}}]
\label{ex:par2}\normalfont Let $\bar{F}_{i}(x)$ $=$ $c_{i}x^{-\alpha _{i}}(1$
$+$ $\vartheta _{i}x^{-\beta _{i}}$ $+$ $\varpi _{i}x^{-\gamma _{i}})$ with $%
\beta _{i},c_{i},\gamma _{i},\vartheta _{i},\varpi _{i}$ $\in $ $(0,\infty )$
and $\alpha _{i}$ $\in $ $(0,2)$ uniformly in $i$. We show below by classic
arguments that (\ref{Karam}) holds with $a_{i}(x)$ $=$ $\mathcal{L}_{i}(1)$ $%
=$ $1$ $+$ $\vartheta _{i}$ $+$ $\varpi _{i}$ and%
\begin{equation*}
\varepsilon _{i}(x)=-\frac{\beta _{i}\vartheta _{i}x^{-\beta _{i}}+\gamma
_{i}\varpi _{i}x^{-\gamma _{i}}}{1+\vartheta _{i}x^{-\beta _{i}}+\varpi
_{i}x^{-\gamma _{i}}}.
\end{equation*}%
Then Assumption \ref{assum:tails} holds with $a_{i}$ $=$ $c_{i}(1$ $+$ $%
\vartheta _{i}$ $+$ $\varpi _{i})$, \underline{$a$} $=$ $\min_{i\in \mathbb{N%
}}c_{i}(1$ $+$ $\vartheta _{i}$ $+$ $\varpi _{i})$ $>$ $0$, $\bar{a}$ $=$ $%
\max_{i\in \mathbb{N}}c_{i}(1$ $+$ $\vartheta _{i}$ $+$ $\varpi _{i})$ $<$ $%
\infty $.

Now consider (\ref{Karam}). Use $\mathcal{L}_{i}(x)$ $=$ $c_{i}(1$ $+$ $%
\vartheta _{i}x^{-\beta _{i}}$ $+$ $\varpi _{i}x^{-\gamma _{i}})$ to yield%
\begin{equation*}
x\frac{\partial }{\partial x}\ln \left( \mathcal{L}_{i}(x)\right) =-\frac{%
\vartheta _{i}\beta _{i}x^{-\beta _{i}}+\varpi _{i}\gamma _{i}x^{-\gamma
_{i}}}{1+\vartheta _{i}x^{-\beta _{i}}+\varpi _{i}x^{-\gamma _{i}}}%
=\varepsilon _{i}(x)\Longrightarrow \frac{\partial }{\partial x}\ln \left( 
\mathcal{L}_{i}(x)\right) =\frac{\varepsilon _{i}(x)}{x}.
\end{equation*}%
Now integrate: $\ln \mathcal{L}_{i}(x)$ $-$ $\ln \mathcal{L}_{i}(1)$ $=$ $%
\int_{1}^{x}(\partial /\partial u)\ln \left( \mathcal{L}_{i}(u)\right) du$ $%
= $ $\int_{1}^{x}(\varepsilon _{i}(u)/u)du$. Hence $\mathcal{L}_{i}(x)$ $=$ $%
\mathcal{L}_{i}(1)\exp \{\int_{1}^{x}(\varepsilon _{i}(u)/u)du\}$. $%
\blacksquare $
\end{example}

\begin{example}[\textbf{{Logarithmic Decay}}]
\normalfont Let $\bar{F}_{i}(x)$ $=$ $c_{i}x^{-\alpha _{i}}(\ln (x))^{\beta
_{i}}$ with $\beta _{i},c_{i}$ $\in $ $(0,\infty )$ and $\alpha _{i}$ $\in $ 
$(0,2)$ uniformly in $i$. Then $a_{i}(x)$ $=$ $c_{i}$ and $\varepsilon
_{i}(x)$ $:=$ $\beta _{i}/\ln (x)$ and Assumption \ref{assum:tails} holds.
This follows by noting $\mathcal{L}_{i}(x)$ $=$ $c_{i}(\ln (x))^{\beta _{i}}$
thus $(\partial /\partial x)\ln \left( \mathcal{L}_{i}(x)\right) $ $=$ $%
\beta _{i}/[x\ln (x)]$. This yields%
\begin{equation*}
x\frac{\partial }{\partial x}\ln \left( \mathcal{L}_{i}(x)\right) =\frac{%
\beta _{i}}{\ln (x)}:=\varepsilon _{i}(x)\Longrightarrow \frac{\partial }{%
\partial x}\ln \left( \mathcal{L}_{i}(x)\right) =\frac{\varepsilon _{i}(x)}{x%
}.
\end{equation*}%
The remaining arguments mimic Example \ref{ex:par2}. $\blacksquare $
\end{example}

Now let $\{b_{n,i}\}$ satisfy $b_{n,i}$ $\simeq $ $n^{\zeta _{i}}$ for some $%
\zeta _{i}$ $>$ $0$. Then $n\max_{1\leq i\leq p}\bar{F}_{i}(b_{n,i}n)$ $%
\rightarrow $ $0$ under Assumption \ref{assum:tails} is easily verified once 
$\zeta _{i}$ $>$ $\max_{1\leq i\leq p}\{0,1/\alpha _{i}$ $-$ $1\}$, cf.
uniform Potter bound Lemma \ref{lm:uni_pot}. We work throughout with the
scaled sum $1/(nb_{n,i})\sum_{t=1}^{n}x_{i,t}$.

We augment the physical dependence [\textit{pd}] measure in 
\citet[Defn.
1]{Wu2005}, cf. \cite{WuMin2005}, to cover tail arrays and truncated arrays,
similar to \citet{Hill2010,Hill2011}, \cite{ZhangWu2017} and 
\citet[Section
2.1.3]{ChangChenWu2024}. Suppose for measurable functions $g_{i,t}(\cdot )$
that may depend on $(i,t)$, and for each $i$ iid $\epsilon _{i,t}$, 
\begin{equation*}
x_{i,t}=g_{i,t}(\epsilon _{i,t},\epsilon _{i,t-1},\ldots ).
\end{equation*}%
Examples include linear and nonlinear time series like switching, random
coefficient and (non)linear Markov processes, and random volatility like
GARCH. Now let $\{\epsilon _{i,t}^{\prime }\}$ be an independent copy of $%
\{\epsilon _{i,t}\}$ and define the coupled process 
\begin{equation}
x_{i,t}^{\prime }(m):=g_{i,t}(\epsilon _{i,t},\ldots ,\epsilon
_{i,t-m+1},\epsilon _{i,t-m}^{\prime },\epsilon _{i,t-m-1},\ldots )\text{
for }m=0,1,2,...  \label{xm}
\end{equation}

The $\mathcal{L}_{q}$-pd measure extended to two-\textit{tail events} $%
\boldsymbol{1}\{|x_{i,t}|$ $\geq $ $u\}$, one-\textit{tail events} like $%
\boldsymbol{1}\{x_{i,t}$ $\geq $ $u\}$, and\textit{\ truncated} $|x_{i,t}|%
\boldsymbol{1}\{|x_{i,t}|$ $<$ $u\}$ are defined as 
\begin{eqnarray*}
&&\text{\textit{two-tail} }\theta _{i,t}(m,u):=\left\Vert \boldsymbol{1}%
\left\{ \left\vert x_{i,t}\right\vert \geq u\right\} -\boldsymbol{1}\left\{
\left\vert x_{i,t}^{\prime }(m)\right\vert \geq u\right\} \right\Vert _{1} \\
&&\text{\textit{right-tail} }\theta _{i,t}^{(+)}(m,u):=\left\Vert 
\boldsymbol{1}\left\{ x_{i,t}\geq u\right\} -\boldsymbol{1}\left\{
x_{i,t}^{\prime }(m)\geq u\right\} \right\Vert _{1} \\
&&\text{\textit{left-tail} }\theta _{i,t}^{(-)}(m,u):=\left\Vert \boldsymbol{%
1}\left\{ x_{i,t}\leq -u\right\} -\boldsymbol{1}\left\{ x_{i,t}^{\prime
}(m)\leq -u\right\} \right\Vert _{1} \\
&&\text{\textit{truncated} }\check{\theta}_{i,t}^{(q)}(m,u):=\left\Vert
x_{i,t}\boldsymbol{1}\left\{ \left\vert x_{i,t}\right\vert <u\right\}
-x_{i,t}^{\prime }(m)\boldsymbol{1}\left\{ \left\vert x_{i,t}^{\prime
}(m)\right\vert <u\right\} \right\Vert _{q}.
\end{eqnarray*}%
We say $x_{i,t}$ is \textit{tail} $\mathcal{L}_{1}$-\textit{pd} or \textit{%
truncated} $\mathcal{L}_{q}$-\textit{pd}\ for each $i$ when $\sup_{u\geq
u_{0}}\sum_{m=0}^{\infty }\theta _{i,t}(m,u)$ $<$ $\infty $ or $\sup_{u\geq
u_{0}}\sum_{m=0}^{\infty }\check{\theta}_{i,t}^{(q)}(m,u)$ $<$ $\infty $\
for $u_{0}$ $>$ $0$ respectively. Since an $\mathcal{L}_{q}$ version $\theta
_{i,t}^{(q)}(m,u)$ $:=$ $||\boldsymbol{1}\{|x_{i,t}|$ $\geq $ $u\}$ $-$ $%
\boldsymbol{1}\{|x_{i,t}^{\prime }(m)|$ $\geq $ $u\}||_{q}$ $=$ $\theta
_{i,t}(m,u)^{1/q}$, working with $q$ $>$ $1$ does not add usable
information, while trivially $\theta _{i,t}(m,u)$ $\leq $ $\theta
_{i,t}^{(+)}(m,u)$ $+$ $\theta _{i,t}^{(-)}(m,u)$.

The \textit{pd} property is asymmetrically equivalent to the mixingale
property \cite{Hill2025}. Thus \textit{tail} $\mathcal{L}_{1}$-\textit{pd}
is linked to the extremal-NED property in \cite{Hill2010,Hill2011} since
mixingale nests NED \citep[Chap. 17]{Davidson1994}, and covers $\alpha $%
-mixing, $\tau ^{(q)}$-mixing, non-mixing and mixingale arrays once
uniformity over $u$ is imposed \citep{Wu2005,WuMin2005,Hill2025}. Wu's (%
\citeyear{Wu2005}) $\mathcal{L}_{q}$-\textit{pd} property for some $q$ $\geq 
$ $1$ implies \textit{tail} $\mathcal{L}_{1}$-\textit{pd} under mild
additional conditions. The converse direction is more complicated because $%
\boldsymbol{1}\{|x_{i,t}|$ $\geq $ $u\}$ only relates binary information
about an unsigned $|x_{i,t}|$ \citep[see][Appendix C]{supp_mat_PD}.

It is convenient to sequester memory decay and define aggregations. Define%
\begin{eqnarray}
&&\theta _{i}(h):=\frac{\theta _{i,t}(h,u)}{\phi _{i}(u)\psi _{i,t}}\text{, }%
\Theta _{i}^{(q)}(m):=\sum_{h=m}^{\infty }\theta _{i}(h)^{1/q}\text{ and }%
\Theta _{i}^{(q)}:=\sum_{m=1}^{\infty }\Theta _{i}^{(q)}(m)  \label{th_ident}
\\
&&\check{\theta}_{i}^{(q)}(h):=\frac{\check{\theta}_{i,t}^{(q)}(h,u)}{\check{%
\psi}_{i,t}(u)\left\{ 1+\check{\phi}_{i}(u)\right\} }\text{, }\check{\Theta}%
_{i}^{(q)}(m):=\sum_{h=m}^{\infty }\check{\theta}_{i}^{(q)}(h)\text{ and }%
\check{\Theta}_{i}^{(q)}:=\sum_{m=1}^{\infty }\check{\Theta}_{i}^{(q)}(m). 
\notag
\end{eqnarray}%
Thus, since $\theta _{i,t}^{(q)}(h)$ $=$ $\phi _{i}(u)\psi _{i,t}\theta
_{i}^{(q)}(h)$, the component $\theta _{i}^{(q)}(h)$ only contains
dependence decay information. See \citet[Appendix C]{supp_mat_PD} for
examples. It is easily verified that $(\Theta _{i}^{(q)},\check{\Theta}%
_{i}^{(q)})$ $=$ $0$ under serial independence, and in general $\max_{i\in 
\mathbb{N}}\{\Theta _{i}^{(1)}\vee \check{\Theta}_{i}^{(2)}\}$ $\leq $ $K$
under Assumption \ref{assum:dep}.

Let $u_{0}$ $>$ $0$ be arbitrary. Although we assume stationarity over $t$
to focus ideas, all that follows can be extended to non-stationary cases by
generalizing (\ref{RV}) \citep[e.g.][]{QuintosFanPhillips2001,deHaanZhou2021}%
.

\begin{assumption}[\textbf{Dependence}]
\label{assum:dep} $\ \ \medskip $\newline
$a.$ $\{x_{i,t}\}$ are for each $t$ identically distributed random variables 
$x_{i,t}$ $\in $ $\mathcal{RV}_{\alpha _{i}}$, $\alpha _{i}$ $\in $ $(0,2)$%
.\medskip \newline
$b.$ $x_{i,t}$ is \emph{one-tailed} $\mathcal{L}_{1}$-\emph{pd}: $\theta
_{i,t}^{(-)}(m,u)$ $\vee $ $\theta _{i,t}^{(+)}(m,u)$ $\leq $ $K\phi
_{i}(u)\psi _{i,t}(1\vee m)^{-\lambda _{i}}$, $\min_{i\in \mathbb{N}}\lambda
_{i}$ $>$ $4$, $\min_{i,t\in \mathbb{N}}\psi _{i,t}$ $>$ $0$, and $\phi
_{i}(u)$ $\leq $ $K(u^{-1}\bar{F}_{i}(u))^{2/3}$.$\medskip $\newline
$c.$ $x_{i,t}$ is \emph{truncated} $\mathcal{L}_{2}$-\emph{pd}: $\check{%
\theta}_{i,t}^{(q)}(m,u)$ $\leq $ $\check{\psi}_{i,t}(u)\{1$ $+$ $\check{\phi%
}_{i}(u)\}(1\vee m)^{-\lambda _{i}}$ for some $q$ $\geq $ $2$, $\min_{i\in 
\mathbb{N}}\lambda _{i}$ $>$ $4$, $\inf_{u\geq u_{0}}\min_{i,t\in \mathbb{N}}%
\check{\psi}_{i,t}(u)$ $\geq $ $1$, $\check{\psi}_{i,t}(u)$ $\leq $ $%
2||x_{i,t}\boldsymbol{1}\{|x_{i,t}|$ $<$ $u\}||_{q}$, and $\check{\phi}%
_{i}(u)$ $\leq $ $K\{u^{-1}\bar{F}_{i}(u)\}^{\varsigma _{i}}$ where $%
\min_{i\in \mathbb{N}}\varsigma _{i}$ $>$ $0$.\medskip \newline
$d.$ Let $\{b_{n,i}$ $:$ $1$ $\leq $ $i$ $\leq $ $p\}_{n\geq 1}$, $b_{n,i}$ $%
>$ $0$, satisfy $b_{n,i}$ $\simeq $ $n^{\zeta _{i}}$ for some $\zeta _{i}$ $%
> $ $\{(2$ $-$ $\alpha _{i})/\alpha _{i}\}\vee \{(\alpha _{i}^{2}$ $+$ $%
1)/\alpha _{i}\}$.
\end{assumption}

Write compactly%
\begin{equation*}
\bar{\psi}_{i,n}:=\max_{1\leq i\leq p}\psi _{i,t}.
\end{equation*}

\begin{remark}
\normalfont See Lemma C.1 and Examples 1-3 in \citet[Appendix C]{supp_mat_PD}
for related properties and verification of ($b$) and ($c$) for linear and
GARCH processes. Conventional $\mathcal{L}_{p}$-\emph{pd}, $p$ $\geq $ $1$,
need not hold due to heavy tailed innovations, while $\mathcal{L}_{p}$-\emph{%
pd} is not well defined on $(0,1)$ 
\citep[cf.][Def.'s
1-3, Theorems 1-2]{Wu2005}.
\end{remark}

\begin{remark}
\normalfont Assumptions ($b$) and ($c$) do not require additional moment
conditions on $x_{i,t}$. However, from \citet[Lemma C.1]{supp_mat_PD} Wu's (%
\citeyear{Wu2005}) $\mathcal{L}_{q}$-pd for $q$ $\geq $ $1$ with constants $%
\psi _{i,t}$ suffices for both \emph{tail} $\mathcal{L}_{1}$-pd and\emph{\
truncated} $\mathcal{L}_{p}$-pd for $p$ $>$ $q$ with the ascribed properties
in ($b$), and in ($c$) with $\check{\psi}_{i,t}(u)$ $=$ $\psi
_{i,t}^{(q-p)/(q+1)}$ $\forall u$. A non-moment sigma-field based dependence
property alleviates this entanglement entirely, e.g. $\alpha $-mixing.
However, $\alpha $-mixing implies mixingale \citep[cf.][]{McLeish1975}, and
mixingale implies $\mathcal{L}_{q}$-pd \citep{Hill2025}, making physical
dependence more inclusive. Finally, recall \emph{one-tailed} $\mathcal{L}%
_{1} $-\emph{pd} under ($b$) implies \emph{two-tailed} $\mathcal{L}_{1}$-%
\emph{pd}, thus $\theta _{i,t}(m,u)$ $\leq $ $2\phi _{i}(u)\psi _{i,t}(1\vee
m)^{-\lambda _{i}}$.
\end{remark}

\begin{remark}
\normalfont In general by Minkowski'e inequality $\check{\theta}%
_{i,t}^{(q)}(m,u)$ $\leq $ $2||x_{i,t}\boldsymbol{1}\{|x_{i,t}|$ $<$ $%
u\}||_{q}$, thus without loss of generality $\check{\psi}_{i,t}(u)$ $\leq $ $%
2||x_{i,t}\boldsymbol{1}\{|x_{i,t}|$ $<$ $u\}||_{q}$. Similarly, $\theta
_{i,t}^{(\cdot )}(m,u)$ $\in $ $[0,1]$ implies $\bar{\psi}_{i,n}$ $\leq $ $2$%
.
\end{remark}

\begin{remark}
\normalfont The \emph{tail} $\mathcal{L}_{1}$-\emph{pd} restriction $\phi
_{i}(u)$ $\leq $ $K(u^{-1}\bar{F}_{i}(u))^{2/3}$ can be generalized to $\phi
_{i}(u)$ $\leq $ $K(u^{-1}\bar{F}_{i}(u))^{\chi _{i}}$ for $\chi _{i}$ $\in $
$(0,1)$ at the expense of added notation.
\end{remark}

\begin{remark}
\normalfont In ($c$) we bound the\emph{\ truncated} $\mathcal{L}_{2}$-pd
constants uniformly from below $\check{\psi}_{i,t}(u)$ $\geq $ $1$ as a
convenience to ease proofs at little cost.
\end{remark}

\begin{remark}
\normalfont Technically we only need $b_{n,i}$ $\rightarrow $ $\infty $
under the very heavy tail cases $0<\alpha _{i}\leq 1$. But unless $b_{n,i}$ $%
\rightarrow $ $\infty $ sufficiently fast in any tail case we only achieve $%
p $ $=$ $o(n)$, neglecting high dimensional cases as $n$ $\rightarrow $ $%
\infty $. Ultimately, $b_{n,i}$ $\rightarrow $ $\infty $ when $0<\alpha
_{i}\leq 1$\ ensures $\sup_{y\in \lbrack c_{0},\infty )}\max_{1\leq i\leq p}|%
\mathbb{P}(|\sum_{t=1}^{n}x_{i,t}|$ $>$ $yb_{n,i}n)$ $-$ $n\bar{F}_{i}\left(
yb_{n,i}n\right) |$ is of order at least $O(\max_{1\leq i\leq p}(\mathcal{W}%
_{n,i}[n\bar{F}_{i}(b_{n,i}n)]^{1-\iota }))$ modulo heterogeneity and memory
parameters contained in $\mathcal{W}_{n,i}$. Indeed, $n\bar{F}_{i}(n)$ $=$ $%
n^{1-\alpha _{i}}\mathcal{L}_{i}(n)(1$ $+$ $o(1))$ $\rightarrow $ $\infty $
when $\alpha _{i}$ $\in $ $(0,1)$, thus $n\bar{F}_{i}\left( yb_{n,i}n\right) 
$ fails to yield a probability unless $b_{n,i}$ $\rightarrow $ $\infty $.
Cf. Lemma \ref{lm:PnF_pd_het}.
\end{remark}

In order to characterize the required bound on $p$, define for tiny $\iota $ 
$>$ $0$ 
\begin{eqnarray*}
&&\mathcal{W}_{n,i}:=\left[ 1+\bar{\psi}_{i,n}^{1/2}\right] \times \left[
1+\Theta _{i}^{(2)}+\left[ \check{\Theta}_{i}^{(2)}\right] ^{2/3}+\left[ 
\check{\Theta}_{i}^{(2)}\right] ^{2}+\left[ \check{\Theta}_{i}^{(2)}\left( 
\frac{1}{\left( n\bar{F}_{i}(b_{n,i}n)\right) ^{\iota }}\right) \right] ^{2}%
\right] \\
&&\mathcal{J}_{n,i}:=\left[ \left( n\bar{F}_{i}(b_{n,i}n)\right) ^{1-\iota }%
\right] \vee \left[ \frac{1}{n^{\zeta _{i}/3}}\left( n\bar{F}%
_{i}(b_{n,i}n)\right) ^{1/2+\iota }\right] ,
\end{eqnarray*}%
and define the event%
\begin{equation}
\mathcal{E}_{n,i}(y):=\left\{ \frac{1}{b_{n,i}}\left\vert
\sum_{t=1}^{n}x_{i,t}\right\vert >ny\right\} .  \label{Hni}
\end{equation}%
Now define key components characterizing $p$ $=$ $o(1/[\mathcal{P}_{n}$ $+$ $%
\sqrt{\mathcal{U}_{n}}])$ in Theorem \ref{thm:Main_frech} below, 
\begin{eqnarray}
&&\mathcal{U}_{n}:=\max_{i,j\in \{\mathbb{N}:i\neq j\}}\sup_{y\geq c_{0}}%
\mathbb{P}\left( \mathcal{E}_{n,i}(y),\mathcal{E}_{n,j}(y)\right)  \label{UP}
\\
&&\mathcal{P}_{n}:=\max_{i\in \mathbb{N}}n\bar{F}_{i}\mathbb{(}%
b_{n,i}n)+\max_{i\in \mathbb{N}}\left\{ \mathcal{W}_{n,i}\mathcal{J}%
_{n,i}\right\} .  \notag
\end{eqnarray}%
Elementarily $\mathcal{U}_{n}$ $\leq $ $\max_{i\in \mathbb{N}}\sup_{y\geq
c_{0}}\mathbb{P}(\mathcal{E}_{n,i}(y))$ $\leq $ $\mathcal{P}_{n}$, while the
construction of scaling sequences $\{b_{n,i}\}$ ensures $(\mathcal{U}_{n},%
\mathcal{P}_{n})$ $=$ $o(1)$.

We require a work-horse asymptotic approximation for the coordinate-wise law
governing $(nb_{n,i})^{-1}\sum_{t=1}^{n}x_{i,t}$.

\begin{lemma}[\textbf{Uniform Tail Probability Approximation}]
\label{lm:PnF_pd_het}Let Assumptions \ref{assum:tails} and \ref{assum:dep}
hold. Then for $b_{n,i}$ $\simeq $ $n^{\zeta _{i}}$ with $\zeta _{i}$ $%
>(2-\alpha _{i})/\alpha _{i}$ and any $c_{0}$ $>$ $0$%
\begin{eqnarray*}
&&\max_{1\leq i\leq p}\left\{ \sup_{y\geq c_{0}}\left\vert \mathbb{P}\left( 
\frac{1}{b_{n,i}}\left\vert \sum_{t=1}^{n}x_{i,t}\right\vert >yn\right) -n%
\bar{F}_{i}\left( yb_{n,i}n\right) \right\vert \right\} \\
&&\text{ \ \ \ \ \ \ \ }=O\left( \max_{1\leq i\leq p}\left\{ \mathcal{W}%
_{n,i}\times \left[ \left( n\bar{F}_{i}(b_{n,i}n)\right) ^{1-\iota }\vee 
\frac{1}{n^{\zeta _{i}/3}}\left( n\bar{F}_{i}(b_{n,i}n)\right) ^{1/2+\iota }%
\right] \right\} \right) .
\end{eqnarray*}
\end{lemma}

The main result of the paper follows. Recall from (\ref{En(y)}) $\mathcal{F}%
_{n}(y)$ $:=$ $\exp \{-1/p\sum_{i=1}^{p}y^{-\alpha _{i}}\epsilon _{n,i}\}$
where $\epsilon _{n,i}$ $:=$ $pn\bar{F}_{i}(b_{n,i}n)$.

\begin{theorem}[\textbf{Fr\'{e}chet Approximation under Heavy Tails}]
\label{thm:Main_frech}Under Assumptions \ref{assum:tails} and \ref{assum:dep}
and 
\begin{equation}
p=o\left( 1/\left[ \mathcal{P}_{n}+\sqrt{\mathcal{U}_{n}}\right] \right)
\label{po1}
\end{equation}%
it follows for any $c_{0}$ $>$ $0$,%
\begin{equation}
\sup_{y\geq c_{0}}\left\vert \mathbb{P}\left( \max_{1\leq i\leq p}\left\vert 
\frac{1}{nb_{n,i}}\sum_{t=1}^{n}x_{i,t}\right\vert \leq y\right) -\mathcal{F}%
_{n}(y)\right\vert =O\left( p\left[ \mathcal{P}_{n}+\sqrt{\mathcal{U}_{n}}%
\right] \right) \rightarrow 0.  \label{supPE}
\end{equation}
\end{theorem}

\begin{remark}
\normalfont The dependence terms contained in $\mathcal{W}_{n,i}$ and
therefore $\mathcal{P}_{n}$ do not contribute to the bound on the feasible
rate $p$ $\rightarrow $ $\infty $ because $\max_{1\leq i\leq p}\mathcal{W}%
_{n,i}$ $=$ $O(1)$ by construction.
\end{remark}

\begin{remark}
\label{rm:po}\normalfont Since $\mathcal{U}_{n}$ $\leq $ $\max_{i\in \mathbb{%
N}}\sup_{y\geq c_{0}}\mathbb{P}(\mathcal{E}_{n,i}(y))$ $\leq $ $\mathcal{P}%
_{n}$ then (\ref{po1}) holds sufficiently when $p$ $=$ $o(1/\sqrt{\mathcal{P}%
_{n}})$. Under global cross-coordinate independence $\mathcal{U}_{n}$ $\leq $
$\mathcal{P}_{n}^{2}$, yielding the greatest upper bound $p$ $=$ $o(1/%
\mathcal{P}_{n})$.
\end{remark}

Use Lemma \ref{lm:uni_pot}, $1$ $\leq $ $\mathcal{W}_{n,i}$ $=$ $O(1)$\ and
scale $b_{n,i}$ $\simeq $ $n^{\zeta _{i}}$\ to deduce%
\begin{align*}
& & \frac{1}{\mathcal{P}_{n}}& =\frac{1}{\max\limits_{i\in \mathbb{N}%
}\left\{ \left( n\bar{F}_{i}(b_{n,i}n)\right) ^{1-\iota }+\frac{1}{n^{\zeta
_{i}/3}}\left( n\bar{F}_{i}(b_{n,i}n)\right) ^{1/2+\iota }\right\} } \\
& & & \geq \frac{1}{\max\limits_{i\in \mathbb{N}}\left\{ n^{1-\alpha
_{i}(1+\zeta _{i})+\iota }+n^{1/2-\alpha _{i}(1+\zeta _{i})/2-\zeta
_{i}/3+\iota }\right\} }\geq n^{2c}
\end{align*}%
where%
\begin{equation*}
2c=\min_{i\in \mathbb{N}}\left\{ \left( \alpha _{i}\left( 1+\zeta
_{i}\right) -1+\iota \right) \wedge \left( \frac{\alpha _{i}-1}{2}+\zeta
_{i}\left( \frac{\alpha _{i}}{2}+\frac{1}{3}\right) +\iota \right) \right\} .
\end{equation*}%
Notice $(\alpha _{i}$ $-$ $1)/2$ $+$ $\zeta _{i}(\alpha _{i}/2$ $+$ $1/3)$ $%
> $ $0$ follows directly from $\zeta _{i}$ $>$ $(2$ $-$ $\alpha _{i})/\alpha
_{i}$ under Assumption \ref{assum:dep}.c.

Coupling the preceding with Remark \ref{rm:po} proves the following on
dimension growth. In particular, bound (\ref{po1}) reduces to 
\begin{equation}
p=o(n^{c})\text{ for }c:=\frac{1}{2}\min_{i\in \mathbb{N}}\left\{ \left(
\alpha _{i}\left( 1+\zeta _{i}\right) -1+\iota \right) \wedge \left( \frac{%
\alpha _{i}-1}{2}+\zeta _{i}\left( \frac{\alpha _{i}}{2}+\frac{1}{3}\right)
+\iota \right) \right\} .  \label{pnc}
\end{equation}%
We therefore have a true high dimensional setting $c$ $>$ $1$ permitting $%
p/n $ $\rightarrow $ $\infty $ only when scales $b_{n,i}$ $\simeq $ $%
n^{\zeta _{i}}$ for large enough $\zeta _{i}$:%
\begin{equation}
\zeta _{i}>\left( \frac{3-\alpha _{i}}{\alpha _{i}}\right) \vee \left( \frac{%
5-\alpha _{i}}{\alpha _{i}+2/3}\right) \vee \left( \frac{\alpha _{i}^{2}+1}{%
\alpha _{i}}\right) .  \label{xsi}
\end{equation}%
The first term dominates on $\alpha _{i}$ $\in $ $(0,3/4]$, the second on $%
(3/4,1.201]$, and the third on $(1.201,2)$. We summarize these details in
the final result of this section.

\begin{corollary}[\textbf{{Dimension Growth}}]
\label{cor:p} \ Under Assumptions \ref{assum:tails} and \ref{assum:dep}, and
(\ref{po1}), the Kolmogorov property (\ref{supPE}) holds as long as (\ref%
{pnc}) holds. Hence, $p/n$ $\rightarrow $ $\infty $ is possible when $%
b_{n,i} $ $\simeq $ $n^{\zeta _{i}}$ with (\ref{xsi}).
\end{corollary}

\begin{example}[$\boldsymbol{p/n\rightarrow }\infty $]
\normalfont Under the following conditions $p/n$ $\rightarrow $ $\infty $
holds. If all $\alpha _{i}$ $\in $ $1.5$ then all $\zeta _{i}$ $>$ $13/6$.
If $\min_{i\in \mathbb{N}}\alpha _{i}$ $=$ $1.25$ then $\zeta _{i}$ $>$ $%
41/20$. If $\max_{i\in \mathbb{N}}\alpha _{i}$ $=$ $3/4$ then all $\zeta
_{i} $ $>$ $3$.
\end{example}

\section{Wild Bootstrap\label{sec:boot}}

The sequence of approximating laws $\{\mathcal{F}_{n}(y)\}$ depends on
nuisance tail indices $\{\alpha _{i}\}$. We therefore turn to block
bootstrap inference. In the extant Gaussian approximation literature, using
classic arguments the bootstrap multiplier $\xi _{t}$ is iid with zero mean,
unit variance and finite fourth moment. Arguments are simplified classically
under $\xi _{t}$ $\sim $ $N(0,1)$ since conditional on the sample $1/\sqrt{n}%
\sum_{t=1}^{n}x_{i,t}\xi _{t}$ $\sim $ $N(0,1/n\sum_{t=1}^{n}x_{i,t}^{2})$.
Thus using the bootstrap mean $\max_{1\leq i\leq p}1/\sqrt{n}%
|\sum_{t=1}^{n}x_{i,t}\xi _{t}|$ for inference becomes meaningful when
\linebreak $\max_{1\leq i,j\leq p}|1/n\sum_{s,t=1}^{n}(x_{i,s}x_{j,t}$ $-$ $%
\mathbb{E}x_{i,s}x_{j,t})|$ $\rightarrow $ $0$. Block or parametric
bootstrapping is used in serial dependence cases %
\citep[e.g.][]{ChangChenWu2024,Hill2025test,HillLi2025}.

In our setting $\xi _{t}$ are block-wise independent Rademacher to account
for heavy tails. Moreover, generally we do not use a conditional approach
leading to convergence in distribution \textit{in probability} as in, e.g., 
\cite{GineZinn1990} and \cite{Chernozhukov_etal2013}, because the
conditional law and the sequence of approximating unconditional laws belong
to different classes.

Let $B_{n}$ be a pre-set block size, $1\leq B_{n}<n$, $B_{n}$ $\rightarrow $ 
$\infty $ and $B_{n}/n^{1-\iota }$ $\rightarrow $ $0$ for some tiny $\iota $ 
$>$ $0$. The number of blocks is $\mathcal{N}_{n}$ $=$ $[n/B_{n}]$. If
independence were known then $B_{n}$ $=$ $1$, or if finite or $\mathcal{M}$%
-dependence were known then $B_{n}$ $=$ $\mathcal{M}$ $\in $ $\mathbb{N}$
(assuming $\mathcal{M}$ $<$ $n$). Now define index sets $\mathfrak{I}_{s}$ $%
:=$ $\{(s$ $-$ $1)B_{n}$ $+$ $1,\dots ,sB_{n}\}$ with $s$ $=$ $1,\dots ,%
\mathcal{N}_{n}$, and $\mathfrak{I}_{\mathcal{N}_{n}+1}$ $=$ $\{\mathcal{N}%
_{n}B_{n},...,n\}$. Generate iid Rademacher random numbers $\{\eta
_{1},\dots ,\eta _{\mathcal{N}_{n}}\}$, and define the multiplier $\xi _{t}$ 
$=$ $\eta _{s}$ if $t$ $\in $ $\mathfrak{I}_{s}$; thus $\xi _{t}$ $=$ $\eta
_{t}$ under independence, and otherwise $\xi _{t}$ is $B_{n}$-blockwise
dependent.

The bootstrap is asymptotically valid both unconditionally and
conditionally. Define the sample $\mathcal{X}_{n}$ $:=$ $\{x_{t}\}_{t=1}^{n}$
and%
\begin{eqnarray*}
&&\rho _{n}^{\prime }:=\sup_{y\geq c_{0}}\left\vert \mathbb{P}\left(
\max_{1\leq i\leq p}\left\vert \frac{1}{nb_{n,i}}\sum_{t=1}^{n}x_{i,t}\right%
\vert >y\right) -\mathbb{P}\left( \max_{1\leq i\leq p}\left\vert \frac{1}{%
nb_{n,i}}\sum_{t=1}^{n}x_{i,t}\xi _{t}\right\vert >y\right) \right\vert \\
&&\rho _{n}^{\prime }(\mathcal{X}_{n}):=\sup_{y\geq c_{0}}\left\vert \mathbb{%
P}\left( \max_{1\leq i\leq p}\left\vert \frac{1}{nb_{n,i}}%
\sum_{t=1}^{n}x_{i,t}\right\vert >y\right) -\mathbb{P}\left( \max_{1\leq
i\leq p}\left\vert \frac{1}{nb_{n,i}}\sum_{t=1}^{n}x_{i,t}\xi
_{t}\right\vert >y|\mathcal{X}_{n}\right) \right\vert
\end{eqnarray*}

\begin{theorem}[\textbf{High Dimensional Bootstrap Validity under Heavy
Tails }]
\label{thm:boot}Let Assumptions \ref{assum:tails}-\ref{assum:dep} hold and
let $p$ $=$ $o(1/[n\max_{i\in \mathbb{N}}\bar{F}_{i}\left( b_{n,i}n\right)
]) $.\medskip \newline
$a$. Unconditionally\emph{\ }$\rho _{n}^{\prime }$ $=$ $O(pn\max_{1\leq
i\leq p}\bar{F}_{i}\left( b_{n,i}n\right) )$ $\rightarrow $ $0$.$\medskip $%
\newline
$b$. Conditionally\emph{\ }$\rho _{n}^{\prime }(\mathcal{X}_{n})$ $\leq $ $%
\rho _{n}^{\prime }$ $+$ $O_{p}(pn\max_{1\leq i\leq p}\bar{F}_{i}\left(
b_{n,i}n\right) )$ $\overset{p}{\rightarrow }$ $0.$
\end{theorem}

Theorems \ref{thm:Main_frech} and \ref{thm:boot} require scales $b_{n,i}$ $%
\simeq $ $n^{\zeta _{i}}$ for some $\zeta _{i}$ $\geq $ $\underline{\zeta }%
_{i}$ and sufficiently large lower bound $\underline{\zeta }_{i}$ $>$ $0$,
cf. Assumption \ref{assum:dep}.d. Set a common greatest lower bound%
\begin{equation}
\underline{\zeta }:=\max_{1\leq i\leq p}\left\{ \frac{2-\alpha _{i}}{\alpha
_{i}}\vee \frac{\alpha _{i}^{2}+1}{\alpha _{i}}\right\} .  \label{xi_min}
\end{equation}%
Thus $\underline{\zeta }$ $\geq $ $2/\min_{1\leq i\leq p}\{\alpha _{i}\}$ $-$
$1$. We yield a theory for the sample mean $\max_{1\leq i\leq
p}|1/n\sum_{t=1}^{n}x_{i,t}|$ when the scale $b_{n,i}$ $=$ $b_{n}$ $:=$ $an^{%
\underline{\zeta }}$ no longer depends on $i$. Use Theorem \ref{thm:boot}
and uniform Potter bounds Lemma \ref{lm:uni_pot} to yield the bound $p$ $=$ $%
o(n^{\min_{i\in \mathbb{N}}\{\alpha _{i}\}(1+\underline{\zeta })-1-\iota })$%
, where $p/n$ $\rightarrow $ $\infty $ when $p$ $\simeq $ $n^{c}$ for $c$ $%
\in $ $(1,\min_{i\in \mathbb{N}}\{\alpha _{i}\}(1$ $+$ $\underline{\zeta })$ 
$-$ $1$ $-$ $\iota )$.

\begin{corollary}[\textbf{{Homogeneous Scales and Bootstrap}}]
\label{cor:homog_boot}Let Assumptions \ref{assum:tails}-\ref{assum:dep} hold
with $b_{n,i}$ $=$ $b_{n}$ $:=$ $an^{\underline{\zeta }}$ for some $a$ $>$ $%
0 $ and all $i$. Then $\rho _{n}^{\prime }$ $\rightarrow $ $0$ and $\rho
_{n}^{\prime }(\mathcal{X}_{n})$ $\rightarrow $ $0$ provided $p$ $=$ $%
o(1/[n\max_{i\in \mathbb{N}}\bar{F}_{i}\left( b_{n}n\right) ])$ $=$ $%
o(n^{\min_{i\in \mathbb{N}}\{\alpha _{i}\}(1+\underline{\zeta })-1-\iota })$.
\end{corollary}

Application of Theorem \ref{thm:boot} and Corollary \ref{cor:homog_boot} is
straightforward for confidence interval approximation. Define $\mathcal{M}%
_{n}$ $:=$ $\max_{1\leq i\leq p}|(nb_{n,i})^{-1}\sum_{t=1}^{n}x_{i,t}|$, let 
$\tau $ $\in $ $(0,1)$, let $\{\xi _{t,r}\}_{t=1}^{n}$ be the $r^{th}$
independently drawn sample of blockwise dependent Rachemacher $\xi _{t,r}$,
and write the $r^{th}$ bootstrap maximum%
\begin{equation*}
\mathcal{M}_{n,r}^{(\xi )}:=\max_{1\leq i\leq p}\left\vert \frac{1}{nb_{n,i}}%
\sum_{t=1}^{n}x_{i,t}\xi _{t,r}\right\vert \text{, }r=1,...,\mathcal{R}.
\end{equation*}%
Let $\mathbb{\hat{P}}_{n}(\mathcal{M}_{n,1}^{(\xi )}$ $\leq $ $y|\mathcal{X}%
_{n})$ be the empirical distribution function, and define the sample
quantile $\hat{q}_{n,\mathcal{R}}(\tau )$ $:=$ $\inf \{y$ $:$ $\mathbb{\hat{P%
}}_{n}(\mathcal{M}_{n,1}^{(\xi )}$ $\leq $ $y|\mathcal{X}_{n})$ $\geq $ $%
\tau \}$. The bootstrapped $1$ $-$ $\tau $ confidence interval is 
\begin{equation*}
\mathcal{C}_{n,\mathcal{R}}^{(\xi )}(\tau ):=\left[ \hat{q}_{n,\mathcal{R}%
}(\tau /2),\hat{q}_{n,\mathcal{R}}(1-\tau /2)\right] .
\end{equation*}

\begin{theorem}[\textbf{Bootstrap CI Coverage under Heavy Tails}]
\label{thm:CI}Let Assumptions \ref{assum:tails}-\ref{assum:dep} and $%
\mathcal{R}$ $=$ $\mathcal{R}_{n}$ $\rightarrow $ $\infty $ hold. Let scale $%
b_{n,i}$ $\simeq $ $n^{\zeta _{i}}$ and block size $B_{n}$ $\simeq $ $%
n^{\beta }$\ with $\beta $ $\in $ $(0,1)$ and $\zeta _{i}\geq $ $(3$ $+$ $%
2\beta $ $+$ $\upsilon $ $+$ $\Delta \zeta )/\alpha _{i}$ $-$ $1$ for some $%
\upsilon $ $>$ $0$, and assume geometric \emph{truncated }$\mathcal{L}_{2}$-%
\emph{pd}. Then when $p$ $=$ $o(1/[n\max_{i\in \mathbb{N}}\bar{F}_{i}\left(
b_{n,i}n\right) ])$,%
\begin{equation*}
\mathbb{P}\left( \mathcal{M}_{n}\in \mathcal{C}_{n,\mathcal{R}_{n}}^{(\xi
)}(\tau )\right) =1-\tau +O_{p}\left( \frac{1}{\sqrt{\mathcal{R}_{n}}}%
\right) +O_{p}\left( pn\max_{1\leq i\leq p}\bar{F}_{i}(nb_{n,i})\right)
\rightarrow 1-\tau .
\end{equation*}
\end{theorem}

Now use a common scale $b_{n,i}$ $=$ $b_{n}$ $:=$ $an^{\underline{\zeta }}$
and block size $B_{n}$ $\simeq $ $n^{\beta }$\ with $\beta $ $\in $ $(0,1)$
and 
\begin{equation*}
\underline{\zeta }:=\frac{3+2\beta +\upsilon }{\min_{1\leq i\leq p}\left\{
\alpha _{i}\right\} }-1\text{ hence }\Delta \zeta =0.
\end{equation*}%
Define non-scaled sample mean maxima $\mathfrak{M}_{n}$ $:=$ $\max_{1\leq
i\leq p}|1/n\sum_{t=1}^{n}x_{i,t}|$ and $\mathfrak{M}_{n,r}^{(\xi )}$ $:=$ $%
\max_{1\leq i\leq p}|1/n\sum_{t=1}^{n}x_{i,t}\xi _{t,r}|$, quantiles $%
\mathfrak{\hat{q}}_{n,\mathcal{R}}(\tau )$ $:=$ $\inf \{y$ $:$ $\mathbb{\hat{%
P}}_{n}(\mathfrak{M}_{n,1}^{(\xi )}$ $\leq $ $y|\mathcal{X}_{n})$ $\geq $ $%
\tau \}$ and the non-scaled bootstrapped interval 
\begin{equation*}
\mathfrak{C}_{n,\mathcal{R}}^{(\xi )}(\tau ):=\left[ \mathfrak{\hat{q}}_{n,%
\mathcal{R}}(\tau /2),\mathfrak{\hat{q}}_{n,\mathcal{R}}(1-\tau /2)\right] .
\end{equation*}%
Since $b_{n,i}$ $=$ $b_{n}$ $\forall i$ it follows $\mathfrak{M}_{n}/b_{n}$ $%
=$ $\mathcal{M}_{n}$ and $\mathfrak{\hat{q}}_{n,\mathcal{R}}(\tau )/b_{n}$ $%
= $ $\hat{q}_{n,\mathcal{R}}(\tau )$. Thus by Corollary \ref{cor:homog_boot}
and Theorem \ref{thm:CI} we have a bootstrapped confidence band for the
maximum mean $\mathfrak{M}_{n}$ with correct asymptotic coverage, where
scale $b_{n}$ does not play any role for computation.

\begin{corollary}
\label{cor:homog_CI}Let $b_{n,i}$ $=$ $b_{n}$ $:=$ $an^{\underline{\zeta }}$
for some $a$ $>$ $0$ and all $i$, and $B_{n}$ $\simeq $ $n^{\beta }$\ with $%
\beta $ $\in $ $(0,1)$. Let Assumptions \ref{assum:tails}-\ref{assum:dep}
hold with geometric \emph{truncated }$\mathcal{L}_{2}$-\emph{pd}, and $%
\mathcal{R}$ $=$ $\mathcal{R}_{n}$ $\rightarrow $ $\infty $. Then when $p$ $%
= $ $o(1/[n\max_{i\in \mathbb{N}}\bar{F}_{i}\left( b_{n}n\right) ])$ we have 
\begin{equation*}
\mathbb{P}\left( \mathfrak{M}_{n}\in \mathfrak{C}_{n,\mathcal{R}_{n}}^{(\xi
)}(\tau )\right) =1-\tau +O_{p}\left( \frac{1}{\sqrt{\mathcal{R}_{n}}}%
\right) +O_{p}\left( pn\max_{1\leq i\leq p}\bar{F}_{i}(nb_{n})\right)
\rightarrow 1-\tau .
\end{equation*}
\end{corollary}

\begin{remark}
\normalfont In \citet[Appendix E]{supp_mat_PD} we study the empirical
coverage properties of the non-scaled interval $\mathfrak{C}_{n,\mathcal{R}%
}^{(\xi )}(\tau )$ for $\max_{1\leq i\leq p}|1/n\sum_{t=1}^{n}x_{i,t}|$.
Using a high dimensional heavy tailed linear process we find coverage is
generally superb across dependence and tail cases.
\end{remark}

\section{Application: Test for Heavy-Tailed Significant Predictors\label%
{sec:appl}}

Consider a data set $\{x_{t},y_{t}\}_{t=1}^{n}$ with scalar-valued $y_{t}$
and predictors $x_{t}$ $=$ $[x_{i,t}]_{i=1}^{p}$. We want to test whether
any $x_{i,t}$ has predictive power. In the manner of \cite{McKeagueQian2015}
and \citet{Hill2025test,Hill2026_sigpred}, we use a set of low dimensional
marginal linear regression models $y_{t}$ $=$ $\delta _{i}$ $+$ $\theta
_{i}x_{i,t}$ $+$ $v_{i,t}$ where $v_{i,t}$ are regression errors. Reduce
notation here by assuming $\delta _{i}$ $=$ $0$ $\forall i$ throughout (e.g. 
$\mathbb{E}x_{i,t}$ $=$ $\mathbb{E}y_{t}$ $=$ $0$, or $(x_{i,t},y_{t})$ have
marginal distribution symmetric at zero).

We want to test the hypothesis that no regressor $x_{i,t}$ can be used to
explain $y_{t}$, that is $H_{0}$ $:$ $\theta _{i}$ $=$ $0$ $\forall i$
against $H_{1}:\theta _{i}$ $\neq $ $0$ for some $i$. We use a mild tail
shape restriction below for identification. The $i^{th}$ marginal regression
least squares estimator is $\hat{\theta}_{i}$ $:=$ $%
\sum_{t=1}^{n}x_{i,t}y_{t}/\sum_{t=1}^{n}x_{i,t}^{2}$. Once scaled this is
obviously a sample analogue of the Pearson correlation coefficient, which is
not well defined in our setting. However, under proper scaling we can yield
a valid test statistic for $H_{0}$. Inference in linear models under heavy
tails has an extensive history; see, e.g., \cite{DavisResnick1986}, \cite%
{Mikosch_etal1995}, and \cite{DavisWu1997}.

Reduced dimension regression models in the high dimensional parametric
statistics and machine learning literatures are variously called \textit{%
marginal regression, correlation learning}, and \textit{sure screening} %
\citep[e.g.][]{FanLv2008,Genovese_etal_2012}. The literature focuses
strictly on the finite variance case, predominantly in terms of linear
dependence and in iid settings. See \cite{McKeagueQian2015} and \cite%
{Hill2026_sigpred} for literature reviews.

Throughout for random variables $w_{i,t}$ we write $\bar{F}_{i}^{(w)}(y)$ $%
:= $ $P(|w_{i,t}|$ $>$ $y)$ and $\epsilon _{n,i}^{(w)}$ $:=$ $pn\bar{F}%
_{i}^{(w)}(b_{n,i}^{(w)}n)$ for some sequences $\{b_{n,i}^{(w)}\}$
satisfying $n\bar{F}_{i}^{(w)}(b_{n,i}^{(w)}n)$ $\rightarrow $ $0$, with
composite Fr\'{e}chet law $\mathcal{F}_{n}^{(w)}(y)$ $:=$ $\exp
\{-1/p\sum_{i=1}^{p}y^{-\alpha _{i}^{(w)}}\epsilon _{n,i}^{(w)}\}$. Define
the key score variable 
\begin{equation*}
z_{i,t}:=x_{i,t}v_{i,t}.
\end{equation*}%
Our test statistic is a maximum scaled $\hat{\theta}_{i}$, 
\begin{equation*}
\mathcal{T}_{n}:=\max_{1\leq i\leq p}\left\{ \left\vert \hat{\theta}%
_{i}\right\vert \times \frac{1}{nb_{n,i}^{(z)}}\sum_{t=1}^{n}x_{i,t}^{2}%
\right\} \text{ where }\{b_{n,i}^{(z)}\}\text{ satisfies }n\bar{F}%
_{i}^{(z)}(b_{n,i}^{(z)}n)\rightarrow 0.
\end{equation*}%
Under $H_{0}$ the statistic $\mathcal{T}_{n}$\ reduces to%
\begin{equation*}
\mathcal{T}_{n}=\max_{1\leq i\leq p}\left\vert \frac{1}{nb_{n,i}^{(z)}}%
\sum_{t=1}^{n}z_{i,t}\right\vert .
\end{equation*}%
Let $\mathcal{P}_{n}^{(z)}$ and $\mathcal{U}_{n}^{(z)}$ be defined by (\ref%
{UP}) for $z_{i,t}$. As long as $z_{i,t}$ satisfies Assumptions \ref%
{assum:tails} and \ref{assum:dep} then under $H_{0},$ 
\begin{equation*}
\sup_{y\geq c_{0}}\left\vert \mathbb{P}\left( \mathcal{T}_{n}\leq y\right) -%
\mathcal{F}_{n}^{(z)}(y)\right\vert =O\left( p\left[ \mathcal{P}_{n}^{(z)}+%
\sqrt{\mathcal{U}_{n}^{(z)}}\right] \right) .
\end{equation*}

Assume $x_{i,t}$ $\in $ $\mathcal{RV}_{\alpha _{i}^{(x)}}$ with $\alpha
_{i}^{(x)}$ $\in $ $(0,4)$\ and $v_{i,t}\in $ $\mathcal{RV}_{\alpha
_{i}^{(y)}}$ with $\alpha _{i}^{(v)}$ $\in $ $(0,2)$. We set $\alpha
_{i}^{(x)}$ $<$ $4$ given the presence of $x_{i,t}^{2}$ $\in $ $\mathcal{RV}%
_{\alpha _{i}^{(x)}/2}$ in $\mathcal{T}_{n}$ under $H_{1}$. We do not
require $y_{t}$ $=$ $\theta _{i}x_{i,t}$ $+$ $v_{i,t}$ to be true under
either hypothesis, e.g. $\mathbb{E}_{x_{i,t}}v_{i,t}$ $=$ $0$ $a.s$. Since $%
v_{i,t}$ $:=$ $y_{t}$ $-$ $\theta _{i}x_{i,t}$ is tautologically defined, we
simply require $z_{i,t}$ $=$ $x_{i,t}v_{i,t}$ $\in $ $\mathcal{RV}_{\alpha
_{i}^{(z)}}$ with tail index $\alpha _{i}^{z}$ $>$ $\alpha _{i}^{(x)}/2$.
Indeed, under perfect dependence $z_{i,t}$ $=$ $x_{i,t}v_{i,t}$ $\in $ $%
\mathcal{RV}_{\alpha _{i}^{(x)}/2}$, thus $\alpha _{i}^{(z)}$ $>$ $\alpha
_{i}^{(x)}/2$ serves as a mild least squares identification (or
pseudo-orthogonality) condition under arbitrarily heavy tails. See also \cite%
{KanterSteiger1974} and \cite{DavisResnick1986}. Conversely, if $v_{i,t}$
were independent of $x_{i,t}$ then $\alpha _{i}^{(z)}$ $=$ $\min \{\alpha
_{i}^{(x)},\alpha _{i}^{(v)}\}$, cf. \cite{Breiman1965}. In this case we
require $\alpha _{i}^{(v)}$ $>$ $\alpha _{i}^{(x)}/2$, effectively a
signal-to-noise condition: error $v_{i,t}$ cannot be too heavy tailed
relative to $x_{i,t}$ for the test to identify the null and alternative
hypotheses. The theory of convolution tails dates at least to \cite%
{Breiman1965}. See \cite{Cline1986} for seminal results, and \cite%
{Dirma_etal2023} for recent work.

Now write $\bar{\theta}_{n}$ $:=$ $\max_{1\leq i\leq p}|\theta _{i}|$. Under
local or global deviations from the null $\bar{\theta}_{n}$ $\rightarrow $ $%
[0,\infty )$ the following result yields $\sup_{y\geq c_{0}}|\mathbb{P}%
\left( \mathcal{T}_{n}\leq y\right) $ $-$ $\mathcal{F}_{n}^{(z)}(y)|$ $=$ $%
O\left( \mathcal{E}_{n}(\bar{\theta}_{n})\right) $, where $%
\lim_{n\rightarrow \infty }\mathcal{E}_{n}(\bar{\theta}_{n})$ $=$ $0$ and $%
\mathcal{E}_{n}(\bar{\theta}_{n})$ $\nearrow $ $\infty $ as $%
\lim_{n\rightarrow \infty }\bar{\theta}_{n}$ $\nearrow $ $\infty $.

\begin{theorem}[\textbf{High Dimensional Test Statistic Approximation}]
\label{thm:pred}Let $x_{i,t}$ and $z_{i,t}$ $:=$ $x_{i,t}v_{i,t}$ satisfy
Assumption \ref{assum:tails} with indices $\alpha _{i}^{(x)}$ $\in $ $(0,4)$
and $\alpha _{i}^{z}$ $\in $ $(\alpha _{i}^{(x)}/2,2)$ uniformly in $i$. Let 
$x_{i,t}$ and $z_{i,t}$ satisfy Assumption \ref{assum:dep} with scales $%
b_{n,i}^{(x)}$ $=$ $n^{\zeta _{i}^{(x)}}$ and $b_{n,i}^{(z)}$ $=$ $n^{\zeta
_{i}^{(z)}}$\ for some $\zeta _{i}^{(\cdot )}$ $>$ $\{(2$ $-$ $\alpha
_{i}^{(\cdot )})/\alpha _{i}^{(\cdot )}\}\vee \{(\alpha _{i}^{(\cdot )2}$ $+$
$1)/\alpha _{i}^{(\cdot )}\}$. Assume $\zeta _{i}^{(z)}$ $\geq $ $1$ $+$ $%
2\zeta _{i}^{(x)}$. Under a sequence of local alternatives $H_{1}^{L}$ $:$ $%
\bar{\theta}_{n}$ $:=$ $\max_{1\leq i\leq p}|\theta _{i}|$ $\rightarrow $ $0$
as $n$ $\rightarrow $ $\infty $,%
\begin{align*}
& & \sup_{y\geq c_{0}}\left\vert \mathbb{P}\left( \mathcal{T}_{n}\leq
y\right) -\mathcal{F}_{n}^{(z)}(y)\right\vert & =O\left( \left( \bar{\theta}%
_{n}^{1/2}+1\right) pn\max_{1\leq i\leq p}\bar{F}_{i}^{(z)}(b_{n,i}^{(z)}n)%
\right) \\
& & & \text{ \ \ \ }+O\left( p\sqrt{\mathcal{P}_{n}^{(z)}}\right) +O\left( p%
\sqrt{\max_{1\leq i\leq p}\left\{ \bar{\theta}_{n}^{\alpha
_{i}^{(x)}/2-\iota }\vee \bar{\theta}_{n}^{\alpha _{i}^{(x)}/4-\iota
}\right\} \mathcal{P}_{n}^{(x)}}\right) \\
& & & \text{ \ \ \ }+O\left( \max_{1\leq i\leq p}\left\{ \bar{\theta}%
_{n}^{\alpha _{i}^{(x)}/4}\right\} pn\max_{1\leq i\leq p}\bar{F}%
_{i}^{(x)}(b_{n,i}^{(x)}n)\right) .
\end{align*}%
Thus $\sup_{y\geq c_{0}}|\mathbb{P}(\mathcal{T}_{n}$ $\leq $ $y)$ $-$ $%
\mathcal{F}_{n}^{(z)}(y)|$ $=$ $O(p\sqrt{\mathcal{P}_{n}^{(z)}})$ under $%
H_{0}$.
\end{theorem}

\begin{remark}
\label{rm:bx2}\normalfont Scaling in $\mathcal{T}_{n}$ is naturally with $%
b_{n,i}^{(z)}$ since $\mathcal{T}_{n}$ $=$ $\max_{1\leq i\leq
p}\{(nb_{n,i}^{(z)})^{-1}\sum_{t=1}^{n}z_{i,t}\}$ under $H_{0}$\ satisfies
Theorem \ref{thm:Main_frech}. The identities $b_{n,i}^{(x)}$ $=$ $n^{\zeta
_{i}^{(x)}}$ and $b_{n,i}^{(z)}$ $=$ $n^{\zeta _{i}^{(z)}}$ with $\zeta
_{i}^{(z)}$ $\geq $ $1$ $+$ $2\zeta _{i}^{(x)}$ and $b_{n,i}^{(x^{2})}$ $=$ $%
(b_{n,i}^{(x)})^{2}n$ imply $b_{n,i}^{(x^{2})}/b_{n,i}^{(z)}$ $=$ $%
n^{1+2\zeta _{i}^{(x)}-\zeta _{i}^{(z)}}$ $\leq $ $1$. This allows us to
rescale $\mathcal{X}_{n}(\theta )$ $:=$ $\max_{1\leq i\leq p}\{\left\vert
\theta _{i}\right\vert (nb_{n,i}^{(z)})^{-1}\sum_{t=1}^{n}x_{i,t}^{2}\}$
with $b_{n,i}^{(x^{2})}$ in the proof and apply Theorem \ref{thm:Main_frech}
to bound $\mathbb{P}(\mathcal{X}_{n}(\theta )$ $>$ $y)$.
\end{remark}

Bootstrapping a sequence of approximating null distributions $\{\mathcal{F}%
_{n}^{(z)}(y)\}$ for $\{\mathcal{T}_{n}\}$ is straightforward, yielding a
valid bootstrap p-value test. Denote the marginal regression residuals $\hat{%
v}_{i,t}$ $:=$ $y_{t}$ $-$ $\hat{\theta}_{i}x_{i,t}$, let $\{\xi
_{t}\}_{t=1}^{n}$ be the blockwise dependent Rademacher multipliers drawn
independent of the sample. The bootstrapped test statistic is $\mathcal{T}%
_{n}^{(\xi )}$ $:=$ $\max_{1\leq i\leq p}|(nb_{n,i}^{(z)})^{-1}$ $\times $ $%
\sum_{t=1}^{n}x_{i,t}\hat{v}_{i,t}\xi _{t}|$.\footnote{%
This is identical to a parametric wild bootstrap. Compute bootstrapped
dependent variables under the null $y_{i,t}^{(\xi )}$ $:=$ $\hat{v}_{i,t}\xi
_{t}$, define $\hat{\theta}_{i}^{(\xi )}$ $:=$ $%
(\sum_{t=1}^{n}x_{i,t}^{2})^{-1}\sum_{t=1}^{n}x_{i,t}y_{i,t}^{(\xi )}$, and
set $\mathcal{T}_{n}^{(\xi )}$ $:=$ $\max_{1\leq i\leq p}\{|\hat{\theta}%
_{i}^{(\xi )}|\times (nb_{n,i}^{(z)})^{-1}\sum_{t=1}^{n}x_{i,t}^{2}\}$.
Hence $\mathcal{T}_{n}^{(\xi )}$ $=$ $\max_{1\leq i\leq
p}\{(nb_{n,i}^{(z)})^{-1}|\sum_{t=1}^{n}x_{i,t}y_{i,t}^{(\xi )}|\}$ $=$ $%
\max_{1\leq i\leq p}\{(nb_{n,i}^{(z)})^{-1}|\sum_{t=1}^{n}x_{i,t}\hat{v}%
_{i,t}\xi _{t}|\}$.} Repeat $\mathcal{R}$ times, each time generating a new
bootstrap multiplier, yielding $\{\mathcal{T}_{n,r}^{(\xi )}\}_{r=1}^{%
\mathcal{R}}$. The approximate p-value is 
\begin{equation*}
\hat{p}_{n,\mathcal{R}}:=\frac{1}{\mathcal{R}}\sum_{r=1}^{\mathcal{R}}%
\boldsymbol{1}\left\{ \mathcal{T}_{n,r}^{(\xi )}>\mathcal{T}_{n}\right\} .
\end{equation*}%
We reject $H_{0}$ at level $\tau $ when $\hat{p}_{n}$ $\leq $ $\tau $.

\begin{theorem}[\textbf{Bootstrap Test for Significant Predictors}]
\label{thm:pred_test}Let $x_{i,t}$ and $z_{i,t}$ $:=$ $x_{i,t}v_{i,t}$
satisfy Assumptions \ref{assum:tails} and \ref{assum:dep}. Let the remaining
conditions of Theorem \ref{thm:pred} hold with $\zeta _{i}^{(z)}$ $=$ $1$ $+$
$2\zeta _{i}^{(x)}$ and $\mathcal{R}$ $=$ $\mathcal{R}_{n}$ $\rightarrow $ $%
\infty $. Then $\mathbb{P}(\hat{p}_{n,\mathcal{R}_{n}}$ $\leq $ $\tau )$ $%
\rightarrow $ $\tau $ under $H_{0}$ when $p$ $=$ $o(1/[n\max_{i\in \mathbb{N}%
}\bar{F}_{i}^{(z)}(b_{n,i}^{(z)}n)])$. Moreover, under $H_{1}$, $\mathbb{P}(%
\hat{p}_{n,\mathcal{R}_{n}}$ $\leq $ $\tau )$ $\nearrow $ $1$ as $%
\max_{1\leq i\leq p}|\theta _{i}|$ $\longrightarrow $ $\infty $.
\end{theorem}

\begin{remark}
\normalfont The identity $\zeta _{i}^{(z)}$ $=$ $1$ $+$ $2\zeta _{i}^{(x)}$
yields $b_{n,i}^{(z)}$ $\simeq $ $b_{n,i}^{(x^{2})}$ from Remark \ref{rm:bx2}%
. This allows us to prove monotonic power improvement $\mathbb{P}(\hat{p}_{n,%
\mathcal{R}_{n}}$ $\leq $ $\tau )$ $\nearrow $ $1$ as $\theta $ deviates
from the null rather than merely bounding $\mathbb{P}(\hat{p}_{n,\mathcal{R}%
_{n}}$ $\leq $ $\tau )$, cf. Theorem \ref{thm:pred} and Remark \ref{rm:bx2}.
This is easily assured by setting all $\zeta _{i}^{(z)}$ $=$ $\bar{\zeta}%
^{(z)}$ $=$ $1$ $+$ $2\bar{\zeta}^{(x)}$ and all 
\begin{equation*}
\zeta _{i}^{(x)}=\bar{\zeta}^{(x)}:=\max_{i\in \mathbb{N}}\left\{ \frac{%
2-\alpha _{i}^{(x)}}{\alpha _{i}^{(x)}}\vee \frac{\alpha _{i}^{(x)2}+1}{%
\alpha _{i}^{(x)}}\right\} +\iota \text{ for tiny }\iota >0.
\end{equation*}
\end{remark}

\section{Conclusion\label{sec:conclude}}

We develop a high dimensional composite Fr\'{e}chet approximation theory for
the maximum partial sum $\max_{1\leq i\leq p}|\sum_{t=1}^{n}x_{i,t}|$ in the
strictly heavy tailed case where $x_{i,t}$ lacks a second moment. Using
inclusion-exclusion bounds with one-big-jump and coupling arguments, we
prove the Kolmogorov distance between the maximum of a properly scaled high
dimensional vector of sample means is approximated by a sequence of
composite Fr\'{e}chet-like extreme-value distributions. The result holds
when dimension growth is bounded by a polynomial of $n$. We impose tail and
truncated versions of Wu's (\citeyear{Wu2005}) celebrated physical
dependence property, in the spirit of \citet{Hill2010,Hill2011} in extreme
value settings, alleviating the need for higher moments. The method and
theory are extended to a block-wise dependent Rademacher-multiplier
bootstrap for approximating a sequence of small sample distributions for $%
\{\max_{1\leq i\leq p}|\sum_{t=1}^{n}x_{i,t}|\}_{n\in \mathbb{N}}$, and we
apply the results to a test for significant predictors in heavy tailed
regression models. Future work should consider Kolmogorov bounds on
hyper-rectangles, blended cases with light and heavy tails, and optimal
data-dependent block size selection in the heavy tail case.

\setcounter{equation}{0} \renewcommand{\theequation}{{\thesection}.%
\arabic{equation}} \appendix

\section{Appendix: Proofs of Main Results\label{app:proofs}}

Define $\bar{\psi}_{i,n}:=\max_{1\leq i\leq p}\psi _{i,t}$ and $\overline{%
\check{\psi}}_{i,n}(u):=\max_{1\leq i\leq p}\check{\psi}_{i,t}(u)$.
Throughout $O(\cdot )$ and $o(\cdot )$ are not functions of $i$ and $y$.
Define%
\begin{equation*}
\delta _{n,i}(y):=\frac{\mathcal{L}_{i}(nb_{n,i}y)}{\mathcal{L}_{i}(nb_{n,i})%
}-1.
\end{equation*}%
\noindent \textbf{Proof of Lemma \ref{lm:PnF_pd_het}.} The proof is long and
therefore relegated to \citet[Appendix
B]{supp_mat_PD}. $\mathcal{QED}$.\bigskip

\noindent \textbf{Proof of Theorem \ref{thm:Main_frech}. }Recall $\mathcal{U}%
_{n}$ $:=$ $\max_{i\neq j}\sup_{y\geq c_{0}}\mathbb{P(}\mathcal{E}_{n,i}(y),%
\mathcal{E}_{n,j}(y))$ and%
\begin{eqnarray*}
&&\mathcal{W}_{n,i}:=\left[ 1+\bar{\psi}_{i,n}^{1/2}\right] \times \left[
1+\Theta _{i}^{(2)}+\left[ \check{\Theta}_{i}^{(2)}\right] ^{2/3}+\left[ 
\check{\Theta}_{i}^{(2)}\right] ^{2}+\left[ \check{\Theta}_{i}^{(2)}\left( 
\frac{1}{\left( n\bar{F}_{i}(b_{n,i}n)\right) ^{\iota }}\right) \right] ^{2}%
\right] \\
&&\mathcal{J}_{n,i}:=\left[ \left( n\bar{F}_{i}(b_{n,i}n)\right) ^{1-\iota
}\vee \frac{1}{n^{\zeta _{i}/3}}\left( n\bar{F}_{i}(b_{n,i}n)\right)
^{1/2+\iota }\right] .
\end{eqnarray*}%
By construction $\bar{\psi}_{i,n}$ $=$ $O(1)$ and by Assumption \ref%
{assum:dep}.c $\max_{1\leq i\leq p}\mathcal{W}_{n,i}$ $=$ $O(1).$

Write $\mathcal{S}_{n,i}$ $:=$ $\sum_{t=1}^{n}x_{i,t}$ and define the event 
\begin{equation*}
\mathcal{E}_{n,i}(y):=\left\{ \left\vert \mathcal{S}_{n,i}\right\vert \geq
yb_{n,i}n\right\} .
\end{equation*}%
By Lemma \ref{lm:PnF_pd_het}\ we have uniformly in $1$ $\leq $ $i$ $\leq $ $%
p $ and any $c_{0}$ $>$ $0,$%
\begin{equation}
\sup_{y\geq c_{0}}\left\vert \mathbb{P}\left( \mathcal{E}_{n,i}(y)\right) -n%
\bar{F}_{i}\left( yb_{n,i}n\right) \right\vert =O\left( \mathcal{W}_{n,i}%
\mathcal{J}_{n,i}\right) =r_{n,i}  \label{PHPS}
\end{equation}%
say, with $r_{n,i}$ implicit. Let%
\begin{equation}
p=o\left( \frac{1}{n\max_{i\in \mathbb{N}}\bar{F}_{i}\left( b_{n,i}n\right)
+\max_{i\in \mathbb{N}}\left\{ \mathcal{W}_{n,i}\mathcal{J}_{n,i}\right\} +%
\sqrt{\mathcal{U}_{n}}}\right) .  \label{po}
\end{equation}

Observe 
\begin{equation}
\mathbb{P}\left( \max_{1\leq i\leq p}\left\vert \mathcal{S}_{n,i}\right\vert
\leq nb_{n,i}y\right) =1-\mathbb{P}\left( \bigcup_{i=1}^{p}\mathcal{E}%
_{n,i}(y)\right) .  \label{PSny}
\end{equation}%
By Bonferroni bounds and the definition of $\mathcal{U}_{n}$%
\begin{align}
& & \sup_{y\geq c_{0}}\left\vert \mathbb{P}\left( \bigcup_{i=1}^{p}\mathcal{E%
}_{n,i}(y)\right) -\sum_{i=1}^{p}\mathbb{P}\left( \mathcal{E}%
_{n,i}(y)\right) \right\vert & =O\left( \sup_{y\geq c_{0}}\sum_{i<j}\mathbb{P%
}\left( \mathcal{E}_{n,i}(y)\cap \mathcal{E}_{n,j}(y)\right) \right)
\label{PHPH} \\
& & & =O\left( p^{2}\mathcal{U}_{n}\right) .  \notag
\end{align}%
Thus $\mathbb{P}(\bigcup_{i=1}^{p}\mathcal{E}_{n,i}(y))$ $=$ $\sum_{i=1}^{p}%
\mathbb{P}(\mathcal{E}_{n,i}(y))$ $+$ $O(p^{2}\mathcal{U}_{n})$ uniformly on 
$[c_{0},\infty )$. Combining (\ref{PHPS})-(\ref{PHPH}) yields uniformly on $%
[c_{0},\infty )$%
\begin{equation*}
\mathbb{P}\left( \max_{1\leq i\leq p}\left\vert \mathcal{S}_{n,i}\right\vert
\leq nb_{n,i}y\right) =1-\sum_{i=1}^{p}\left\{ n\bar{F}_{i}\mathbb{(}%
nb_{n,i}y)+r_{n,i}\right\} +O\left( p^{2}\mathcal{U}_{n}\right) .
\end{equation*}%
Now exploit uniform Potter bounds Lemma \ref{lm:uni_pot} to deduce%
\begin{eqnarray}
&&\sup_{y\geq c_{0}}\left\vert \mathbb{P}\left( \max_{1\leq i\leq
p}\left\vert \mathcal{S}_{n,i}\right\vert \leq nb_{n,i}y\right) -\left(
1-\sum_{i=1}^{p}n\bar{F}_{i}\mathbb{(}nb_{n,i}y)\right) \right\vert
\label{supP1F} \\
&&\text{ \ \ \ \ \ \ \ \ \ \ \ }\leq \sum_{i=1}^{p}r_{n,i}+O\left( p^{2}%
\mathcal{U}_{n}\right) =O\left( \sum_{i=1}^{p}\mathcal{W}_{n,i}\mathcal{J}%
_{n,i}\right) +O\left( p^{2}\mathcal{U}_{n}\right) .  \notag
\end{eqnarray}

Next, by an exponential expansion with Lemma \ref{lm:uni_pot}.d, 
\begin{equation}
\exp \left\{ -\sum_{i=1}^{p}n\bar{F}_{i}\mathbb{(}nb_{n,i}y)\right\} =\left(
1-\sum_{i=1}^{p}n\bar{F}_{i}\mathbb{(}nb_{n,i}y)\right) +O\left( \left(
pn\max_{1\leq i\leq p}\bar{F}_{i}\mathbb{(}b_{n,i}n)\right) ^{2}\right) .
\label{exp1F}
\end{equation}%
Combine (\ref{supP1F}) and (\ref{exp1F}) to yield%
\begin{eqnarray}
&&\sup_{y\geq c_{0}}\left\vert \mathbb{P}\left( \max_{1\leq i\leq
p}\left\vert \frac{1}{b_{n,i}}\mathcal{S}_{n,i}\right\vert \leq ny\right)
-\exp \left\{ -\sum_{i=1}^{p}n\bar{F}_{i}\mathbb{(}nb_{n,i}y)\right\}
\right\vert  \label{PexpO} \\
&&\text{ \ \ \ \ \ \ \ \ \ \ \ }=O\left( \left( pn\max_{1\leq i\leq p}\bar{F}%
_{i}\mathbb{(}b_{n,i}n)\right) ^{2}\right) +O\left( p\max_{1\leq i\leq
p}\left\{ \mathcal{W}_{n,i}\mathcal{J}_{n,i}\right\} \right) +O\left( p^{2}%
\mathcal{U}_{n}\right) .  \notag
\end{eqnarray}

Finally, write $\epsilon _{n,i}$ $:=$ $pn\bar{F}_{i}(b_{n,i}n)$ and observe
that under (\ref{RV})%
\begin{align*}
& & \exp \left\{ -\sum_{i=1}^{p}n\bar{F}_{i}\mathbb{(}nb_{n,i}y)\right\} &
=\exp \left\{ -\sum_{i=1}^{p}ny^{-\alpha _{i}}\bar{F}_{i}\mathbb{(}%
b_{n,i}n)\right\} \exp \left\{ -\sum_{i=1}^{p}ny^{-\alpha _{i}}\bar{F}_{i}%
\mathbb{(}b_{n,i}n)\delta _{n,i}(y)\right\} \text{ \ \ \ \ \ } \\
& & & =\exp \left\{ -\frac{1}{p}\sum_{i=1}^{p}y^{-\alpha _{i}}\epsilon
_{n,i}\right\} \exp \left\{ -\sum_{i=1}^{p}ny^{-\alpha _{i}}\bar{F}_{i}%
\mathbb{(}b_{n,i}n)\delta _{n,i}(y)\right\} .
\end{align*}%
Hence, since $p$ $=$ $o(1/[n\max_{i\in \mathbb{N}}\bar{F}_{i}\mathbb{(}%
nb_{n,i})])$ by (\ref{po}) and $\sup_{y\geq c_{0}}\max_{1\leq i\leq
p}\left\vert \delta _{n,i}(y)\right\vert $ $=$ $O(1)$ by Lemma \ref%
{lm:uni_pot}, we have 
\begin{eqnarray}
&&\sup_{y\geq c_{0}}\left\vert \exp \left\{ -\sum_{i=1}^{p}n\bar{F}_{i}%
\mathbb{(}nb_{n,i}y)\right\} -\exp \left\{ -\frac{1}{p}\sum_{i=1}^{p}y^{-%
\alpha _{i}}\epsilon _{n,i}\right\} \right\vert  \label{sup_ee} \\
&&\text{ \ \ \ }\leq \sup_{y\geq c_{0}}\exp \left\{ -\frac{1}{p}%
\sum_{i=1}^{p}y^{-\alpha _{i}}\epsilon _{n,i}\right\} \sup_{y\geq
c_{0}}\left\vert \exp \left\{ -\sum_{i=1}^{p}ny^{-\alpha _{i}}\bar{F}_{i}%
\mathbb{(}n)\delta _{n,i}(y)\right\} -1\right\vert  \notag \\
&&\text{ \ \ \ }\leq \sup_{y\geq c_{0}}\left\vert \sum_{i=1}^{p}ny^{-\alpha
_{i}}\bar{F}_{i}\mathbb{(}b_{n,i}n)\delta _{n,i}(y)+O\left( \left(
\sum_{i=1}^{p}ny^{-\alpha _{i}}\bar{F}_{i}\mathbb{(}b_{n,i}n)\delta
_{n,i}(y)\right) ^{2}\right) \right\vert  \notag \\
&&\text{ \ \ \ }\leq Kp\max_{1\leq i\leq p}\bar{F}_{i}\mathbb{(}%
b_{n,i}n)\sup_{y\geq c_{0}}\max_{1\leq i\leq p}\left\vert \delta
_{n,i}(y)\right\vert +O\left( \left( pn\max_{1\leq i\leq p}\bar{F}_{i}%
\mathbb{(}n)\sup_{y\geq c_{0}}\max_{1\leq i\leq p}\left\vert \delta
_{n,i}(y)\right\vert \right) ^{2}\right)  \notag \\
&&\text{ \ \ \ }=O\left( pn\max_{1\leq i\leq p}\bar{F}_{i}\mathbb{(}%
b_{n,i}n)\right) .  \notag
\end{eqnarray}%
Combine (\ref{PexpO}) and (\ref{sup_ee}) to prove the claim:%
\begin{eqnarray}
&&\sup_{y\geq c_{0}}\left\vert \mathbb{P}\left( \max_{1\leq i\leq
p}\left\vert \frac{1}{b_{n,i}}\mathcal{S}_{n,i}\right\vert \leq ny\right)
-\exp \left\{ -\frac{1}{p}\sum_{i=1}^{p}y^{-\alpha _{i}}\epsilon
_{n,i}\right\} \right\vert  \label{supPexp} \\
&&\text{ \ \ \ \ \ \ \ \ \ \ \ }=O\left( p\left[ n\max_{1\leq i\leq p}\bar{F}%
_{i}\mathbb{(}b_{n,i}n)+\max_{1\leq i\leq p}\left\{ \mathcal{W}_{n,i}%
\mathcal{J}_{n,i}\right\} +\sqrt{\mathcal{U}_{n}}\right] \right) .\text{ }%
\mathcal{QED}.\bigskip \newline
\notag
\end{eqnarray}%
\textbf{Proof of Theorem \ref{thm:boot}}. Define $w_{i,t}(u)$ $:=$ $x_{i,t}%
\boldsymbol{1}\{|x_{i,t}|$ $\leq $ $u\}$. Assume the number of blocks $%
\mathcal{N}_{n}$ $=$ $n/B_{n}$ is an integer throughout to ease notation at
no cost.\medskip \newline
\textbf{Claim (a) }$\rho _{n}^{\prime }$ $\rightarrow $ $0$.\medskip

\textbf{Step 1 (main proof).} Since $pn\max_{1\leq i\leq p}\bar{F}_{i}\left(
b_{n,i}n\right) $ $\rightarrow $ $0$ under (\ref{po1}), and $|\xi _{t}|$ $=$ 
$1$, 
\begin{eqnarray*}
&&\left\vert \mathbb{P}\left( \max_{1\leq i\leq p}\left\vert \frac{1}{b_{n,i}%
}\frac{1}{n}\sum_{t=1}^{n}x_{i,t}\xi _{t}-\frac{1}{b_{n,i}}\frac{1}{n}%
\sum_{t=1}^{n}w_{i,t}(b_{n,i}n)\xi _{t}\right\vert >0\right) \right\vert \\
&&\text{ \ \ \ \ \ \ \ \ \ \ \ }=\mathbb{P}\left( \max_{1\leq i\leq
p}\left\vert \sum_{t=1}^{n}x_{i,t}\boldsymbol{1}\left\{ \left\vert
x_{i,t}\right\vert >b_{n,i}n\right\} \xi _{t}\right\vert >0\right) \\
&&\text{ \ \ \ \ \ \ \ \ \ \ \ }\leq \mathbb{P}\left(
\bigcup_{i=1}^{p}\bigcup_{t=1}^{n}\left\{ \left\vert x_{i,t}\right\vert
>b_{n,i}n\right\} >0\right) \leq pn\max_{1\leq i\leq p}\bar{F}_{i}\left(
b_{n,i}n\right) \rightarrow 0.
\end{eqnarray*}%
Similarly 
\begin{equation*}
\left\vert \mathbb{P}\left( \max_{1\leq i\leq p}\left\vert \frac{1}{nb_{n,i}}%
\sum_{t=1}^{n}x_{i,t}-\frac{1}{nb_{n,i}}\sum_{t=1}^{n}w_{i,t}(b_{n,i}n)%
\right\vert >0\right) \right\vert \leq pn\max_{1\leq i\leq p}\bar{F}%
_{i}\left( b_{n,i}n\right) \rightarrow 0.
\end{equation*}%
Hence $w_{i,t}(b_{n,i}n)$ can be used in place of $x_{i,t}$ asymptotically $%
wpa1$. Thus, by multiple applications of the triangle inequality, for any $%
c_{0}$ $>$ $0$%
\begin{align}
& & \rho _{n}^{\prime }& \leq \mathcal{D}_{n}+\mathbb{P}\left( \max_{1\leq
i\leq p}\left\vert \sum_{t=1}^{n}x_{i,t}\boldsymbol{1}\left\{ \left\vert
x_{i,t}\right\vert >b_{n,i}n\right\} \xi _{t}\right\vert >0\right)
\label{PPD2pn} \\
& & & \text{ \ \ \ }+\mathbb{P}\left( \max_{1\leq i\leq p}\left\vert
\sum_{t=1}^{n}x_{i,t}\boldsymbol{1}\left\{ \left\vert x_{i,t}\right\vert
>b_{n,i}n\right\} \right\vert >0\right)  \notag \\
& & & \leq \mathcal{D}_{n}+2pn\max_{1\leq i\leq p}\bar{F}_{i}\left(
b_{n,i}n\right)  \notag
\end{align}%
where 
\begin{align*}
& & \mathcal{D}_{n}& =\sup_{y\geq c_{0}}\left\vert \mathbb{P}\left(
\max_{1\leq i\leq p}\left\vert \frac{1}{nb_{n,i}}%
\sum_{t=1}^{n}w_{i,t}(b_{n,i}n)\right\vert >y\right) -\mathbb{P}\left(
\max_{1\leq i\leq p}\left\vert \frac{1}{nb_{n,i}}%
\sum_{t=1}^{n}w_{i,t}(b_{n,i}n)\xi _{t}\right\vert >y\right) \right\vert \\
& & & \leq \sup_{y\geq c_{0}}\mathbb{P}\left( \max_{1\leq i\leq p}\left\vert 
\frac{1}{nb_{n,i}}\sum_{t=1}^{n}w_{i,t}(b_{n,i}n)\right\vert >y\right)
+\sup_{y\geq c_{0}}\mathbb{P}\left( \max_{1\leq i\leq p}\left\vert \frac{1}{%
nb_{n,i}}\sum_{t=1}^{n}w_{i,t}(b_{n,i}n)\xi _{t}\right\vert >y\right) \\
& & & =:\mathbb{P}_{n,1}+\mathbb{P}_{n,2}.
\end{align*}

It remains to bound each $\mathbb{P}_{n,i}$. We will show $\mathbb{P}_{n,1}$ 
$=$ $O(pn\max_{1\leq i\leq p}\bar{F}_{i}(b_{n,i}n))$; an identical argument
proves $\mathbb{P}_{n,2}$ $=$ $O(pn\max_{1\leq i\leq p}\bar{F}%
_{i}(b_{n,i}n)) $. Hence%
\begin{equation}
\mathcal{D}_{n}=O\left( pn\max_{1\leq i\leq p}\bar{F}_{i}(b_{n,i}n)\right) .
\label{Dn}
\end{equation}%
Together (\ref{PPD2pn}) with (\ref{Dn}) prove $\rho _{n}^{\prime }=O\left(
pn\max_{1\leq i\leq p}\bar{F}_{i}(b_{n,i}n)\right) $ as claimed.

Write $\mu _{i,n}$ $:=$ $\mathbb{E}w_{i,t}(b_{n,i}n)$. Notice from Lemma \ref%
{lm:uni_pot}, $b_{n,i}$ $\simeq $ $n^{\zeta _{i}}$ and $\zeta _{i}$ $>$ $%
(1/\alpha _{i}$ $-$ $1)\vee 0$, 
\begin{equation*}
\max_{1\leq i\leq p}\left\{ \frac{\left\vert \mu _{i,n}\right\vert }{b_{n,i}}%
\right\} =\left\{ 
\begin{array}{ll}
O\left( \frac{1}{b_{n,i}}\right) =o\left( 1\right) & \text{if }%
\min\limits_{1\leq i\leq p}\alpha _{i}>1 \\ 
&  \\ 
\begin{array}{l}
\max\limits_{1\leq i\leq p}\left\{ n^{1-\alpha _{i}}\frac{1}{b_{n,i}^{\alpha
_{i}}}\mathcal{L}_{i}(b_{n,i}n)\right\} \\ 
\text{ \ \ \ \ \ \ \ }=\max\limits_{1\leq i\leq p}\left\{ n^{1-\alpha
_{i}(1+\zeta _{i})}\mathcal{L}_{i}(b_{n,i}n)\right\} =o\left( 1\right)%
\end{array}
& \text{if }\min\limits_{1\leq i\leq p}\alpha _{i}\leq 1%
\end{array}%
\right\} .
\end{equation*}%
Thus since $\max_{1\leq i\leq p}\{\left\vert \mu _{i,n}\right\vert
/b_{n,i}\} $ $\leq $ $c_{0}/2$ for sufficiently large $n$, it follows%
\begin{align*}
& & \mathbb{P}_{n,1}& \leq \sup_{y\geq c_{0}}\mathbb{P}\left( \max_{1\leq
i\leq p}\left\vert \frac{1}{nb_{n,i}}\sum_{t=1}^{n}\left(
w_{i,t}(b_{n,i}n)-\mu _{i,n}\right) \right\vert >y-\max_{1\leq i\leq
p}\left\{ \frac{\left\vert \mu _{i,n}\right\vert }{b_{n,i}}\right\} \right)
\\
& & & \leq \sup_{y\geq c_{0}/2}\mathbb{P}\left( \max_{1\leq i\leq
p}\left\vert \frac{1}{nb_{n,i}}\sum_{t=1}^{n}\left( w_{i,t}(b_{n,i}n)-\mu
_{i,n}\right) \right\vert >y\right) .
\end{align*}%
Moreover, truncated $\mathcal{L}_{2}$-\textit{pd} implies $\mathcal{L}_{2}$%
-physical dependence for $w_{i,t}(b_{n,i}n)$. Hence, by the union bound,
Markov's inequality, Assumption \ref{assum:dep}.c with Lemma \ref{lm:uni_pot}%
, and Theorem 2 in \cite{Wu2005}%
\begin{align*}
& & \mathbb{P}_{n,1}& \leq \frac{4pn}{c_{0}^{2}}\max_{1\leq i\leq
p}\left\Vert \frac{1}{nb_{n,i}}\left( \frac{1}{\sqrt{n}}\sum_{t=1}^{n}\left(
w_{i,t}(b_{n,i}n)-\mu _{i,n}\right) )\right) \right\Vert _{2}^{2} \\
& & & \leq Kpn\left( \max_{1\leq i\leq p}\left\{ \frac{1}{nb_{n,i}}\check{%
\psi}_{i,t}(b_{n,i}n)\check{\Theta}_{i}^{(2)}\right\} \right) ^{2} \\
& & & \leq Kpn\left( \max_{1\leq i\leq p}\left\{ \frac{1}{nb_{n,i}}\left[
b_{n,i}^{2}n^{2}\bar{F}_{i}(b_{n,i}n)\right] ^{1/2}\right\} \right)
^{2}=O\left( pn\max_{1\leq i\leq p}\bar{F}_{i}(b_{n,i}n)\right) .
\end{align*}%
\textbf{Claim (b) }$\rho _{n}^{\prime }(\mathcal{X}_{n})$ $\overset{p}{%
\rightarrow }$ $0$. Define $\mathfrak{P}_{n}(y)$ $:=$ $\mathbb{P}%
(\max_{1\leq i\leq p}|(nb_{n,i})^{-1}\sum_{t=1}^{n}x_{i,t}\xi _{t}|$ $>$ $y|%
\mathcal{X}_{n})$ and note $\rho _{n}^{\prime }(\mathcal{X}_{n})$ $\leq $ $%
\rho _{n}^{\prime }$ $+$ $\sup_{y\geq c_{0}}|\mathfrak{P}_{n}(y)$ $-$ $%
\mathbb{E}\mathfrak{P}_{n}(y)|$. It suffices to bound $\sup_{y\geq c_{0}}|%
\mathfrak{P}_{n}(y)$ $-$ $\mathbb{E}\mathfrak{P}_{n}(y)|$.

Write $w_{i,t}$ $:=$ $x_{i,t}\boldsymbol{1}(|x_{i,t}|$ $\leq $ $nb_{n,i})$
and the event $\mathcal{A}_{n}$ $:=$ $\bigcap_{t=1}^{n}\bigcap_{i=1}^{p}%
\{|x_{i,t}|$ $\leq $ $nb_{n,i}\}$. By the union bound and the construction
of $\{b_{n,i}\}$,%
\begin{equation}
\mathbb{P}\left( \mathcal{A}_{n}^{c}\right) \leq pn\max_{1\leq i\leq p}\bar{F%
}_{i}(nb_{n,i})\rightarrow 0.  \label{PAc}
\end{equation}%
Observe that $\mathfrak{P}_{n}(y)$ $\in $ $[0,1]$ and (\ref{PAc}) imply 
\begin{align}
& & \sup_{y\geq c_{0}}\left\vert \mathfrak{P}_{n}(y)-\mathbb{E}\mathfrak{P}%
_{n}(y)\right\vert & =\sup_{y\geq c_{0}}\left\vert \mathfrak{P}_{n}(y)-%
\mathbb{E}\mathfrak{P}_{n}(y)\right\vert \boldsymbol{1}\left\{ \mathcal{A}%
_{n}\right\}  \label{supZEZ} \\
& & & \text{ \ \ \ \ \ \ \ \ \ \ \ \ \ \ \ }+\sup_{y\geq c_{0}}\left\vert 
\mathfrak{P}_{n}(y)-\mathbb{E}\mathfrak{P}_{n}(y)\right\vert \boldsymbol{1}%
\left\{ \mathcal{A}_{n}^{c}\right\}  \notag \\
& & & \leq \sup_{y\geq c_{0}}\left\vert \mathfrak{P}_{n}(y)-\mathbb{E}%
\mathfrak{P}_{n}(y)\right\vert \boldsymbol{1}\left\{ \mathcal{A}_{n}\right\}
+O_{p}\left( pn\max_{1\leq i\leq p}\bar{F}_{i}(nb_{n,i})\right)  \notag \\
& & & =:\Delta _{n}+O_{p}\left( pn\max_{1\leq i\leq p}\bar{F}%
_{i}(nb_{n,i})\right) .  \notag
\end{align}

It remains to bound $\Delta _{n}$. Repeat arguments under ($a$) to yield%
\begin{eqnarray*}
&&\left\vert \mathbb{P}\left( \max_{1\leq i\leq p}\left\vert \frac{1}{b_{n,i}%
}\frac{1}{n}\sum_{t=1}^{n}x_{i,t}\xi _{t}-\frac{1}{b_{n,i}}\frac{1}{n}%
\sum_{t=1}^{n}w_{i,t}(b_{n,i}n)\xi _{t}\right\vert >0|\mathcal{X}_{n}\right)
\right\vert \\
&&\text{ \ \ \ \ \ \ \ \ \ \ \ }\leq \mathbb{P}\left(
\bigcup_{i=1}^{p}\bigcup_{t=1}^{n}\left\{ \left\vert x_{i,t}\right\vert
>b_{n,i}n\right\} >0|\mathcal{X}_{n}\right) =\boldsymbol{1}\left\{
\bigcup_{i=1}^{p}\bigcup_{t=1}^{n}\left\{ \left\vert x_{i,t}\right\vert
>b_{n,i}n\right\} \right\} ,
\end{eqnarray*}%
where%
\begin{align*}
& & \mathbb{P}\left( \boldsymbol{1}\left\{
\bigcup_{i=1}^{p}\bigcup_{t=1}^{n}\left\{ \left\vert x_{i,t}\right\vert
>b_{n,i}n\right\} \right\} >0\right) & =\mathbb{P}\left(
\bigcup_{i=1}^{p}\bigcup_{t=1}^{n}\left\{ \left\vert x_{i,t}\right\vert
>b_{n,i}n\right\} >0\right) \\
& & & \leq pn\max_{1\leq i\leq p}\bar{F}_{i}\left( b_{n,i}n\right)
\rightarrow 0.
\end{align*}%
Hence by Markov's inequality%
\begin{equation*}
\left\vert \mathbb{P}\left( \max_{1\leq i\leq p}\left\vert \frac{1}{b_{n,i}}%
\frac{1}{n}\sum_{t=1}^{n}x_{i,t}\xi _{t}-\frac{1}{b_{n,i}}\frac{1}{n}%
\sum_{t=1}^{n}w_{i,t}(b_{n,i}n)\xi _{t}\right\vert >0|\mathcal{X}_{n}\right)
\right\vert =O_{p}\left( pn\max_{1\leq i\leq p}\bar{F}_{i}\left(
b_{n,i}n\right) \right) .
\end{equation*}%
Similarly%
\begin{equation*}
\left\vert \mathbb{P}\left( \max_{1\leq i\leq p}\left\vert \frac{1}{b_{n,i}}%
\frac{1}{n}\sum_{t=1}^{n}x_{i,t}-\frac{1}{b_{n,i}}\frac{1}{n}%
\sum_{t=1}^{n}w_{i,t}(b_{n,i}n)\right\vert >0|\mathcal{X}_{n}\right)
\right\vert =O_{p}\left( pn\max_{1\leq i\leq p}\bar{F}_{i}\left(
b_{n,i}n\right) \right) .
\end{equation*}%
Now replicate arguments from ($a$) to conclude $\Delta _{n}$ $=$ $%
O_{p}(pn\max_{1\leq i\leq p}\bar{F}_{i}\left( b_{n,i}n\right) )$. Hence from
(\ref{supZEZ}) 
\begin{equation*}
\sup_{y\geq c_{0}}\left\vert \mathfrak{P}_{n}(y)-\mathbb{E}\mathfrak{P}%
_{n}(y)\right\vert =O_{p}\left( pn\max_{1\leq i\leq p}\bar{F}_{i}\left(
b_{n,i}n\right) \right) .\text{ }\mathcal{QED}.\medskip
\end{equation*}%
\textbf{Proof of Theorem \ref{thm:CI}. }Write $\mathcal{X}_{n}$ $:=$ $%
\{x_{t}\}_{t=1}^{n}$, $\mathcal{M}_{n}$ $:=$ $\max_{1\leq i\leq
p}|(nb_{n,i})^{-1}\sum_{t=1}^{n}x_{i,t}|$ and $\mathcal{M}_{n,r}^{(\xi )}$ $%
:=$ $\max_{1\leq i\leq p}|(nb_{n,i})^{-1}\sum_{t=1}^{n}x_{i,t}\xi _{t,r}|$, $%
r$ $=$ $1,...,\mathcal{R}.$ The bootstrap distribution is%
\begin{equation*}
\mathbb{\hat{P}}_{n}\left( \mathcal{M}_{n,r}^{(\xi )}\leq y|\mathcal{X}%
_{n}\right) :=\frac{1}{\mathcal{R}_{n}}\sum_{r=1}^{\mathcal{R}_{n}}%
\boldsymbol{1}\left\{ \mathcal{M}_{n,r}^{(\xi )}\leq y\right\} .
\end{equation*}%
Define quantiles $q_{n}(\tau )$ $:=$ $\inf \{y$ $:$ $\mathbb{P}(\mathcal{M}%
_{n}$ $\leq $ $y)$ $\geq $ $\tau \}$, $q_{n}^{\ast }(\tau |\mathcal{X}_{n})$ 
$:=$ $\inf \{y$ $:$ $\mathbb{P}(\mathcal{M}_{n,1}^{(\xi )}$ $\leq $ $y|%
\mathcal{X}_{n})$ $\geq $ $\tau \}$, $q_{n}^{\ast }(\tau )$ $:=$ $\inf \{y$ $%
:$ $\mathbb{P}(\mathcal{M}_{n,1}^{(\xi )}$ $\leq $ $y)$ $\geq $ $\tau \}$,
and $\hat{q}_{n,\mathcal{R}}(\tau ):=\inf \{y$ $:$ $\mathbb{\hat{P}}_{n}(%
\mathcal{M}_{n,1}^{(\xi )}$ $\leq $ $y|\mathcal{X}_{n})$ $\geq $ $\tau \}$.
We first establish $\hat{q}_{n,\mathcal{R}}(\tau )$ $=$ $q_{n}^{\ast }(\tau |%
\mathcal{X}_{n})$ $+$ $o_{p}(1)$ and $q_{n}^{\ast }(\tau |\mathcal{X}_{n})$ $%
=$ $q_{n}^{\ast }(\tau )$ $+$ $o_{p}(1)$, and then prove the claim.\medskip 
\newline
\textbf{Step 1 (}$\hat{q}_{n,\mathcal{R}_{n}}(\tau )$ $-$ $q_{n}^{\ast
}(\tau |\mathcal{X}_{n})$ $\overset{p}{\rightarrow }$ $0$\textbf{).} Because 
$\{\xi _{t,r}\}_{t=1}^{n}$ are iid across $r$, $\mathcal{M}_{n,r}^{(\xi )}$
are iid draws conditional on $\mathcal{X}_{n}$. Thus by the
Dvoretzky--Kiefer--Wolfowitz--Massart inequality \citep{DKW1956,Massart1990}%
, for any $\delta $ $>$ $0$ 
\begin{equation*}
\mathbb{P}\left( \sup_{y\in \mathbb{R}}\left\vert \mathbb{\hat{P}}_{n}\left( 
\mathcal{M}_{n,r}^{(\xi )}\leq y|\mathcal{X}_{n}\right) -\mathbb{P}\left( 
\mathcal{M}_{n,r}^{(\xi )}\leq y|\mathcal{X}_{n}\right) \right\vert >\delta |%
\mathcal{X}_{n}\right) \leq 2\exp \left\{ -2\mathcal{R}_{n}\delta
^{2}\right\} \text{ }a.s.
\end{equation*}%
Now set $\delta $ $=$ $u/\sqrt{\mathcal{R}_{n}}$ for any $u$ $>$ $0$ to yield%
\begin{equation*}
\mathfrak{P}_{n}(u):=\mathbb{P}\left( \sqrt{\mathcal{R}_{n}}\sup_{y\in 
\mathbb{R}}\left\vert \mathbb{\hat{P}}_{n}\left( \mathcal{M}_{n,r}^{(\xi
)}\leq y|\mathcal{X}_{n}\right) -\mathbb{P}\left( \mathcal{M}_{n,r}^{(\xi
)}\leq y|\mathcal{X}_{n}\right) \right\vert >u|\mathcal{X}_{n}\right) \leq
2\exp \left\{ -2u\right\} .
\end{equation*}%
Hence $\mathbb{E}[\mathfrak{P}_{n}(u)]$ $\rightarrow $ $0$ since $\mathcal{R}%
_{n}$ $\rightarrow $ $\infty $, and therefore 
\begin{equation}
\sup_{y\in \mathbb{R}}\left\vert \mathbb{\hat{P}}_{n}\left( \mathcal{M}%
_{n,r}^{(\xi )}\leq y|\mathcal{X}_{n}\right) -\mathbb{\ P}\left( \mathcal{M}%
_{n,r}^{(\xi )}\leq y|\mathcal{X}_{n}\right) \right\vert =O_{p}\left( 1/%
\sqrt{\mathcal{R}_{n}}\right) .  \label{P_hat_P}
\end{equation}%
Next, by construction of generalized inverses, for any $\varepsilon $ $>$ $0$%
,%
\begin{equation*}
\mathbb{P}\left( \mathcal{M}_{n,r}^{(\xi )}\leq q_{n}^{\ast }(\tau |\mathcal{%
X}_{n})-\varepsilon |\mathcal{X}_{n}\right) <\tau <\mathbb{P}\left( \mathcal{%
M}_{n,r}^{(\xi )}\leq q_{n}^{\ast }(\tau |\mathcal{X}_{n})+\varepsilon |%
\mathcal{X}_{n}\right) .
\end{equation*}%
Hence from uniform bound (\ref{P_hat_P}), as $\mathcal{R}_{n}$ $\rightarrow $
$\infty $ $wpa1$%
\begin{equation*}
\mathbb{\hat{P}}_{n}\left( \mathcal{M}_{n,r}^{(\xi )}\leq q_{n}^{\ast }(\tau
|\mathcal{X}_{n})-\varepsilon |\mathcal{X}_{n}\right) <\tau <\mathbb{\hat{P}}%
_{n}\left( \mathcal{M}_{n,r}^{(\xi )}\leq q_{n}^{\ast }(\tau |\mathcal{X}%
_{n})+\varepsilon |\mathcal{X}_{n}\right) .
\end{equation*}%
But by construction of $\hat{q}_{n,\mathcal{R}_{n}}(\tau )$, this yields
immediately $q_{n}^{\ast }(\tau |\mathcal{X}_{n})$ $-$ $\varepsilon $ $<$ $%
\hat{q}_{n,\mathcal{R}_{n}}(\tau )$ $<$ $q_{n}^{\ast }(\tau |\mathcal{X}%
_{n}) $ $+$ $\varepsilon $ $wpa1$, hence $|\hat{q}_{n,\mathcal{R}_{n}}(\tau
) $ $-$ $q_{n}^{\ast }(\tau |\mathcal{X}_{n})|$ $\leq $ $\varepsilon $ $wpa1$%
. Since $\varepsilon $ $>$ $0$ is arbitrary, $\hat{q}_{n,\mathcal{R}%
_{n}}(\tau )$ $-$ $q_{n}^{\ast }(\tau |\mathcal{X}_{n})$ $\overset{p}{%
\rightarrow }$ $0$ follows.\medskip \newline
\textbf{Step 2 (}$q_{n}^{\ast }(\tau |\mathcal{X}_{n})$ $-$ $q_{n}^{\ast
}(\tau )$ $\overset{p}{\rightarrow }$ $0$\textbf{\textbf{)}.} By Theorem \ref%
{thm:boot}.a,b%
\begin{eqnarray*}
&&\sup_{y\geq c_{0}}\left\vert \mathbb{P}\left( \mathcal{M}_{n}^{(\xi )}>y|%
\mathcal{X}_{n}\right) -\mathbb{P}\left( \mathcal{M}_{n}^{(\xi )}>y\right)
\right\vert \\
&&\text{ \ \ \ \ \ \ \ }\leq \sup_{y\geq c_{0}}\left\vert \mathbb{P}\left( 
\mathcal{M}_{n}>y\right) -\mathbb{P}\left( \mathcal{M}_{n}^{(\xi )}>y\right)
\right\vert +\sup_{y\geq c_{0}}\left\vert \mathbb{P}\left( \mathcal{M}%
_{n}>y\right) -\mathbb{P}\left( \mathcal{M}_{n}^{(\xi )}>y|\mathcal{X}%
_{n}\right) \right\vert \\
&&\text{ \ \ \ \ \ \ \ }=O_{p}\left( pn\max_{1\leq i\leq p}\bar{F}%
(nb_{n,i})\right) .
\end{eqnarray*}%
Theorem \ref{thm:Main_frech} implies $\mathcal{M}_{n}$ belongs to the domain
of attraction of the Fr\'{e}chet distribution $\mathcal{F}_{n}(y)$: under $p$
$=$ $o(1/[n\max_{1\leq i\leq p}\bar{F}_{i}\left( b_{n,i}n\right) ])$, 
\begin{equation*}
\sup_{y\geq c_{0}}\left\vert \mathbb{P}\left( \mathcal{M}_{n}\leq y\right) -%
\mathcal{F}_{n}(y)\right\vert =O\left( pn\max_{1\leq i\leq p}\bar{F}%
_{i}\left( b_{n,i}n\right) \right)
\end{equation*}%
where $\mathcal{F}_{n}(y)$ $=$ $\exp \{-n\sum_{i=1}^{p}y^{-\alpha _{i}}\bar{F%
}_{i}(b_{n,i}n)\}$ is strictly positive and continuous. Therefore, $%
q_{n}^{\ast }(\tau |\mathcal{X}_{n})$ $-$ $q_{n}^{\ast }(\tau )$ $\overset{p}%
{\rightarrow }$ $0$ by Lemma 21.2 in \cite{vanderVaart2012}.\medskip \newline
\textbf{Step 3.} Since $\sup_{y\geq c_{0}}|\mathbb{P}(\mathcal{M}_{n}$ $>$ $%
y)$ $-$ $\mathbb{P}(\mathcal{M}_{n}^{(\xi )}$ $>$ $y)|$ $=$ $%
O_{p}(pn\max_{1\leq i\leq p}\bar{F}(nb_{n,i}))$ by Theorem \ref{thm:boot},
the Step 2 argument yields $q_{n}^{\ast }(\tau |\mathcal{X}_{n})$ $-$ $%
q_{n}(\tau )$ $\overset{p}{\rightarrow }$ $0$ from 
\citet[Lemma
21.2]{vanderVaart2012}. Combined with Steps 1 and 2 we have $\hat{q}_{n,%
\mathcal{R}_{n}}(\tau )$ $-$ $q_{n}(\tau )$ $\overset{p}{\rightarrow }$ $0$.
Therefore, by construction and Steps 1 and 2%
\begin{align*}
& & \mathbb{P}\left( \mathcal{M}_{n}\in \mathcal{C}_{n,\mathcal{R}%
_{n}}^{(\xi )}(\tau )\right) & =\mathbb{P}\left( \mathcal{M}_{n}\leq \hat{q}%
_{n,\mathcal{R}_{n}}(\tau /2)\right) -\mathbb{P}\left( \mathcal{M}_{n}\leq 
\hat{q}_{n,\mathcal{R}_{n}}(1-\tau /2)\right) \\
& & & =\mathbb{\hat{P}}_{n}\left( \mathcal{M}_{n,1}^{(\xi )}\leq \hat{q}_{n,%
\mathcal{R}_{n}}(1-\tau /2)\right) -\mathbb{\hat{P}}_{n}\left( \mathcal{M}%
_{n,1}^{(\xi )}\leq \hat{q}_{n,\mathcal{R}_{n}}(\tau /2)\right) \\
& & & \text{ \ \ \ \ \ \ \ }+O_{p}\left( 1/\sqrt{\mathcal{R}_{n}}\right)
+O_{p}\left( pn\max_{1\leq i\leq p}\bar{F}(nb_{n,i})\right) \\
& & & =1-\tau +O_{p}\left( 1/\mathcal{R}_{n}\right) +O_{p}\left( 1/\sqrt{%
\mathcal{R}_{n}}\right) +O_{p}\left( pn\max_{1\leq i\leq p}\bar{F}%
(nb_{n,i})\right) .
\end{align*}%
We use fact that the empirical generalized inverse construct yields $\mathbb{%
\hat{P}}_{n}(\mathcal{M}_{n,1}^{(\xi )}$ $\leq $ $\hat{q}_{n,\mathcal{R}%
_{n}}(\tau ))$ $=$ $\tau $ $+$ $O_{p}\left( 1/\mathcal{R}_{n}\right) $. $%
\mathcal{QED}$.\bigskip \newline
\textbf{Proof of Theorem \ref{thm:pred}}. Write $\bar{\theta}_{n}$ $:=$ $%
\max_{1\leq i\leq p}|\theta _{i}|$ and recall $\mathcal{T}_{n}$ $:=$ $%
\max_{1\leq i\leq p}\{|\hat{\theta}_{i}|$ $\times $ $(nb_{n,i}^{(z)})^{-1}$ $%
\sum_{t=1}^{n}x_{i,t}^{2}\}$, $z_{i,t}$ $:=$ $x_{i,t}v_{i,t}$ and 
\begin{equation*}
\mathcal{Z}_{n}:=\max_{1\leq i\leq p}\left\{ \frac{1}{nb_{n,i}^{(z)}}%
\sum_{t=1}^{n}z_{i,t}\right\} .
\end{equation*}

We first relate $b_{n,i}^{(x^{2})}$ to $b_{n,i}^{(x)}$. Recall $\bar{F}%
_{i}^{(z)}(w)$ $:=$ $\mathbb{P}(|z_{i,t}|$ $>$ $z)$ and $\bar{F}%
_{i}^{(x)}(w) $ $:=$ $\mathbb{P}(|x_{i,t}|$ $>$ $w)$. Thus $\bar{F}%
_{i}^{(x^{2})}(w)$ $:=$ $\mathbb{P}(x_{i,t}^{2}$ $>$ $w)$ $=$ $\bar{F}%
_{i}^{(x)}(\sqrt{w})$. Similarly, $n\bar{F}%
_{i}^{(x^{2})}(b_{n,i}^{(x^{2})}n) $ $=$ $n\bar{F}%
_{i}^{(x)}((b_{n,i}^{(x^{2})}n)^{1/2})$ $\rightarrow $ $0$, hence $%
(b_{n,i}^{(x^{2})}n)^{1/2}$ $=$ $b_{n,i}^{(x)}n$. Notice this yields 
\begin{equation}
b_{n,i}^{(x^{2})}=(b_{n,i}^{(x)})^{2}n\text{ \ }\Longrightarrow \text{ \ }%
\bar{F}_{i}^{(x^{2})}(b_{n,i}^{(x^{2})}n)=\bar{F}%
_{i}^{(x)}([b_{n,i}^{(x^{2})}n]^{1/2})=\bar{F}_{i}^{(x)}(b_{n,i}^{(x)}n).
\label{Fx2Fx}
\end{equation}

By Theorem \ref{thm:Main_frech} with Remark \ref{rm:po}, and $p$ $=$ $%
o(n^{c})$ for $c$ $=$ $\min_{1\leq i\leq p}\{(\zeta _{i}$ $-$ $1/\alpha
_{i}^{(z)}$ $+$ $1)\alpha _{i}^{(z)}\varpi _{i}/2\}$ $-$ $\iota $,%
\begin{align*}
& & \sup_{y\geq c_{0}}\left\vert \mathbb{P}\left( \mathcal{T}_{n}\leq
y\right) -\mathcal{F}_{n}^{(z)}(y)\right\vert & \leq \sup_{y\geq
c_{0}}\left\vert \mathbb{P}\left( \mathcal{T}_{n}\leq y\right) -\mathbb{P}%
\left( \mathcal{Z}_{n}\leq y\right) \right\vert +\sup_{y\geq
c_{0}}\left\vert \mathbb{P}\left( \mathcal{Z}_{n}\leq y\right) -\mathcal{F}%
_{n}^{(z)}(y)\right\vert \\
& & & =\sup_{y\geq c_{0}}\left\vert \mathbb{P}\left( \mathcal{T}_{n}\leq
y\right) -\mathbb{P}\left( \mathcal{Z}_{n}\leq y\right) \right\vert +O\left(
p\sqrt{\mathcal{P}_{n}^{(z)}}\right) .
\end{align*}%
In order to tackle $\sup_{y\geq c_{0}}|\mathbb{P}\left( \mathcal{T}_{n}\leq
y\right) $ $-$ $\mathbb{P}\left( \mathcal{Z}_{n}\leq y\right) |$, note by
construction and the triangle inequality%
\begin{equation*}
\left\vert \mathcal{T}_{n}-\mathcal{Z}_{n}\right\vert =\max_{1\leq i\leq
p}\left\vert \left\vert \hat{\theta}_{i}\right\vert \times \frac{1}{%
nb_{n,i}^{(z)}}\sum_{t=1}^{n}x_{i,t}^{2}-\frac{1}{nb_{n,i}^{(z)}}\left\vert
\sum_{t=1}^{n}z_{i,t}\right\vert \right\vert \leq \max_{1\leq i\leq
p}\left\{ \left\vert \theta _{i}\right\vert \frac{1}{nb_{n,i}^{(z)}}%
\sum_{t=1}^{n}x_{i,t}^{2}\right\} .
\end{equation*}%
Therefore, for any $\delta $ $>$ $0$ and using the union bound, by splitting
the event $\{\mathcal{T}_{n}\leq y\}$%
\begin{equation*}
\left\{ \mathcal{T}_{n}\leq y\right\} =\left( \left\{ \mathcal{T}_{n}\leq
y\right\} \cap \left\{ \left\vert \mathcal{T}_{n}-\mathcal{Z}_{n}\right\vert
\leq \delta \right\} \right) \cup \left( \left\{ \mathcal{T}_{n}\leq
y\right\} \cap \left\{ \left\vert \mathcal{T}_{n}-\mathcal{Z}_{n}\right\vert
>\delta \right\} \right)
\end{equation*}%
it follows%
\begin{eqnarray}
&&\sup_{y\geq c_{0}}\left\vert \mathbb{P}\left( \mathcal{T}_{n}\leq y\right)
-\mathbb{P}\left( \mathcal{Z}_{n}\leq y\right) \right\vert  \label{PTPW} \\
&&\text{ \ \ \ \ \ \ \ }\leq \mathbb{P}\left( \left\vert \mathcal{T}_{n}-%
\mathcal{Z}_{n}\right\vert >\delta \right) +\sup_{y\geq c_{0}}\mathbb{P}%
\left( y-\delta <\mathcal{Z}_{n}\leq y+\delta \right)  \notag \\
&&\text{ \ \ \ \ \ \ \ }\leq \mathbb{P}\left( \max_{1\leq i\leq p}\left\{
\left\vert \theta _{i}\right\vert \frac{1}{nb_{n,i}^{(z)}}%
\sum_{t=1}^{n}x_{i,t}^{2}\right\} >\delta \right) +\sup_{y\geq c_{0}}\mathbb{%
P}\left( y-\delta <\mathcal{Z}_{n}\leq y+\delta \right)  \notag \\
&&\text{ \ \ \ \ \ \ \ }=:\mathbb{P}_{n,1}(\theta ,\delta )+\mathbb{P}%
_{n,2}(y,\delta ).  \notag
\end{eqnarray}%
Similarly, for any $\sigma ,\tilde{\delta}$ $\in $ $(0,\delta )$ satisfying $%
\tilde{\delta}$ $+$ $\sigma $ $=$ $\delta $, 
\begin{eqnarray*}
&&\sup_{y\geq c_{0}}\left\vert \mathbb{P}\left( \mathcal{T}_{n}\leq y\right)
-\mathbb{P}\left( \mathcal{Z}_{n}\leq y\right) \right\vert \\
&&\text{ \ \ \ \ \ \ \ \ \ \ \ }\geq \mathbb{P}\left( \left\vert \mathcal{T}%
_{n}-\mathcal{Z}_{n}\right\vert >\tilde{\delta}\right) -\sup_{y\geq c_{0}}%
\mathbb{P}\left( y-\tilde{\delta}<\mathcal{Z}_{n}\leq y+\tilde{\delta}\right)
\\
&&\text{ \ \ \ \ \ \ \ \ \ \ \ }\geq \mathbb{P}\left( \max_{1\leq i\leq
p}\left\{ \left\vert \theta _{i}\right\vert \frac{1}{nb_{n,i}^{(z)}}%
\sum_{t=1}^{n}x_{i,t}^{2}\right\} >\tilde{\delta}+\sigma \right) -\mathbb{P}%
\left( \mathcal{Z}_{n}>\sigma \right) \\
&&\text{ \ \ \ \ \ \ \ \ \ \ \ \ \ \ \ \ \ \ \ \ \ \ \ }-\sup_{y\geq c_{0}}%
\mathbb{P}\left( y-\tilde{\delta}<\mathcal{Z}_{n}\leq y+\tilde{\delta}\right)
\\
&&\text{ \ \ \ \ \ \ \ \ \ \ \ }=\mathbb{P}\left( \max_{1\leq i\leq
p}\left\{ \left\vert \theta _{i}\right\vert \frac{1}{nb_{n,i}^{(z)}}%
\sum_{t=1}^{n}x_{i,t}^{2}\right\} >\delta \right) -\mathbb{P}\left( \mathcal{%
Z}_{n}>\sigma \right) \\
&&\text{ \ \ \ \ \ \ \ \ \ \ \ \ \ \ \ \ \ \ \ \ \ \ \ }-\sup_{y\geq c_{0}}%
\mathbb{P}\left( y-\tilde{\delta}<\mathcal{Z}_{n}\leq y+\tilde{\delta}%
\right) .
\end{eqnarray*}

Apply Theorem \ref{thm:Main_frech} and Remark \ref{rm:po} to $\mathbb{P}(%
\mathcal{Z}_{n}$ $>$ $\sigma )$, 
\begin{align*}
& & \mathbb{P}\left( \mathcal{Z}_{n}>\sigma \right) & =\left\{ 1-\mathcal{F}%
_{n}^{(z)}\left( \sigma \right) \right\} +O\left( p\sqrt{\mathcal{P}%
_{n}^{(z)}}\right) \\
& & & \leq 1-\exp \left\{ -\max_{1\leq i\leq p}\sigma ^{-\alpha
_{i}^{(z)}}\times pn\max_{1\leq i\leq p}\bar{F}_{i}^{(z)}(b_{n,i}^{(z)}n)%
\right\} +O\left( p\sqrt{\mathcal{P}_{n}^{(z)}}\right) \\
& & & =\max_{1\leq i\leq p}\sigma ^{-\alpha _{i}^{(z)}}pn\max_{1\leq i\leq p}%
\bar{F}_{i}^{(z)}(b_{n,i}^{(z)}n)\times \left( 1+o(1)\right) +O\left( p\sqrt{%
\mathcal{P}_{n}^{(z)}}\right)
\end{align*}%
where the inequality uses the construction of $\mathcal{F}_{n}^{(z)}\left(
\sigma \right) $ and the second equality follows from the
mean-value-theorem. Notice $\max_{1\leq i\leq p}\sigma ^{-\alpha _{i}^{(z)}}$
$\leq $ $\sigma ^{-\min_{i\in \mathbb{N}}\alpha _{i}^{(z)}}$ $\leq $ $K$.
Hence%
\begin{equation*}
\mathbb{P}\left( \mathcal{Z}_{n}>\sigma \right) =O\left( pn\max_{1\leq i\leq
p}\bar{F}_{i}^{(z)}(b_{n,i}^{(z)}n)\right) +O\left( p\sqrt{\mathcal{P}%
_{n}^{(z)}}\right) .
\end{equation*}

We now bound $\mathbb{P}_{n,1}(\theta ,\delta )$ in (\ref{PTPW}). Add and
subtract Fr\'{e}chet laws from the first probability in (\ref{PTPW}), apply
Theorem \ref{thm:Main_frech} with Remark \ref{rm:po} to $\max_{1\leq i\leq
p}\{(nb_{n,i}^{(x^{2})})^{-1}\sum_{t=1}^{n}x_{i,t}^{2}\}$, invoke Lemma \ref%
{lm:uni_pot} and use $\lim \inf_{n\rightarrow \infty
}b_{n,i}^{(x^{2})}/b_{n,i}^{(z)}$ $\leq $ $1$ under $\zeta _{i}^{(z)}$ $\geq 
$ $1$ $+$ $2\zeta _{i}^{(x)}$ cf. Remark \ref{rm:bx2}, to deduce for $\delta 
$ $>$ $0$%
\begin{align}
& & \mathbb{P}_{n,1}(\theta ,\delta )& =\mathbb{P}\left( \max_{1\leq i\leq
p}\left\{ \frac{b_{n,i}^{(x^{2})}}{b_{n,i}^{(z)}}\frac{\left\vert \theta
_{i}\right\vert }{nb_{n,i}^{(x^{2})}}\sum_{t=1}^{n}x_{i,t}^{2}\right\}
>\delta \right) -\left( 1-\mathcal{F}_{n}^{(x^{2})}\left( \delta /\theta
\right) \right)  \label{Pthx2} \\
& & & \text{ \ \ \ \ \ \ \ }+\left( 1-\mathcal{F}_{n}^{(x^{2})}\left( \delta
/\theta \right) \right)  \notag \\
& & & \leq \mathbb{P}\left( \max_{1\leq i\leq p}\left\{ \frac{\left\vert
\theta _{i}\right\vert }{nb_{n,i}^{(x^{2})}}\sum_{t=1}^{n}x_{i,t}^{2}\right%
\} >\delta \right) -\left( 1-\mathcal{F}_{n}^{(x^{2})}\left( \delta
/\left\vert \theta _{i}\right\vert \right) \right)  \notag \\
& & & \text{ \ \ \ \ \ \ \ }+\left( 1-\mathcal{F}_{n}^{(x^{2})}\left( \delta
/\left\vert \theta _{i}\right\vert \right) \right)  \notag \\
& & & =O\left( p\sqrt{\mathcal{P}_{n}^{(x^{2})}(\theta )}\right) +\left( 1-%
\mathcal{F}_{n}^{(x^{2})}\left( \delta /\left\vert \theta _{i}\right\vert
\right) \right) .  \notag
\end{align}%
We need to characterize and bound $\mathcal{P}_{n}^{(x^{2})}(\theta )$ in (%
\ref{Pthx2}). Under globally bounded heterogeneity and construction (\ref{UP}%
) for $\mathcal{P}_{n}$ adjusted for $b_{n,i}^{(x^{2})}/|\theta _{i}|$, 
\begin{align*}
& & \mathcal{P}_{n}^{(x^{2})}(\theta )& =\max_{1\leq i\leq p}\left\{ n\bar{F}%
_{i}^{(x^{2})}\left( \frac{b_{n,i}^{(x^{2})}}{\left\vert \theta
_{i}\right\vert }n\right) \right\} \\
& & & \text{ \ \ \ }+\max_{1\leq i\leq p}\left\{ \left( n\bar{F}%
_{i}^{(x^{2})}\left( \frac{b_{n,i}^{(x^{2})}}{\left\vert \theta
_{i}\right\vert }n\right) \right) ^{1-\iota }\vee \frac{1}{n^{\zeta _{i}/3}}%
\left( n\bar{F}_{i}^{(x^{2})}\left( \frac{b_{n,i}^{(x^{2})}}{\left\vert
\theta _{i}\right\vert }n\right) \right) ^{1/2+\iota }\right\} \\
& & & =\max_{1\leq i\leq p}\left\vert \theta _{i}\right\vert ^{\alpha
_{i}^{(x^{2})}}n\bar{F}_{i}^{(x^{2})}\left( b_{n,i}^{(x^{2})}n\right) \\
& & & \text{ \ \ \ }+\max_{1\leq i\leq p}\left\{ \left( \left\vert \theta
_{i}\right\vert ^{\alpha _{i}^{(x^{2})}}n\bar{F}_{i}^{(x^{2})}\left(
b_{n,i}^{(x^{2})}n\right) \right) ^{1-\iota }\vee \frac{\left( \left\vert
\theta _{i}\right\vert ^{\alpha _{i}^{(x^{2})}}n\bar{F}_{i}^{(x^{2})}\left(
b_{n,i}^{(x^{2})}n\right) \right) ^{1/2+\iota }}{n^{\zeta _{i}/3}}\right\} \\
& & & \leq \max_{1\leq i\leq p}\left\{ \left\vert \theta _{i}\right\vert
^{\alpha _{i}^{(x^{2})}}n\bar{F}_{i}^{(x^{2})}\left(
b_{n,i}^{(x^{2})}n\right) \right\} \\
& & & \text{ \ \ \ }+\max_{1\leq i\leq p}\left\{ \left\vert \theta
_{i}\right\vert ^{\alpha _{i}^{(x^{2})}-\iota }\left( n\bar{F}%
_{i}^{(x^{2})}\left( b_{n,i}^{(x^{2})}n\right) \right) ^{1-\iota }\vee \frac{%
\left\vert \theta _{i}\right\vert ^{\alpha _{i}^{(x^{2})}/2-\iota }\left( n%
\bar{F}_{i}^{(x^{2})}\left( b_{n,i}^{(x^{2})}n\right) \right) ^{1/2+\iota }}{%
n^{\zeta _{i}/3}}\right\} .
\end{align*}%
From (\ref{Fx2Fx}), $\bar{F}_{i}^{(x^{2})}(b_{n,i}^{(x^{2})}n)$ $=$ $\bar{F}%
_{i}^{(x)}(b_{n,i}^{(x)}n)$, and $\alpha _{i}^{(x^{2})}$ $=$ $\alpha
_{i}^{(x)/2}$ under (\ref{RV}). Hence%
\begin{align}
& & \mathcal{P}_{n}^{(x^{2})}(\theta )& \leq \max_{1\leq i\leq p}\left\vert
\theta _{i}\right\vert ^{\alpha _{i}^{(x)}/2}\max_{1\leq i\leq p}n\bar{F}%
_{i}^{(x)}\left( b_{n,i}^{(x)}n\right)  \label{Pnx2} \\
& & & \text{ \ \ \ }+\max_{1\leq i\leq p}\left\{ \left\vert \theta
_{i}\right\vert ^{\alpha _{i}^{(x)}/2-\iota }\vee \left\vert \theta
_{i}\right\vert ^{\alpha _{i}^{(x)}/4-\iota }\right\}  \notag \\
& & & \text{ \ \ \ \ \ \ \ \ \ \ \ }\times \max_{1\leq i\leq p}\left\{
\left( n\bar{F}_{i}^{(x)}\left( b_{n,i}^{(x)}n\right) \right) ^{1-\iota
}\vee \frac{1}{n^{\zeta _{i}/3}}\left( n\bar{F}_{i}^{(x)}\left(
b_{n,i}^{(x)}n\right) \right) ^{1/2+\iota }\right\}  \notag \\
& & & \leq \max_{1\leq i\leq p}\left\{ \left\vert \theta _{i}\right\vert
^{\alpha _{i}^{(x)}/2-\iota }\vee \left\vert \theta _{i}\right\vert ^{\alpha
_{i}^{(x)}/4-\iota }\right\} \times \mathcal{P}_{n}^{(x)}.  \notag
\end{align}%
Now $\mathcal{F}_{n}^{(x^{2})}\left( \cdot \right) $ in (\ref{Pthx2}).
Notice $\epsilon _{n,i}^{(x^{2})}$ $:=$ $pn\bar{F}%
_{i}^{(x^{2})}(b_{n,i}^{(x^{2})}n)$ $=$ $pn\bar{F}_{i}^{(x)}(b_{n,i}^{(x)}n)$
$=:$ $\epsilon _{n,i}^{(x)}$, cf. (\ref{Fx2Fx}), generates the following $%
x_{i,t}^{2}$-based and $x_{i,t}$-based composite Fr\'{e}chet law relation: 
\begin{align}
& & \mathcal{F}_{n}^{(x^{2})}\left( \delta /\theta \right) & =\exp \left\{ -%
\frac{1}{p}\sum_{i=1}^{p}\frac{\left\vert \theta _{i}\right\vert ^{\alpha
_{i}^{(x)}/2}}{\delta ^{\alpha _{i}^{(x)}/2}}\epsilon
_{n,i}^{(x^{2})}\right\} =\exp \left\{ -\frac{1}{p}\sum_{i=1}^{p}\left( 
\frac{\left\vert \theta _{i}\right\vert }{\delta }\right) ^{\alpha
_{i}^{(x)}/2}\epsilon _{n,i}^{(x)}\right\}  \label{F2F} \\
& & & =:\mathcal{F}_{n}^{(x)}\left( \sqrt{\delta /\theta }\right) .  \notag
\end{align}%
By the mean-value-theorem%
\begin{align*}
& & 1-\mathcal{F}_{n}^{(x)}\left( \sqrt{\delta /\theta }\right) & =1-\exp
\left\{ -\frac{1}{p}\sum_{i=1}^{p}\left( \frac{\left\vert \theta
_{i}\right\vert }{\delta }\right) ^{\alpha _{i}^{(x)}/2}\epsilon
_{n,i}^{(x)}\right\} \\
& & & =O\left( \max_{1\leq i\leq p}\left( \frac{\left\vert \theta
_{i}\right\vert }{\delta }\right) ^{\alpha _{i}^{(x)}/2}pn\max_{1\leq i\leq
p}\bar{F}_{i}^{(x)}(b_{n,i}^{(x)}n)\right) .
\end{align*}%
Together (\ref{Pthx2})-(\ref{F2F}) yield%
\begin{align}
& & \mathbb{P}\left( \max_{1\leq i\leq p}\left\{ \left\vert \theta
_{i}\right\vert \frac{1}{nb_{n,i}^{(z)}}\sum_{t=1}^{n}x_{i,t}^{2}\right\}
>\delta \right) & =O\left( p\sqrt{\max_{1\leq i\leq p}\left\{ \left\vert
\theta _{i}\right\vert ^{\alpha _{i}^{(x)}/2-\iota }\vee \left\vert \theta
_{i}\right\vert ^{\alpha _{i}^{(x)}/4-\iota }\right\} \mathcal{P}_{n}^{(x)}}%
\right)  \label{Px2} \\
& & & \text{ \ }+O\left( \max_{1\leq i\leq p}\left( \frac{\left\vert \theta
_{i}\right\vert }{\delta }\right) ^{\alpha _{i}^{(x)}/2}pn\max_{1\leq i\leq
p}\bar{F}_{i}^{(x)}(b_{n,i}^{(x)}n)\right) .  \notag
\end{align}

Next, for $\mathbb{P}_{n,2}(y,\delta )$ in (\ref{PTPW}) apply Theorem \ref%
{thm:Main_frech}, Remark \ref{rm:po}, and Corollary \ref{cor:p} to $\mathcal{%
Z}_{n}$ with the triangle inequality to deduce%
\begin{align}
& & \mathbb{P}_{n,2}(y,\delta )& \leq \sup_{y\geq c_{0}}\left\vert \mathcal{F%
}_{n}^{(z)}(y+\delta )-\mathcal{F}_{n}^{(z)}(y-\delta )\right\vert
+2\sup_{y\geq c_{0}}\left\vert \mathbb{P}\left( \mathcal{Z}_{n}\leq y\right)
-\mathcal{F}_{n}^{(z)}(y)\right\vert  \label{PW} \\
& & & =\sup_{y\geq c_{0}}\left\vert \mathcal{F}_{n}^{(z)}(y+\delta )-%
\mathcal{F}_{n}^{(z)}(y-\delta )\right\vert +O\left( p\sqrt{\mathcal{P}%
_{n}^{(z)}}\right) .  \notag
\end{align}%
By definition%
\begin{eqnarray*}
&&\mathcal{F}_{n}^{(z)}(y):=\exp \left\{ -\mathcal{Y}_{n}^{(z)}(y)\right\} 
\text{ with }\mathcal{Y}_{n}^{(z)}(y):=\frac{1}{p}\sum_{i=1}^{p}y^{-\alpha
_{i}^{(z)}}\epsilon _{n,i}^{(z)} \\
&&\partial \mathcal{F}_{n}^{(z)}(y):=\frac{\partial }{\partial y}\mathcal{F}%
_{n}^{(z)}(y)=-\mathcal{F}_{n}^{(z)}(y)\frac{\partial }{\partial y}\mathcal{Y%
}_{n}^{(z)}(y).
\end{eqnarray*}%
Hence, for some $\gamma ^{\ast }$ $\in $ $[-\delta ,\delta ]$ by the
mean-value-theorem%
\begin{eqnarray}
\left\vert \mathcal{F}_{n}^{(z)}(y+\delta )-\mathcal{F}_{n}^{(z)}(y-\delta
)\right\vert &\leq &2\delta \left\vert \partial \mathcal{F}_{n}^{(z)\prime
}(y-\gamma ^{\ast })\right\vert  \label{EE} \\
&=&2\delta \left\vert \mathcal{F}_{n}^{(z)}(y-\gamma ^{\ast })\frac{\partial 
}{\partial y}\mathcal{Y}_{n}^{(z)}(y-\gamma ^{\ast })\right\vert .  \notag
\end{eqnarray}%
Trivially $\sup_{y\geq c_{0}}\mathcal{F}_{n}^{(z)}(y)$ $=$ $\mathcal{F}%
_{n}^{(z)}(c_{0})$ $\in $ $[0,1)$. Moreover,%
\begin{equation}
\sup_{y\geq c_{0}}\left\vert \frac{\partial }{\partial y}\mathcal{Y}%
_{n}^{(z)}(y)\right\vert =\left\vert \frac{1}{p}\sum_{i=1}^{p}\frac{\alpha
_{i}^{(z)}}{c_{0}^{\alpha _{i}^{(z)}+1}}\epsilon _{n,i}^{(z)}\right\vert
\leq K\max_{1\leq i\leq p}\left\vert \epsilon _{n,i}^{(z)}\right\vert
=Kpn\max_{1\leq i\leq p}\bar{F}_{i}^{(z)}(b_{n,i}^{(z)}n).  \label{dHdy}
\end{equation}%
Combine (\ref{PW})-(\ref{dHdy}) to deduce%
\begin{equation*}
\sup_{y\geq c_{0}}\mathbb{P}\left( y-\delta <\mathcal{Z}_{n}\leq y+\delta
\right) =O\left( \delta pn\max_{1\leq i\leq p}\bar{F}%
_{i}^{(z)}(b_{n,i}^{(z)}n)\right) +O\left( p\sqrt{\mathcal{P}_{n}^{(z)}}%
\right) .
\end{equation*}%
Combining bounds and using $\tilde{\delta}$ $<$ $\delta $ now yields%
\begin{eqnarray*}
&&\left\vert \sup_{y\geq c_{0}}\left\vert \mathbb{P}\left( \mathcal{T}%
_{n}\leq y\right) -\mathbb{P}\left( \mathcal{Z}_{n}\leq y\right) \right\vert
-\mathbb{P}\left( \max_{1\leq i\leq p}\left\{ \left\vert \theta
_{i}\right\vert \frac{1}{nb_{n,i}^{(z)}}\sum_{t=1}^{n}x_{i,t}^{2}\right\}
>\delta \right) \right\vert \\
&&\text{ \ \ \ \ \ \ \ }=O\left( \sup_{y\geq c_{0}}\mathbb{P}\left( y-\delta
<\mathcal{Z}_{n}\leq y+\delta \right) +\mathbb{P}\left( \mathcal{Z}%
_{n}>\sigma \right) \right) \\
&&\text{ \ \ \ \ \ \ \ }=O\left( \left( \delta +1\right) pn\max_{1\leq i\leq
p}\bar{F}_{i}^{(z)}(b_{n,i}^{(z)}n)\right) +O\left( p\sqrt{\mathcal{P}%
_{n}^{(z)}}\right) .
\end{eqnarray*}%
Therefore using (\ref{Px2}):%
\begin{eqnarray*}
&&\sup_{y\geq c_{0}}\left\vert \mathbb{P}\left( \mathcal{T}_{n}\leq y\right)
-\mathcal{F}_{n}^{(z)}(y)\right\vert \\
&&\text{ \ \ \ \ \ \ \ }=O\left( \left( \delta +1\right) pn\max_{1\leq i\leq
p}\bar{F}_{i}^{(z)}(b_{n,i}^{(z)}n)\right) +O\left( p\sqrt{\mathcal{P}%
_{n}^{(z)}}\right) \\
&&\text{ \ \ \ \ \ \ \ \ \ \ \ \ \ \ \ }+O\left( p\sqrt{\max_{1\leq i\leq
p}\left\{ \left\vert \theta _{i}\right\vert ^{\alpha _{i}^{(x)}/2-\iota
}\vee \left\vert \theta _{i}\right\vert ^{\alpha _{i}^{(x)}/4-\iota
}\right\} \mathcal{P}_{n}^{(x)}}\right) \\
&&\text{ \ \ \ \ \ \ \ \ \ \ \ \ \ \ \ }+O\left( \max_{1\leq i\leq p}\left( 
\frac{\left\vert \theta _{i}\right\vert }{\delta }\right) ^{\alpha
_{i}^{(x)}/2}pn\max_{1\leq i\leq p}\bar{F}_{i}^{(x)}(b_{n,i}^{(x)}n)\right) .
\end{eqnarray*}

Now choose $\delta $ $=$ $\bar{\theta}_{n}^{1/2}$. Hence under $H_{1}^{L}$%
\begin{eqnarray*}
&&\sup_{y\geq c_{0}}\left\vert \mathbb{P}\left( \mathcal{T}_{n}\leq y\right)
-\mathcal{F}_{n}^{(z)}(y)\right\vert \\
&&\text{ \ \ \ \ \ \ \ }=O\left( \left( \bar{\theta}_{n}^{1/2}+1\right)
pn\max_{1\leq i\leq p}\bar{F}_{i}^{(z)}(b_{n,i}^{(z)}n)\right) +O\left( p%
\sqrt{\mathcal{P}_{n}^{(z)}}\right) \\
&&\text{ \ \ \ \ \ \ \ \ \ \ \ \ \ \ \ }+O\left( p\sqrt{\max_{1\leq i\leq
p}\left\{ \bar{\theta}_{n}^{\alpha _{i}^{(x)}/2-\iota }\vee \bar{\theta}%
_{n}^{\alpha _{i}^{(x)}/4-\iota }\right\} \mathcal{P}_{n}^{(x)}}\right) \\
&&\text{ \ \ \ \ \ \ \ \ \ \ \ \ \ \ \ }+O\left( \max_{1\leq i\leq p}\left\{ 
\bar{\theta}_{n}^{\alpha _{i}^{(x)}/4}\right\} pn\max_{1\leq i\leq p}\bar{F}%
_{i}^{(x)}(b_{n,i}^{(x)}n)\right) .
\end{eqnarray*}

Under $H_{0}$, $\bar{\theta}_{n}$ $=$ $0$, we thus have shown%
\begin{equation*}
\sup_{y\geq c_{0}}\left\vert \mathbb{P}\left( \mathcal{T}_{n}\leq y\right) -%
\mathcal{F}_{n}^{(z)}(y)\right\vert =O\left( pn\max_{1\leq i\leq p}\bar{F}%
_{i}^{(z)}(b_{n,i}^{(z)}n)\right) +O\left( p\sqrt{\mathcal{P}_{n}^{(z)}}%
\right) .
\end{equation*}%
Finally, under globally bounded heterogeneity and%
\begin{align*}
& & \mathcal{P}_{n}^{(z)}& =\max_{1\leq i\leq p}n\bar{F}_{i}^{(z)}\mathbb{(}%
b_{n,i}^{(z)}n)+\max_{1\leq i\leq p}\left\{ \left[ \left( n\bar{F}%
_{i}^{(z)}(b_{n,i}^{(z)}n)\right) ^{1-\iota }\right] \vee \left[ \frac{1}{%
n^{\zeta _{i}/3}}\left( n\bar{F}_{i}^{(z)}(b_{n,i}^{(z)}n)\right)
^{1/2+\iota }\right] \right\} \\
& & & =\max_{1\leq i\leq p}\left\{ \left[ \left( n\bar{F}%
_{i}^{(z)}(b_{n,i}^{(z)}n)\right) ^{1-\iota }\right] \vee \left[ \frac{1}{%
n^{\zeta _{i}/3}}\left( n\bar{F}_{i}^{(z)}(b_{n,i}^{(z)}n)\right)
^{1/2+\iota }\right] \right\} \times \left( 1+o(1)\right)
\end{align*}%
it follows 
\begin{equation*}
n\max_{1\leq i\leq p}\bar{F}_{i}^{(z)}(b_{n,i}^{(z)}n)<\sqrt{\max_{1\leq
i\leq p}\left\{ \left[ \left( n\bar{F}_{i}^{(z)}(b_{n,i}^{(z)}n)\right)
^{1-\iota }\right] \vee \left[ \frac{1}{n^{\zeta _{i}/3}}\left( n\bar{F}%
_{i}^{(z)}(b_{n,i}^{(z)}n)\right) ^{1/2+\iota }\right] \right\} }.
\end{equation*}%
Hence $O(pn\max_{1\leq i\leq p}\bar{F}_{i}^{(z)}(b_{n,i}^{(z)}n))$ $+$ $O(p%
\sqrt{\mathcal{P}_{n}^{(z)}})$ $=$ $O(p\sqrt{\mathcal{P}_{n}^{(z)}})$,
completing the proof. $\mathcal{QED}$.\medskip \newline
\textbf{Proof of Theorem \ref{thm:pred_test}.}\medskip \newline
\textbf{Step 1 (}$\mathcal{T}_{n}^{(\xi )}$ $\approx $ $\mathcal{F}%
_{n}^{(z)}(y)$\textbf{).} We first prove $\mathcal{T}_{n}^{(\xi )}$ is $wpa1$
a draw from the sequence of approximating null distributions $\{\mathcal{F}%
_{n}^{(z)}(y)\}_{n\in \mathbb{N}}$ of $\mathcal{T}_{n}$: 
\begin{eqnarray}
&&\sup_{y\geq c_{0}}\left\vert \mathbb{P}\left( \mathcal{T}_{n}^{(\xi )}\leq
y\right) -\mathcal{F}_{n}^{(z)}(y)\right\vert \rightarrow 0  \label{PF} \\
&&\sup_{y\geq c_{0}}\left\vert \mathbb{P}\left( \mathcal{T}_{n}^{(\xi )}\leq
y\mid \left\{ z_{t}\right\} _{t=1}^{n}\right) -\mathcal{F}%
_{n}^{(z)}(y)\right\vert \overset{p}{\rightarrow }0.  \label{PF|z}
\end{eqnarray}

\textbf{Step 1.1 ((\ref{PF})).} Write 
\begin{equation}
\mathcal{Z}_{n}^{(\xi )}:=\max_{1\leq i\leq p}\left\vert \frac{1}{%
nb_{n,i}^{(z)}}\sum_{t=1}^{n}z_{i,t}\xi _{t}\right\vert .  \label{ZnE}
\end{equation}%
By Theorem \ref{thm:boot}\ and $pn\max_{1\leq i\leq p}\bar{F}%
_{i}^{(z)}\left( b_{n,i}n\right) $ $=$ $o(1)$,%
\begin{equation}
\sup_{y\geq c_{0}}\left\vert \mathbb{P}\left( \mathcal{Z}_{n}^{(\xi )}\leq
y\right) -\mathcal{F}_{n}^{(z)}(y)\right\vert =O\left( pn\max_{1\leq i\leq p}%
\bar{F}_{i}^{(z)}\left( b_{n,i}n\right) \right) \rightarrow 0.  \label{ZeFy}
\end{equation}%
It therefore suffices to prove%
\begin{align}
\sup_{y\geq c_{0}}\left\vert \mathbb{P}\left( \mathcal{T}_{n}^{(\xi )}\leq
y\right) -\mathbb{P}\left( \mathcal{Z}_{n}^{(\xi )}\leq y\right) \right\vert
\rightarrow 0.  \label{PTPZ}
\end{align}

Observe 
\begin{align*}
& & \mathcal{T}_{n}^{(\xi )}& =\max_{1\leq i\leq p}\left\vert \frac{1}{%
nb_{n,i}^{(z)}}\sum_{t=1}^{n}x_{i,t}\hat{v}_{i,t}\xi _{t}\right\vert \\
& & & =\max_{1\leq i\leq p}\left\vert \frac{1}{nb_{n,i}^{(z)}}%
\sum_{t=1}^{n}\left( z_{i,t}+\theta _{i}x_{i,t}^{2}-\hat{\theta}%
_{i}x_{i,t}^{2}\right) \xi _{t}\right\vert \\
& & & =\max_{1\leq i\leq p}\left\vert \frac{1}{nb_{n,i}^{(z)}}%
\sum_{t=1}^{n}z_{i,t}\xi _{t}-\left( \hat{\theta}_{i}-\theta _{i}\right) 
\frac{1}{nb_{n,i}^{(z)}}\sum_{t=1}^{n}x_{i,t}^{2}\xi _{t}\right\vert
\end{align*}%
and $|\sum_{t=1}^{n}x_{i,t}^{2}\xi _{t}|/\sum_{t=1}^{n}x_{i,t}^{2}\leq
\sum_{t=1}^{n}x_{i,t}^{2}/\sum_{t=1}^{n}x_{i,t}^{2}$ $=$ $1$, hence%
\begin{align*}
& & \left\vert \mathcal{T}_{n}^{(\xi )}-\mathcal{Z}_{n}^{(\xi )}\right\vert
& \leq \max_{1\leq i\leq p}\left\{ \left\vert \hat{\theta}_{i}-\theta
_{i}\right\vert \frac{1}{nb_{n,i}^{(z)}}\sum_{t=1}^{n}x_{i,t}^{2}\xi
_{t}\right\} \\
& & & \leq \max_{1\leq i\leq p}\left\{ \left\vert \hat{\theta}_{i}-\theta
_{i}\right\vert \frac{1}{nb_{n,i}^{(z)}}\sum_{t=1}^{n}x_{i,t}^{2}\xi
_{t}\right\} \\
& & & =\max_{1\leq i\leq p}\left\vert \frac{1}{nb_{n,i}^{(z)}}%
\sum_{t=1}^{n}z_{i,t}\frac{\sum_{t=1}^{n}x_{i,t}^{2}\xi _{t}}{%
\sum_{t=1}^{n}x_{i,t}^{2}}\right\vert \leq \max_{1\leq i\leq p}\left\vert 
\frac{1}{nb_{n,i}^{(z)}}\sum_{t=1}^{n}z_{i,t}\right\vert :=\mathcal{R}_{n}.
\end{align*}%
By Theorem \ref{thm:Main_frech} 
\begin{equation*}
\sup_{y\geq c_{0}}\left\vert \mathbb{P}\left( \max_{1\leq i\leq p}\left\vert 
\frac{1}{nb_{n,i}^{(z)}}\sum_{t=1}^{n}z_{i,t}\right\vert \leq y\right) -%
\mathcal{F}_{n}^{(z)}(y)\right\vert =O\left( p\left[ \mathcal{P}_{n}^{(z)}+%
\sqrt{\mathcal{U}_{n}^{(z)}}\right] \right) =o(1),
\end{equation*}%
and by construction $\mathcal{F}_{n}^{(z)}(y)$ $\rightarrow $ $1$ $\forall y$
$>$ $0$. Therefore $\mathcal{R}_{n}$ $=$ $o_{p}(1)$.

Next, use $|\mathcal{T}_{n}^{(\xi )}$ $-$ $\mathcal{Z}_{n}^{(\xi )}|$ $\leq $
$\mathcal{R}_{n}$ to deduce for any $\delta $ $>$ $0$ by subadditivity and
Boole's inequality both%
\begin{equation*}
\mathbb{P}\left( \mathcal{Z}_{n}^{(\xi )}\leq y-\delta \right) -\mathbb{P}%
\left( \mathcal{R}_{n}>\delta \right) \leq \mathbb{P}\left( \mathcal{T}%
_{n}^{(\xi )}\leq y\right) \leq \mathbb{P}\left( \mathcal{Z}_{n}^{(\xi
)}\leq y+\delta \right) +\mathbb{P}\left( \mathcal{R}_{n}>\delta \right) .
\end{equation*}%
Hence%
\begin{eqnarray*}
&&\left\vert \mathbb{P}\left( \mathcal{T}_{n}^{(\xi )}\leq y\right) -\mathbb{%
P}\left( \mathcal{Z}_{n}^{(\xi )}\leq y\right) \right\vert \\
&&\text{ \ \ \ \ \ \ \ }\leq \left[ \mathbb{P}\left( \mathcal{Z}_{n}^{(\xi
)}\leq y+\delta \right) -\mathbb{P}\left( \mathcal{Z}_{n}^{(\xi )}\leq
y\right) +\mathbb{P}\left( \mathcal{R}_{n}>\delta \right) \right] \\
&&\text{ \ \ \ \ \ \ \ \ \ \ \ \ \ \ \ \ \ \ \ \ \ }\vee \left[ \mathbb{P}%
\left( \mathcal{Z}_{n}^{(\xi )}\leq y\right) -\mathbb{P}\left( \mathcal{Z}%
_{n}^{(\xi )}\leq y-\delta \right) +\mathbb{P}\left( \mathcal{R}_{n}>\delta
\right) \right] ,
\end{eqnarray*}%
and therefore%
\begin{eqnarray*}
&&\sup_{y\geq c_{0}}\left\vert \mathbb{P}\left( \mathcal{T}_{n}^{(\xi )}\leq
y\right) -\mathbb{P}\left( \mathcal{Z}_{n}^{(\xi )}\leq y\right) \right\vert
\\
&&\text{ \ \ \ \ \ \ \ \ \ \ \ }\leq \sup_{y\geq c_{0}}\left\{ \left[ 
\mathbb{P}\left( \mathcal{Z}_{n}^{(\xi )}\leq y+\delta \right) -\mathbb{P}%
\left( \mathcal{Z}_{n}^{(\xi )}\leq y\right) +\mathbb{P}\left( \mathcal{R}%
_{n}>\delta \right) \right] \right. \\
&\text{ \ \ \ \ }&\text{\ \ \ \ \ \ \ \ \ \ \ \ \ \ \ \ \ \ \ \ \ \ \ \ \ \
\ \ \ }\left. \vee \left[ \mathbb{P}\left( \mathcal{Z}_{n}^{(\xi )}\leq
y\right) -\mathbb{P}\left( \mathcal{Z}_{n}^{(\xi )}\leq y-\delta \right) +%
\mathbb{P}\left( \mathcal{R}_{n}>\delta \right) \right] \right\} \\
&&\text{ \ \ \ \ \ \ \ \ \ \ \ }\leq \sup_{y\geq c_{0}}\left\{ \mathbb{P}%
\left( \mathcal{Z}_{n}^{(\xi )}\leq y+\delta \right) -\mathbb{P}\left( 
\mathcal{Z}_{n}^{(\xi )}\leq y-\delta \right) \right\} +\mathbb{P}\left( 
\mathcal{R}_{n}>\delta \right) .
\end{eqnarray*}

Consider $\sup_{y\geq c_{0}}\{\mathbb{P}(\mathcal{Z}_{n}^{(\xi )}$ $\leq $ $y
$ $+$ $\delta )$ $-$ $\mathbb{P}(\mathcal{Z}_{n}^{(\xi )}$ $\leq $ $y$ $-$ $%
\delta )\}$. We have 
\begin{eqnarray*}
&&\sup_{y\geq c_{0}}\left\{ \mathbb{P}\left( \mathcal{Z}_{n}^{(\xi )}\leq
y+\delta \right) -\mathbb{P}\left( \mathcal{Z}_{n}^{(\xi )}\leq y-\delta
\right) \right\}  \\
&&\text{ \ \ \ \ \ \ \ }\leq \sup_{y\geq c_{0}}\left\vert \mathbb{P}\left( 
\mathcal{Z}_{n}^{(\xi )}\leq y+\delta \right) -\mathcal{F}%
_{n}^{(z)}(y+\delta )\right\vert +\sup_{y\geq c_{0}}\left\vert \mathbb{P}%
\left( \mathcal{Z}_{n}^{(\xi )}\leq y-\delta \right) -\mathcal{F}%
_{n}^{(z)}(y-\delta )\right\vert  \\
&&\text{ \ \ \ \ \ \ \ \ \ \ \ \ \ \ \ }+\sup_{y\geq c_{0}}\left\vert 
\mathcal{F}_{n}^{(z)}(y+\delta )-\mathcal{F}_{n}^{(z)}(y-\delta )\right\vert
.
\end{eqnarray*}%
By construction and the mean-value-theorem, for some $\delta ^{\ast }$ $\in $
$(0,\delta )$ 
\begin{eqnarray}
\mathcal{F}_{n}^{(z)}(y\pm \delta ) &=&\exp \left\{ -\frac{1}{p}%
\sum_{i=1}^{p}\left( y\pm \delta \right) ^{-\alpha _{i}^{(z)}}\epsilon
_{n,i}^{(z)}\right\}   \label{Fnz} \\
&=&\mathcal{F}_{n}^{(z)}(y)+\exp \left\{ -\frac{1}{p}\sum_{i=1}^{p}\left(
y\pm \delta ^{\ast }\right) ^{-\alpha _{i}^{(z)}}\epsilon
_{n,i}^{(z)}\right\}   \notag \\
&&\text{ \ \ \ \ \ \ \ \ \ \ \ \ \ \ \ \ \ \ \ \ \ \ \ }\times \left( \pm
\alpha _{i}^{(z)}\frac{1}{p}\sum_{i=1}^{p}\left( y\pm \delta ^{\ast }\right)
^{-\alpha _{i}^{(z)}-1}\epsilon _{n,i}^{(z)}\right) \delta   \notag \\
&=&\mathcal{F}_{n}^{(z)}(y)\pm \delta \mathcal{F}_{n}^{(z)}(y\pm \delta
^{\ast })\left( \alpha _{i}^{(z)}\frac{1}{p}\sum_{i=1}^{p}\left( y\pm \delta
^{\ast }\right) ^{-\alpha _{i}^{(z)}-1}\epsilon _{n,i}^{(z)}\right)   \notag
\end{eqnarray}%
hence%
\begin{eqnarray}
&&\sup_{y\geq c_{0}}\left\vert \mathcal{F}_{n}^{(z)}(y\pm \delta )-\mathcal{F%
}_{n}^{(z)}(y)\right\vert   \label{FnzFnz} \\
&&\text{ \ \ \ \ \ \ \ \ \ \ \ \ \ \ \ }\leq \delta \sup_{y\geq c_{0}}%
\mathcal{F}_{n}^{(z)}(y\pm \delta ^{\ast })\sup_{y\geq c_{0}}\left( \alpha
_{i}^{(z)}\frac{1}{p}\sum_{i=1}^{p}\left( y\pm \delta ^{\ast }\right)
^{-\alpha _{i}^{(z)}-1}\epsilon _{n,i}^{(z)}\right)   \notag \\
&&\text{ \ \ \ \ \ \ \ \ \ \ \ \ \ \ \ }\leq K\delta pn\max_{1\leq i\leq p}%
\bar{F}_{i}^{(z)}(b_{n,i}^{(z)}n).  \notag
\end{eqnarray}%
Now use (\ref{ZeFy}) to yield 
\begin{equation*}
\sup_{y\geq c_{0}}\left\{ \mathbb{P}\left( \mathcal{Z}_{n}^{(\xi )}\leq
y+\delta \right) -\mathbb{P}\left( \mathcal{Z}_{n}^{(\xi )}\leq y-\delta
\right) \right\} =O\left( \delta pn\max_{1\leq i\leq p}\bar{F}%
_{i}^{(z)}\left( b_{n,i}n\right) \right) .
\end{equation*}%
Hence with $\mathcal{R}_{n}$ $\overset{p}{\rightarrow }$ $0$ and $%
pn\max_{1\leq i\leq p}\bar{F}_{i}^{(z)}\left( b_{n,i}n\right) $ $=$ $o(1)$\
we conclude (\ref{PTPZ}) for any $\delta $ $>0$: 
\begin{eqnarray*}
\sup_{y\geq c_{0}}\left\vert \mathbb{P}\left( \mathcal{T}_{n}^{(\xi )}\leq
y\right) -\mathbb{P}\left( \mathcal{Z}_{n}^{(\xi )}\leq y\right) \right\vert
&=&O\left( \left( \delta +1\right) pn\max_{1\leq i\leq p}\bar{F}%
_{i}^{(z)}\left( b_{n,i}n\right) \right) +\mathbb{P}\left( \mathcal{R}%
_{n}>\delta \right)  \\
&=&O\left( pn\max_{1\leq i\leq p}\bar{F}_{i}^{(z)}\left( b_{n,i}n\right)
\right) +o(1)=o(1).
\end{eqnarray*}

\textbf{Step 1.2 ((\ref{PF|z})).} Recall $\mathcal{Z}_{n}^{(\xi )}$ in (\ref%
{ZnE}) and define $\mathfrak{Z}_{n}$ $:=$ $\left\{ z_{t}\right\} _{t=1}^{n}$
and $\mathbb{P}_{\mathfrak{Z}_{n}}(\cdot )$ $:=$ $\mathbb{P}(\cdot \mid 
\mathfrak{Z}_{n})$. By Theorem \ref{thm:boot} and $pn\max_{1\leq i\leq p}%
\bar{F}_{i}^{(z)}\left( b_{n,i}n\right) $ $=$ $o(1)$,%
\begin{equation}
\sup_{y\geq c_{0}}\left\vert \mathbb{P}_{\mathfrak{Z}_{n}}\left( \mathcal{Z}%
_{n}^{(\xi )}\leq y\right) -\mathcal{F}_{n}^{(z)}(y)\right\vert =O_{p}\left(
pn\max_{1\leq i\leq p}\bar{F}_{i}^{(z)}\left( b_{n,i}n\right) \right) 
\overset{p}{\rightarrow }0.  \label{ZeFY|z}
\end{equation}%
It therefore suffices to prove%
\begin{equation}
\sup_{y\geq c_{0}}\left\vert \mathbb{P}_{\mathfrak{Z}_{n}}\left( \mathcal{T}%
_{n}^{(\xi )}\leq y\right) -\mathbb{P}_{\mathfrak{Z}_{n}}\left( \mathcal{Z}%
_{n}^{(\xi )}\leq y\right) \right\vert \overset{p}{\rightarrow }0.
\label{PzTPzZ}
\end{equation}

The proof follows Step 1.1 closely. Observe that 
\begin{eqnarray*}
\mathcal{T}_{n}^{(\xi )} &=&\max_{1\leq i\leq p}\left\vert \frac{1}{%
nb_{n,i}^{(z)}}\sum_{t=1}^{n}x_{i,t}\hat{v}_{i,t}\xi _{t}\right\vert \\
&=&\max_{1\leq i\leq p}\left\vert \frac{1}{nb_{n,i}^{(z)}}%
\sum_{t=1}^{n}\left( z_{i,t}+\theta _{i}x_{i,t}^{2}-\hat{\theta}%
_{i}x_{i,t}^{2}\right) \xi _{t}\right\vert \\
&=&\max_{1\leq i\leq p}\left\vert \frac{1}{nb_{n,i}^{(z)}}%
\sum_{t=1}^{n}z_{i,t}\xi _{t}-\left( \hat{\theta}_{i}-\theta _{i}\right) 
\frac{1}{nb_{n,i}^{(z)}}\sum_{t=1}^{n}x_{i,t}^{2}\xi _{t}\right\vert
\end{eqnarray*}%
and $|\sum_{t=1}^{n}x_{i,t}^{2}\xi _{t}|/\sum_{t=1}^{n}x_{i,t}^{2}\leq
\sum_{t=1}^{n}x_{i,t}^{2}/\sum_{t=1}^{n}x_{i,t}^{2}$ $=$ $1$. Hence%
\begin{eqnarray*}
\left\vert \mathcal{T}_{n}^{(\xi )}-\mathcal{Z}_{n}^{(\xi )}\right\vert
&\leq &\max_{1\leq i\leq p}\left\{ \left\vert \hat{\theta}_{i}-\theta
_{i}\right\vert \frac{1}{nb_{n,i}^{(z)}}\sum_{t=1}^{n}x_{i,t}^{2}\xi
_{t}\right\} \\
&\leq &\max_{1\leq i\leq p}\left\{ \left\vert \hat{\theta}_{i}-\theta
_{i}\right\vert \frac{1}{nb_{n,i}^{(z)}}\sum_{t=1}^{n}x_{i,t}^{2}\xi
_{t}\right\} \\
&=&\max_{1\leq i\leq p}\left\vert \frac{1}{nb_{n,i}^{(z)}}%
\sum_{t=1}^{n}z_{i,t}\frac{\sum_{t=1}^{n}x_{i,t}^{2}\xi _{t}}{%
\sum_{t=1}^{n}x_{i,t}^{2}}\right\vert \leq \max_{1\leq i\leq p}\left\vert 
\frac{1}{nb_{n,i}^{(z)}}\sum_{t=1}^{n}z_{i,t}\right\vert :=\mathcal{R}_{n}.
\end{eqnarray*}%
By Theorem \ref{thm:Main_frech} 
\begin{equation*}
\sup_{y\geq c_{0}}\left\vert \mathbb{P}\left( \max_{1\leq i\leq p}\left\vert 
\frac{1}{nb_{n,i}^{(z)}}\sum_{t=1}^{n}z_{i,t}\right\vert \leq y\right) -%
\mathcal{F}_{n}^{(z)}(y)\right\vert =O\left( p\left[ \mathcal{P}_{n}^{(z)}+%
\sqrt{\mathcal{U}_{n}^{(z)}}\right] \right) =o(1)
\end{equation*}%
and by construction $\mathcal{F}_{n}^{(z)}(y)$ $\rightarrow $ $1$ $\forall y$
$>$ $0$. Therefore $\mathcal{R}_{n}$ $=$ $o_{p}(1)$.

Next, use $|\mathcal{T}_{n}^{(\xi )}$ $-$ $\mathcal{Z}_{n}^{(\xi )}|$ $\leq $
$\mathcal{R}_{n}$ and $\mathfrak{Z}_{n}$-measurability of $\mathcal{R}_{n}$
to deduce for any $\delta $ $>$ $0$ by subadditivity and Boole's inequality
both%
\begin{equation*}
\mathbb{P}_{\mathfrak{Z}_{n}}\left( \mathcal{Z}_{n}^{(\xi )}\leq y-\delta
\right) -\boldsymbol{1}\left\{ \mathcal{R}_{n}>\delta \right\} \leq \mathbb{P%
}_{\mathfrak{Z}_{n}}\left( \mathcal{T}_{n}^{(\xi )}\leq y\right) \leq 
\mathbb{P}_{\mathfrak{Z}_{n}}\left( \mathcal{Z}_{n}^{(\xi )}\leq y+\delta
\right) +\boldsymbol{1}\left\{ \mathcal{R}_{n}>\delta \right\} .
\end{equation*}%
Hence%
\begin{eqnarray*}
&&\left\vert \mathbb{P}_{\mathfrak{Z}_{n}}\left( \mathcal{T}_{n}^{(\xi
)}\leq y\right) -\mathbb{P}_{\mathfrak{Z}_{n}}\left( \mathcal{Z}_{n}^{(\xi
)}\leq y\right) \right\vert \\
&&\text{ \ \ \ \ \ \ \ }\leq \left[ \mathbb{P}_{\mathfrak{Z}_{n}}\left( 
\mathcal{Z}_{n}^{(\xi )}\leq y+\delta \right) -\mathbb{P}_{\mathfrak{Z}%
_{n}}\left( \mathcal{Z}_{n}^{(\xi )}\leq y\right) +\boldsymbol{1}\left\{ 
\mathcal{R}_{n}>\delta \right\} \right] \\
&&\text{ \ \ \ \ \ \ \ \ \ \ \ \ \ \ \ \ \ \ \ }\vee \left[ \mathbb{P}_{%
\mathfrak{Z}_{n}}\left( \mathcal{Z}_{n}^{(\xi )}\leq y\right) -\mathbb{P}_{%
\mathfrak{Z}_{n}}\left( \mathcal{Z}_{n}^{(\xi )}\leq y-\delta \right) +%
\boldsymbol{1}\left\{ \mathcal{R}_{n}>\delta \right\} \right] ,
\end{eqnarray*}%
and therefore%
\begin{eqnarray*}
&&\sup_{y\geq c_{0}}\left\vert \mathbb{P}_{\mathfrak{Z}_{n}}\left( \mathcal{T%
}_{n}^{(\xi )}\leq y\right) -\mathbb{P}\left( \mathcal{Z}_{n}^{(\xi )}\leq
y\right) \right\vert \\
&&\text{ \ \ \ \ \ \ \ \ \ \ \ }\leq \sup_{y\geq c_{0}}\left\{ \left[ 
\mathbb{P}_{\mathfrak{Z}_{n}}\left( \mathcal{Z}_{n}^{(\xi )}\leq y+\delta
\right) -\mathbb{P}_{\mathfrak{Z}_{n}}\left( \mathcal{Z}_{n}^{(\xi )}\leq
y\right) +\boldsymbol{1}\left\{ \mathcal{R}_{n}>\delta \right\} \right]
\right. \\
&&\text{ \ \ \ \ \ \ \ \ \ \ \ \ \ \ \ \ \ \ \ \ \ \ \ \ \ \ \ }\left. \vee %
\left[ \mathbb{P}_{\mathfrak{Z}_{n}}\left( \mathcal{Z}_{n}^{(\xi )}\leq
y\right) -\mathbb{P}_{\mathfrak{Z}_{n}}\left( \mathcal{Z}_{n}^{(\xi )}\leq
y-\delta \right) +\boldsymbol{1}\left\{ \mathcal{R}_{n}>\delta \right\} %
\right] \right\} \\
&&\text{ \ \ \ \ \ \ \ \ \ \ \ }\leq \sup_{y\geq c_{0}}\left\{ \mathbb{P}_{%
\mathfrak{Z}_{n}}\left( \mathcal{Z}_{n}^{(\xi )}\leq y+\delta \right) -%
\mathbb{P}_{\mathfrak{Z}_{n}}\left( \mathcal{Z}_{n}^{(\xi )}\leq y-\delta
\right) +\boldsymbol{1}\left\{ \mathcal{R}_{n}>\delta \right\} \right\} .
\end{eqnarray*}

Consider $\sup_{y\geq c_{0}}\{\mathbb{P}_{\mathfrak{Z}_{n}}(\mathcal{Z}%
_{n}^{(\xi )}$ $\leq $ $y$ $+$ $\delta )$ $-$ $\mathbb{P}_{\mathfrak{Z}_{n}}(%
\mathcal{Z}_{n}^{(\xi )}$ $\leq $ $y$ $-$ $\delta )\}$. We have%
\begin{eqnarray*}
&&\sup_{y\geq c_{0}}\left\{ \mathbb{P}_{\mathfrak{Z}_{n}}\left( \mathcal{Z}%
_{n}^{(\xi )}\leq y+\delta \right) -\mathbb{P}_{\mathfrak{Z}_{n}}\left( 
\mathcal{Z}_{n}^{(\xi )}\leq y-\delta \right) \right\}  \\
&&\text{ \ \ \ \ \ \ \ \ \ \ \ \ \ \ \ }\leq \sup_{y\geq c_{0}}\left\vert 
\mathbb{P}_{\mathfrak{Z}_{n}}\left( \mathcal{Z}_{n}^{(\xi )}\leq y+\delta
\right) -\mathcal{F}_{n}^{(z)}(y+\delta )\right\vert  \\
&&\text{ \ \ \ \ \ \ \ \ \ \ \ \ \ \ \ \ \ \ \ \ \ \ \ }+\sup_{y\geq
c_{0}}\left\vert \mathbb{P}_{\mathfrak{Z}_{n}}\left( \mathcal{Z}_{n}^{(\xi
)}\leq y-\delta \right) -\mathcal{F}_{n}^{(z)}(y-\delta )\right\vert  \\
&&\text{ \ \ \ \ \ \ \ \ \ \ \ \ \ \ \ \ \ \ \ \ \ \ \ }+\sup_{y\geq
c_{0}}\left\vert \mathcal{F}_{n}^{(z)}(y+\delta )-\mathcal{F}%
_{n}^{(z)}(y-\delta )\right\vert .
\end{eqnarray*}%
Now use (\ref{Fnz})-(\ref{ZeFY|z}) to yield 
\begin{equation*}
\sup_{y\geq c_{0}}\left\{ \mathbb{P}_{\mathfrak{Z}_{n}}\left( \mathcal{Z}%
_{n}^{(\xi )}\leq y+\delta \right) -\mathbb{P}_{\mathfrak{Z}_{n}}\left( 
\mathcal{Z}_{n}^{(\xi )}\leq y-\delta \right) \right\} =O_{p}\left( \delta
pn\max_{1\leq i\leq p}\bar{F}_{i}^{(z)}\left( b_{n,i}n\right) \right) .
\end{equation*}%
Hence with $\mathcal{R}_{n}$ $\overset{p}{\rightarrow }$ $0$ we conclude (%
\ref{PzTPzZ}) for any $\delta $ $>0$ 
\begin{eqnarray*}
&&\sup_{y\geq c_{0}}\left\vert \mathbb{P}_{\mathfrak{Z}_{n}}\left( \mathcal{T%
}_{n}^{(\xi )}\leq y\right) -\mathbb{P}_{\mathfrak{Z}_{n}}\left( \mathcal{Z}%
_{n}^{(\xi )}\leq y\right) \right\vert  \\
&&\text{ \ \ \ \ \ \ \ \ \ \ \ }=O_{p}\left( \left( \delta +1\right)
pn\max_{1\leq i\leq p}\bar{F}_{i}^{(z)}\left( b_{n,i}n\right) \right) +%
\boldsymbol{1}\left\{ \mathcal{R}_{n}>\delta \right\}  \\
&&\text{ \ \ \ \ \ \ \ \ \ \ \ }=O_{p}\left( pn\max_{1\leq i\leq p}\bar{F}%
_{i}^{(z)}\left( b_{n,i}n\right) \right) +o_{p}(1).
\end{eqnarray*}%
\textbf{Step 2}. By construction $\hat{p}_{n,\mathcal{R}_{n}}$ $=$ $1$ $-$ $%
\mathbb{P}_{\mathfrak{Z}_{n}}(\mathcal{T}_{n,r}^{(\xi )}$ $\leq $ $\mathcal{T%
}_{n})$ $+$ $o_{p}\left( 1\right) $, and from Step 1 uniformly on $%
[c_{0},\infty )$%
\begin{equation*}
\mathbb{P}_{\mathfrak{Z}_{n}}(\mathcal{T}_{n,r}^{(\xi )}\leq y)=\mathcal{F}%
_{n}^{(z)}(y)+o_{p}(1).
\end{equation*}%
Therefore $\hat{p}_{n,\mathcal{R}_{n}}=1$ $-$ $\mathcal{F}_{n}^{(z)}(%
\mathcal{T}_{n})$ $+$ $o_{p}(1)$. Now invoke Theorem \ref{thm:pred} and $p$ $%
=$ $o(1/\sqrt{\mathcal{P}_{n}^{(z)}})$\ to deduce uniform approximation for $%
\mathcal{T}_{n}$ under $H_{0}$: 
\begin{equation*}
\sup_{y\geq c_{0}}|\mathbb{P}(\mathcal{T}_{n}\leq y)-\mathcal{F}%
_{n}^{(z)}(y)|=O\left( p\sqrt{\mathcal{P}_{n}^{(z)}}\right) =o(1).
\end{equation*}%
Since by continuity $\{\mathcal{F}_{n}^{(z)}(\mathcal{T}_{n})$ $\leq $ $u\}$ 
$=$ $\{\mathcal{T}_{n}$ $\leq $ $\mathcal{F}_{n}^{(z)-1}(u)\}$ it therefore
follows uniformly in $u$ $\in $ $[u_{0},1)$ for any tiny $u_{0}$ $>$ $0$, 
\begin{eqnarray*}
\mathbb{P}\left( \mathcal{F}_{n}^{(z)}(\mathcal{T}_{n})\leq u\right)  &=&%
\mathbb{P}\left( \mathcal{T}_{n}\leq \mathcal{F}_{n}^{(z)-1}(u)\right)  \\
&=&\mathcal{F}_{n}^{(z)}\left( \mathcal{F}_{n}^{(z)-1}(u)\right) \mathbb{+}%
O\left( p\sqrt{\mathcal{P}_{n}^{(z)}}\right) =u+O\left( p\sqrt{\mathcal{P}%
_{n}^{(z)}}\right) ,
\end{eqnarray*}%
yielding $\sup_{u\geq u_{0}}|\mathbb{P}(\mathcal{F}_{n}^{(z)}(\mathcal{T}%
_{n})$ $\leq $ $u)$ $-$ $u|$ $=$ $O(p\sqrt{\mathcal{P}_{n}^{(z)}})$ under $%
H_{0}$. Now use Slutsky's theorem to conclude 
\begin{equation*}
\mathbb{P}\left( \hat{p}_{n,\mathcal{R}_{n}}\leq \tau \right) =\mathbb{P}%
\left( \mathcal{F}_{n}^{(z)}(\mathcal{T}_{n})\geq 1-\tau +o_{p}(1)\right) =%
\mathbb{P}\left( \mathcal{T}_{n}\geq \mathcal{F}_{n}^{(z)-1}(1-\tau )\right)
\rightarrow \tau .
\end{equation*}

Under $H_{1}$ it follows by construction 
\begin{equation*}
\mathcal{T}_{n}=\max_{1\leq i\leq p}\left\{ \left\vert \hat{\theta}%
_{i}\right\vert \times \frac{1}{nb_{n,i}^{(z)}}\sum_{t=1}^{n}x_{i,t}^{2}%
\right\} =\max_{1\leq i\leq p}\left\vert \theta _{i}\frac{1}{nb_{n,i}^{(z)}}%
\sum_{t=1}^{n}x_{i,t}^{2}+\frac{1}{nb_{n,i}^{(z)}}\sum_{t=1}^{n}z_{i,t}%
\right\vert .
\end{equation*}%
By the (reverse) triangle inequality%
\begin{eqnarray*}
&&\max_{1\leq i\leq p}\left\{ \theta _{i}\frac{1}{nb_{n,i}^{(z)}}%
\sum_{t=1}^{n}x_{i,t}^{2}\right\} -\max_{1\leq i\leq p}\left\vert \frac{1}{%
nb_{n,i}^{(z)}}\sum_{t=1}^{n}z_{i,t}\right\vert \\
&&\text{ \ \ \ \ \ \ \ \ \ \ \ \ \ \ \ }\leq \mathcal{T}_{n}\leq \max_{1\leq
i\leq p}\left\{ \left\vert \theta _{i}\right\vert \frac{1}{nb_{n,i}^{(z)}}%
\sum_{t=1}^{n}x_{i,t}^{2}\right\} +\max_{1\leq i\leq p}\left\vert \frac{1}{%
nb_{n,i}^{(z)}}\sum_{t=1}^{n}z_{i,t}\right\vert .
\end{eqnarray*}%
Thus since $\max_{1\leq i\leq p}|(nb_{n,i}^{(z)})^{-1}\sum_{t=1}^{n}z_{i,t}|$
$=$ $o_{p}(1)$ by Step 1,%
\begin{equation*}
\mathcal{T}_{n}=\max_{1\leq i\leq p}\left\{ \left\vert \theta
_{i}\right\vert \frac{1}{nb_{n,i}^{(z)}}\sum_{t=1}^{n}x_{i,t}^{2}\right\}
+o_{p}(1)=\max_{1\leq i\leq p}\left\{ \mathcal{T}_{n,i}^{(x)}(\theta
)\right\} +o_{p}(1),
\end{equation*}%
say. Since $\zeta _{i}^{(z)}$ $=$ $1$ $+$ $2\zeta _{i}^{(x)}$, by the proof
of Theorem \ref{thm:pred} we have $b_{n,i}^{(x^{2})}$ $=$ $b_{n,i}^{(z)}$,
hence 
\begin{equation*}
\mathcal{T}_{n}=\max_{1\leq i\leq p}\left\{ \left\vert \theta
_{i}\right\vert \frac{1}{nb_{n,i}^{(x^{2})}}\sum_{t=1}^{n}x_{i,t}^{2}\right%
\} .
\end{equation*}%
By arguments in the proof of Theorem \ref{thm:pred} 
\begin{equation*}
\mathbb{P}\left( \max_{1\leq i\leq p}\left\{ \frac{\left\vert \theta
_{i}\right\vert }{nb_{n,i}^{(z)}}\sum_{t=1}^{n}x_{i,t}^{2}\right\} >\delta
\right) =O\left( p\sqrt{\mathcal{P}_{n}^{(x^{2})}(\theta )}\right) +\left( 1-%
\mathcal{F}_{n}^{(x^{2})}\left( \delta /\theta \right) \right) .
\end{equation*}%
Thus for any $\delta $ $>$ $0$%
\begin{equation*}
\lim_{\max_{1\leq i\leq p}\left\vert \theta _{i}\right\vert \longrightarrow
\infty }\mathbb{P}\left( \max_{1\leq i\leq p}\left\{ \frac{\left\vert \theta
_{i}\right\vert }{nb_{n,i}^{(z)}}\sum_{t=1}^{n}x_{i,t}^{2}\right\} >\delta
\right) \nearrow 1.
\end{equation*}%
Hence $\lim_{\max_{1\leq i\leq p}\left\vert \theta _{i}\right\vert
\longrightarrow \infty }\mathbb{P}(\mathcal{T}_{n}$ $>$ $\delta )$ $\nearrow 
$ $1$, yielding $\hat{p}_{n,\mathcal{R}_{n}}=1$ $-$ $\mathcal{F}_{n}^{(z)}(%
\mathcal{T}_{n})$ $+$ $o_{p}(1)$ $\overset{p}{\rightarrow }$ $0$. $\mathcal{%
QED}$.

\section{Appendix: Supporting Lemmas\label{app:lem}}

We require a uniform high dimensional extension of the Potter bounds for
slowly varying functions \citep[cf.][Theorem 1.5.6]{Bingham_etal1987}, the
uniform convergence theorem for regularly varying functions 
\citep[e.g.][Theorems
1.2.1 and 1.5.2]{Bingham_etal1987}, and truncated higher moments. Recall $%
\delta _{n,i}(y)$ $:=$ $\mathcal{L}_{i}(nb_{n,i}y)/\mathcal{L}_{i}(nb_{n,i})$
$-$ $1$.

\begin{lemma}[\textbf{Uniform Potter Bounds}]
\label{lm:uni_pot}Let Assumption \ref{assum:tails} hold. Then:$\medskip $%
\newline
$a.$ Potter Bounds: $\max_{1\leq i\leq p}\sup_{y\geq c_{0}}y^{-\eta }|\delta
_{n,i}(y)|$ $=$ $O(1)$ $\forall \eta $ $>$ $0$.$\medskip $\newline
$b.$ Karamata Theory: $\max_{1\leq i\leq p}|\delta _{n,i}(c)|$ $=$ $o(1)$ $%
\forall c$ $>$ $0$.$\medskip $\newline
$c.$ Truncated Moments: For any $p$ $>$ $\max_{i\in \mathbb{N}}\alpha _{i}$
and any positive sequence $\{c_{n}\}_{n\geq 1}$, $c_{n}$ $\rightarrow $ $%
\infty $, $\max_{1\leq i\leq p}\sup_{y\geq c_{n}}|\mathbb{E}|x_{i,t}|^{p}%
\boldsymbol{1}\{|x_{i,t}|$ $<$ $y\}/[\frac{\alpha _{i}}{p-\alpha _{i}}y^{p}%
\bar{F}_{i}(y)]$ $-$ $1|$ $\rightarrow $ $0$.$\medskip $\newline
$d.$ Uniform Heterogeneous Convergence: $\max_{1\leq i\leq p}\sup_{\lambda
\in \lbrack a,b]}|\bar{F}_{i}(\lambda y)/\bar{F}_{i}(y)$ $-$ $\lambda
^{-\alpha _{i}}|$ $\rightarrow $ $0$ for any $0$ $<$ $a$ $<$ $b$ $<$ $\infty 
$.
\end{lemma}

\noindent \textbf{Proof.\medskip }\newline
\textbf{Claim (a).} Assumption \ref{assum:tails}, cf. (\ref{Karam}), ensures
for all $y$ $\geq $ $1$, 
\begin{eqnarray*}
\max_{1\leq i\leq p}\left\{ \frac{\mathcal{L}_{i}(xy)}{\mathcal{L}_{i}(x)}%
\right\} &\leq &\max_{1\leq i\leq p}\left\{ \frac{a_{i}(xy)}{a_{i}(x)}%
\right\} \max_{1\leq i\leq p}\left\{ \exp \left\{ \int_{x}^{xy}\frac{%
\varepsilon _{i}(u)}{u}du\right\} \right\} \\
&\leq &\frac{\bar{a}}{\underline{a}}\max_{1\leq i\leq p}\left\{ \exp \left\{
\int_{x}^{xy}\frac{\varepsilon _{i}(u)}{u}du\right\} \right\} .
\end{eqnarray*}%
In view of $\max_{i\in \mathbb{N}}\sup_{u\geq x_{0}}|\varepsilon _{i}(u)|$ $%
\rightarrow $ $0$ as $x_{0}$ $\rightarrow $ $\infty $, $\forall \eta $ $>$ $%
0 $ there exists $x_{\eta }$ $>$ $0$ such that $\max_{i\in \mathbb{N}%
}\sup_{u\geq x_{\eta }}|\varepsilon _{i}(u)|$ $\leq $ $\eta $. Therefore%
\begin{eqnarray*}
\max_{1\leq i\leq p}\left\{ \exp \left\{ \int_{x}^{xy}\frac{\varepsilon
_{i}(u)}{u}du\right\} \right\} &\leq &\exp \left\{ \eta \int_{x}^{xy}\frac{1%
}{u}du\right\} \text{ }\forall x\geq x_{\eta } \\
&=&\exp \left\{ \ln y^{\eta }\right\} =y^{\eta },
\end{eqnarray*}%
yielding%
\begin{equation}
\max_{1\leq i\leq p}\left\{ \frac{\mathcal{L}_{i}(xy)}{\mathcal{L}_{i}(x)}%
\right\} \leq \frac{\bar{a}}{\underline{a}}y^{\eta }=\mathcal{K}_{\eta
}y^{\eta }\text{ }\forall x\geq x_{\eta }.  \label{uni_Kar}
\end{equation}%
Now use (\ref{uni_Kar}) to yield the first result:%
\begin{eqnarray*}
\max_{1\leq i\leq p}\sup_{y\geq c_{0}}y^{-\eta }\left\vert \delta
_{n,i}(y)\right\vert &\leq &\max_{1\leq i\leq p}\sup_{y\geq c_{0}}\left\{
y^{-\eta }\frac{\mathcal{L}_{i}(nb_{n,i}y)}{\mathcal{L}_{i}(nb_{n,i})}%
\right\} +1 \\
&\leq &\max_{1\leq i\leq p}\sup_{y\geq c_{0}}y^{-\eta }\left\{ \mathcal{K}%
_{\eta }y^{\eta }\right\} +1=\mathcal{K}_{\eta }+1.
\end{eqnarray*}%
\textbf{Claim (b).} Under Assumption \ref{assum:tails}, for any $c$ $>$ $0$%
\begin{eqnarray*}
\frac{\mathcal{L}_{i}(nb_{n,i}c)}{\mathcal{L}_{i}(nb_{n,i})} &=&\frac{%
a_{i}(nb_{n,i}c)}{a_{i}(nb_{n,i})}\max_{1\leq i\leq p}\left\{ \exp \left\{
\int_{nb_{n,i})}^{nb_{n,i}c)}\frac{\varepsilon _{i}(u)}{u}du\right\} \right\}
\\
&=&\left( 1+o\left( 1\right) \right) \times \exp \left\{ \max_{1\leq i\leq
p}\sup_{u\geq x_{0}}\left\vert \varepsilon _{i}(u)\right\vert \ln \left(
c\right) \right\} \\
&=&\left( 1+o\left( 1\right) \right) \times \exp \left\{ o(1)\right\}
=1+o\left( 1\right)
\end{eqnarray*}%
where $o(1)$ is not a function of $i$. This suffices to yield $\max_{1\leq
i\leq p}|\mathcal{L}_{i}(nb_{n,i}c)/\mathcal{L}_{i}(nb_{n,i})$ $-$ $1|$ $%
\rightarrow $ $0$ which proves the claim.\medskip \newline
\textbf{Claim (c).} By Fubini's theorem%
\begin{equation*}
\mathbb{E}\left\vert x_{i,t}\right\vert ^{p}\boldsymbol{1}\left\{ \left\vert
x_{i,t}\right\vert <y\right\} =\int_{0}^{y}u^{p}\bar{F}_{i}(u)du=-y^{p}\bar{F%
}_{i}(y)+p\int_{0}^{y}u^{p-1}\bar{F}_{i}(u)du.
\end{equation*}%
Hence, by a change of variables $v$ $=$ $u/y$%
\begin{eqnarray}
&&\left\vert \mathbb{E}\left\vert x_{i,t}\right\vert ^{p}\boldsymbol{1}%
\left\{ \left\vert x_{i,t}\right\vert <y\right\} -\frac{\alpha _{i}}{%
p-\alpha _{i}}y^{p}\bar{F}_{i}(y)\right\vert  \label{EyF} \\
&&\text{ \ \ \ \ \ \ \ \ \ \ \ \ \ \ \ }=\left\vert py^{p}\int_{0}^{1}v^{p-1}%
\bar{F}_{i}(vy)dv-\frac{p}{p-\alpha _{i}}y^{p}\bar{F}_{i}(y)\right\vert 
\notag \\
&&\text{ \ \ \ \ \ \ \ \ \ \ \ \ \ \ \ }=\left\vert py^{p}\int_{0}^{1}v^{p-1}%
\bar{F}_{i}(vy)dv-py^{p}\bar{F}_{i}(y)\int_{0}^{1}v^{p-\alpha
_{i}-1}dv\right\vert  \notag \\
&&\text{ \ \ \ \ \ \ \ \ \ \ \ \ \ \ \ }=py^{p}\bar{F}_{i}(y)\left\vert
\int_{0}^{1}v^{p-1}\left( \frac{\bar{F}_{i}(vy)}{\bar{F}_{i}(y)}-v^{-\alpha
_{i}}\right) dv\right\vert .  \notag
\end{eqnarray}%
Now observe%
\begin{eqnarray*}
p\left\vert \int_{0}^{1}v^{p-1}\left( \frac{\bar{F}_{i}(vy)}{\bar{F}_{i}(y)}%
-v^{-\alpha _{i}}\right) dv\right\vert &\leq &p\int_{0}^{\eta
}v^{p-1}\left\vert \frac{\bar{F}_{i}(vy)}{\bar{F}_{i}(y)}-v^{-\alpha
_{i}}\right\vert dv \\
&&+p\int_{\eta }^{1}v^{p-1}\left\vert \frac{\bar{F}_{i}(vy)}{\bar{F}_{i}(y)}%
-v^{-\alpha _{i}}\right\vert dv.
\end{eqnarray*}%
Arguments used to prove ($a$) and ($b$) yield for any tiny $\eta $ $>$ $0$ 
\begin{equation*}
\max_{1\leq i\leq p}\frac{\bar{F}_{i}(vy)}{\bar{F}_{i}(y)}\leq \left( 1+\eta
\right) \max_{1\leq i\leq p}v^{-\alpha _{i}-\eta }.
\end{equation*}%
Setting $0$ $<$ $\eta $ $<$ $p$ $-$ $\max_{1\leq i\leq p}\alpha _{i}$, the
lower integral satisfies%
\begin{eqnarray}
p\int_{0}^{\eta }v^{p-1}\left\vert \frac{\bar{F}_{i}(vy)}{\bar{F}_{i}(y)}%
-v^{-\alpha _{i}}\right\vert dv &=&p\int_{0}^{\eta }\left\{ \left( 1+\eta
\right) v^{p-\alpha _{i}-\eta -1}-v^{p-\alpha _{i}-1}\right\} dv  \label{LI}
\\
&\leq &K\eta ^{p-\max_{1\leq i\leq p}\alpha _{i}}.  \notag
\end{eqnarray}

For the upper integral, write $\bar{\varepsilon}_{i}(x_{0})$ $:=$ $%
\max_{1\leq i\leq p}\sup_{s\geq x_{0}}\varepsilon _{i}(s)$ and notice under
Assumption \ref{assum:tails} and $v$ $\leq $ $[\eta ,1]$ 
\begin{eqnarray*}
\sup_{v\in \lbrack \eta ,1]}\left\vert \frac{\bar{F}_{i}(vy)}{\bar{F}_{i}(y)}%
-v^{-\alpha _{i}}\right\vert &=&\sup_{v\in \lbrack \eta ,1]}v^{-\alpha
_{i}}\left\vert \frac{a_{i}(vy)}{a_{i}(y)}\exp \left\{ -\int_{vy}^{y}\frac{%
\varepsilon _{i}(s)}{s}ds\right\} -1\right\vert \\
&\leq &\eta ^{-\max_{1\leq i\leq p}\alpha _{i}}\sup_{v\in \lbrack \eta
,1]}\left\vert \frac{a_{i}(vy)}{a_{i}(y)}\exp \left\{ -\int_{vy}^{y}\frac{%
\varepsilon _{i}(s)}{s}ds\right\} -1\right\vert
\end{eqnarray*}%
where on $y$ $\geq $ $c_{n}$ and therefore $s$ $\geq $ $\eta c_{n}$%
\begin{equation*}
\left\vert \int_{vy}^{y}\frac{\varepsilon _{i}(s)}{s}ds\right\vert \leq \bar{%
\varepsilon}_{i}(\eta c_{n})\int_{vy}^{y}\frac{1}{s}ds=\bar{\varepsilon}%
_{i}(\eta c_{n})\ln \left( 1/v\right) .
\end{equation*}%
But this yields%
\begin{eqnarray*}
v^{\bar{\varepsilon}_{i}(\eta c_{n})} &=&\exp \left\{ -\bar{\varepsilon}%
_{i}(\eta c_{n})\ln \left( \frac{1}{v}\right) \right\} \\
&\leq &\exp \left\{ -\int_{vy}^{y}\frac{\varepsilon _{i}(s)}{s}ds\right\}
\leq \exp \left\{ \bar{\varepsilon}_{i}(\eta c_{n})\ln \left( \frac{1}{v}%
\right) \right\} =v^{-\bar{\varepsilon}_{i}(\eta c_{n})}.
\end{eqnarray*}%
Finally, under Assumption \ref{assum:tails}%
\begin{equation*}
\delta _{n}:=\max_{1\leq i\leq p}\sup_{y\geq c_{n}}\sup_{v\in \lbrack \eta
,1]}\left\vert \frac{a_{i}(vy)}{a_{i}(y)}-1\right\vert \rightarrow 0.
\end{equation*}%
Hence%
\begin{equation*}
1-\delta _{n}\leq \frac{a_{i}(vy)}{a_{i}(y)}\leq 1+\delta _{n}.
\end{equation*}%
Combining results yields%
\begin{equation*}
\left( 1-\delta _{n}\right) v^{\bar{\varepsilon}_{i}(\eta c_{n})}-1\leq 
\frac{a_{i}(vy)}{a_{i}(y)}\exp \left\{ -\int_{vy}^{y}\frac{\varepsilon
_{i}(s)}{s}ds\right\} -1\leq \left( 1+\delta _{n}\right) v^{-\bar{\varepsilon%
}_{i}(\eta c_{n})}-1.
\end{equation*}%
Since on $v$ $\in $ $[\eta ,1]$ and by assumption $\bar{\varepsilon}_{i}(x)$ 
$\rightarrow $ $0$ as $x\rightarrow \infty $ we have%
\begin{equation*}
\left\vert \left( 1-\delta _{n}\right) v^{\bar{\varepsilon}_{i}(\eta
c_{n})}-1\right\vert \vee \left\vert \left( 1+\delta _{n}\right) v^{-\bar{%
\varepsilon}_{i}(\eta c_{n})}-1\right\vert \rightarrow 0.
\end{equation*}%
Thus%
\begin{eqnarray}
&&\max_{1\leq i\leq p}\sup_{y\geq c_{n}}p\int_{\eta }^{1}v^{p-1}\left\vert 
\frac{\bar{F}_{i}(vy)}{\bar{F}_{i}(y)}-v^{-\alpha _{i}}\right\vert dv
\label{UI} \\
&&\text{ \ \ \ \ \ \ \ }\leq p\eta ^{-\max_{1\leq i\leq p}\alpha
_{i}}\max_{1\leq i\leq p}\sup_{y\geq c_{n}}\int_{\eta }^{1}v^{p-1}\sup_{v\in
\lbrack \eta ,1]}\left\vert \frac{a_{i}(vy)}{a_{i}(y)}\exp \left\{
-\int_{vy}^{y}\frac{\varepsilon _{i}(s)}{s}ds\right\} -1\right\vert  \notag
\\
&&\text{ \ \ \ \ \ \ \ }\rightarrow 0.  \notag
\end{eqnarray}%
Combine (\ref{EyF})-(\ref{UI}) to conclude%
\begin{eqnarray*}
\max_{1\leq i\leq p}\sup_{y\geq c_{n}}\left\vert \frac{\mathbb{E}\left\vert
x_{i,t}\right\vert ^{p}\boldsymbol{1}\left\{ \left\vert x_{i,t}\right\vert
<y\right\} }{\frac{\alpha _{i}}{p-\alpha _{i}}y^{p}\bar{F}_{i}(y)}%
-1\right\vert &=&\max_{1\leq i\leq p}\sup_{y\geq c_{n}}\left\vert
\int_{0}^{1}v^{p-1}\left( \frac{\bar{F}_{i}(vy)}{\bar{F}_{i}(y)}-v^{-\alpha
_{i}}\right) dv\right\vert \\
&=&o(1).
\end{eqnarray*}%
\textbf{Claim (d)}. By the proof of ($c$)%
\begin{eqnarray*}
&&\max_{1\leq i\leq p}\sup_{y\geq c_{n}}\sup_{\lambda \in \lbrack
a,b]}\left\vert \frac{\bar{F}_{i}(\lambda y)}{\bar{F}_{i}(y)}-\lambda
^{-\alpha _{i}}\right\vert \\
&&\text{ \ \ \ \ \ \ \ }\leq \max_{1\leq i\leq p}\sup_{y\geq
c_{n}}\sup_{\lambda \in \lbrack a,b]}\lambda ^{-\alpha _{i}}\left\vert \frac{%
a_{i}(\lambda y)}{a_{i}(y)}\exp \left\{ -\int_{\lambda y}^{y}\frac{%
\varepsilon _{i}(s)}{s}ds\right\} -1\right\vert \\
&&\text{ \ \ \ \ \ \ \ }\leq a^{-\alpha _{i}}\max_{1\leq i\leq p}\sup_{y\geq
c_{n}}\sup_{\lambda \in \lbrack a,b]}\left\vert \exp \left\{ -\int_{\lambda
y}^{y}\frac{\varepsilon _{i}(s)}{s}ds\right\} -1\right\vert \\
&&\text{ \ \ \ \ \ \ \ \ \ \ \ \ \ \ \ }+a^{-\alpha _{i}}\max_{1\leq i\leq
p}\sup_{y\geq c_{n}}\sup_{\lambda \in \lbrack a,b]}\left\vert \frac{%
a_{i}(\lambda y)}{a_{i}(y)}-1\right\vert \max_{1\leq i\leq p}\sup_{\lambda
\in \lbrack a,b]}\exp \left\{ -\int_{\lambda y}^{y}\frac{\varepsilon _{i}(s)%
}{s}ds\right\} \\
&&\text{ \ \ \ \ \ \ \ }\rightarrow 0.\text{ }\mathcal{QED}\text{.\medskip }
\end{eqnarray*}

\setstretch{1} 
\bibliographystyle{apalike}
\bibliography{refs_max_sd}
\singlespacing\setstretch{1} \clearpage

\clearpage

\end{document}